\RequirePackage{fix-cm}
\documentclass{article}
\usepackage[journal=LEM,lang=american]{ems-journal-lem}
\usepackage{microtype}
\usepackage{tikz}
\usepackage{needspace}
\usetikzlibrary{arrows.meta,patterns,calc}
\usepackage[scaled=.925]{sourcesanspro}
\hypersetup{
 pdftitle={The parabola on graph paper},
 pdfauthor={Ernesto Lupercio and Mikhail Shkolnikov},
 pdfsubject={Rounding errors and rational tangents of a parabolic arc},
 pdfkeywords={lattice points, Farey fractions, quadratic sums, Dedekind sums, Poisson summation}}
\definecolor{sea}{HTML}{006273}
\definecolor{clay}{HTML}{A33B1A}
\definecolor{ink}{HTML}{142F39}
\definecolor{slate}{HTML}{425A66}
\definecolor{faint}{HTML}{C5D2D4}
\definecolor{lake}{HTML}{DDEFF0}
\definecolor{soil}{HTML}{F9DECD}
\tikzset{guide/.style={draw=faint,line width=.4pt},shore/.style={draw=sea,line width=1.15pt},letter/.style={font=\sffamily\small\bfseries},tinylabel/.style={font=\sffamily\footnotesize},ochre/.style={draw=clay,line width=1pt},openpt/.style={draw=ink,line width=.9pt,fill=white},dguide/.style={draw=slate,line width=.55pt,dashed}}

\theoremstyle{plain}
\newtheorem{theorem}{Theorem}[section]
\newtheorem{corollary}[theorem]{Corollary}
\newtheorem{lemma}[theorem]{Lemma}
\newtheorem*{lemma*}{Lemma}
\newtheorem{proposition}[theorem]{Proposition}
\numberwithin{equation}{section}
\newcommand{\Z}{\mathbb Z}
\newcommand{\R}{\mathbb R}
\newcommand{\e}{\mathrm e}
\newcommand{\dist}[1]{\lVert #1\rVert}
\newcommand{\half}{\tfrac12}

\begin{document}

\title{The parabola on graph paper}
\titlemark{The parabola on graph paper}
\emsauthor*{1}{
  \givenname{Ernesto}
  \surname{Lupercio}
  \mrid{}\zblid{}\orcid{}}{E.~Lupercio}
\emsauthor{2}{
  \givenname{Mikhail}
  \surname{Shkolnikov}
  \mrid{}\zblid{}\orcid{}}{M.~Shkolnikov}
\Emsaffil{1}{
  \department{1}{Departamento de Matem\'aticas}
  \organisation{1}{Cinvestav}
  \address{1}{Av.~IPN 2508, Col.~San Pedro Zacatenco}
  \zip{1}{07360}\city{1}{Mexico City}\country{1}{Mexico}
  \department{2}{Institute of Mathematics and Informatics}
  \organisation{2}{Bulgarian Academy of Sciences}
  \address{2}{Acad.~Georgi Bonchev Str., Block~8}
  \zip{2}{1113}\city{2}{Sofia}\country{2}{Bulgaria}
  \affemail{1}{lupercio@math.cinvestav.mx}
  \furtheremail{1}{ernesto.lupercio@cinvestav.mx}}
\Emsaffil{2}{
  \department{Institute of Mathematics and Informatics}
  \organisation{Bulgarian Academy of Sciences}
  \address{Acad.~Georgi Bonchev Str., Block~8}
  \zip{1113}\city{Sofia}\country{Bulgaria}
  \affemail{m.shkolnikov@math.bas.bg}}
\classification[11B57, 11F20, 11L05, 42A16]{11P21}

\begin{abstract}
How much of a lattice point discrepancy belongs to a given arc?
On the parabola $\sqrt i+\sqrt j=\sqrt n$ we assign a point to the shore
in two ways, by its diagonal and by the rational tangent of least
denominator that separates it from the shore.
For $1\le n\le N$ we express the signed diagonal error as a sum
of copies of a single function, one at each reduced fraction $a/p$,
with error $O(N\log^2(2N))$ uniform in both ends of the arc.
Between $a/p$ and a Farey neighbor of denominator $Q>p$ we compare
the two counts directly. After allowing for exact contacts,
the difference is given by areas of parabolic segments with a
sharp $O(N)$ error, uniform in $p,Q$. At $N=Q^2$ the area term
is $Q^3/(12p^3)$. For fixed $p$ it gives the leading contribution.
A Dedekind sum in the next term can distinguish the two sides
of the same rational point. The same segments account for a
series of Ramanujan.
\end{abstract}
\maketitle
\thispagestyle{empty}
\setlength{\abovedisplayskip}{5pt plus 1.5pt minus 2pt}
\setlength{\belowdisplayskip}{5pt plus 1.5pt minus 2pt}
\setlength{\belowdisplayshortskip}{4pt plus 1pt minus 1pt}
\setlength{\textfloatsep}{13pt plus 2pt minus 2pt}
\setlength{\intextsep}{13pt plus 2pt minus 2pt}

\section{Measuring a lake}\label{sec:start}

A serviceable way of finding the area of a lake is to lay a sheet
of transparent graph paper over a map and count squares. Anyone
who has tried this will remember that the lake itself presents
very little difficulty. It is the shore that takes up all one's time.

We can save ourselves a good deal of indecision by agreeing to
count a square whenever its center lies in the lake. Having made
this agreement, we may as well dispense with the squares. We need
only their centers.

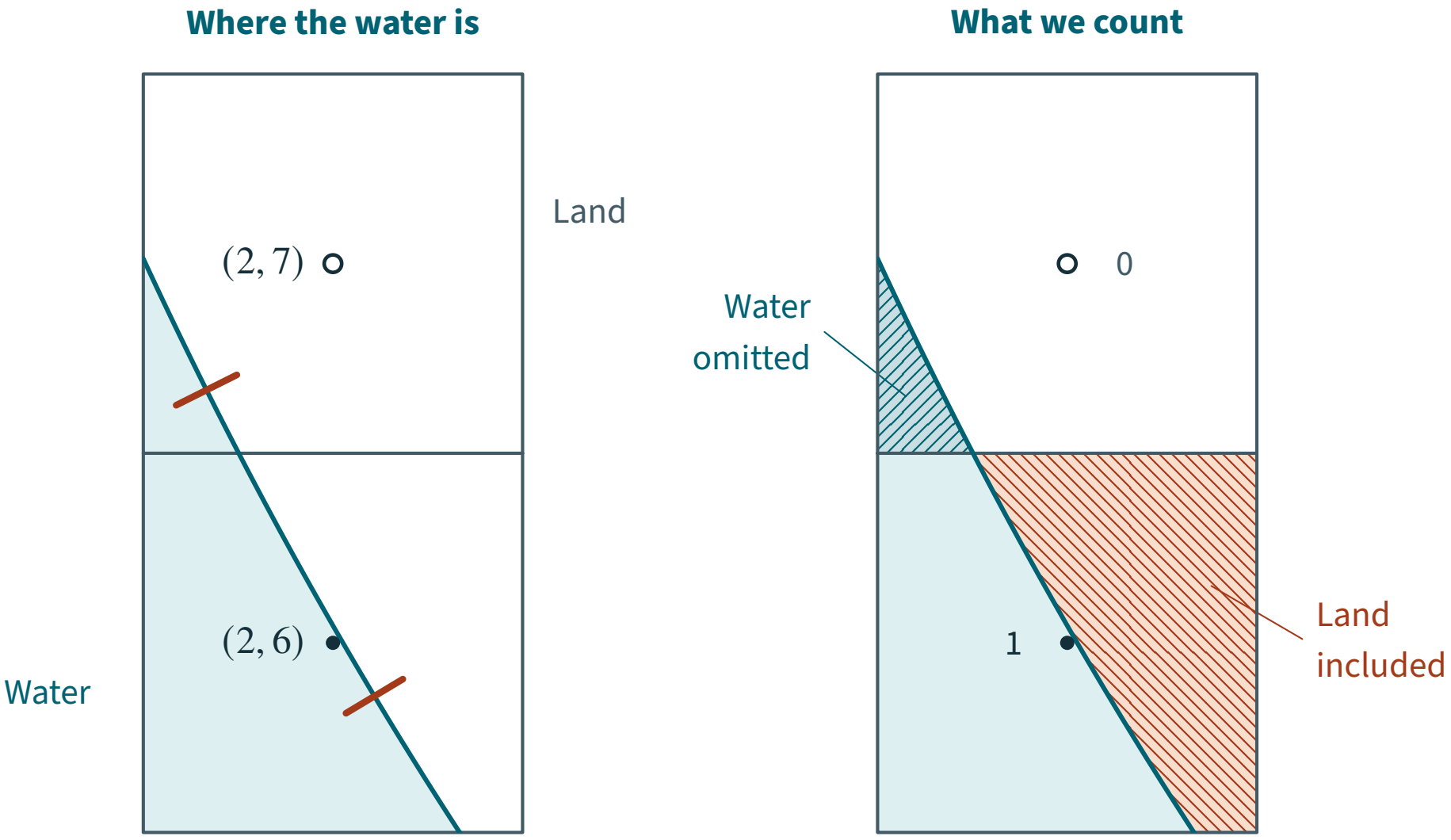
\begin{figure}[t]
\centering
\resizebox{.98\linewidth}{!}{\begin{tikzpicture}[font=\sffamily\small,>=Stealth,ink,thick,
                    line join=round,line cap=round]
\def\arcpath{plot[domain=0:1,samples=60,variable=\a] (\a,{(sqrt(15)-sqrt(1.5+\a))^2-5.5})}
\foreach \s in {0,1}{
\begin{scope}[xshift={\s*6.35cm},x=3.28cm,y=3.28cm]
\ifnum\s=0
  \begin{scope}\clip (0,0) rectangle (1,2);
  \fill[lake] (0,0) -- plot[domain=0:1,samples=60,variable=\a] (\a,{(sqrt(15)-sqrt(1.5+\a))^2-5.5}) -- (1,0) -- cycle;
  \end{scope}
  \node[letter,sea] at (.5,2.14) {Where the water is};
  \node[anchor=east,sea] at (-.10,.37) {Water};
  \node[anchor=west,slate] at (1.04,1.64) {Land};
\else
  \node[letter,sea] at (.5,2.14) {What we count};
  \fill[lake] (0,0) rectangle (1,1);
  \begin{scope}
    \clip (0,1) rectangle (1,2);
    \fill[sea!21] (0,0) -- plot[domain=0:1,samples=60,variable=\a] (\a,{(sqrt(15)-sqrt(1.5+\a))^2-5.5}) -- (1,0) -- cycle;
    \fill[pattern=north east lines,pattern color=sea] (0,0) -- plot[domain=0:1,samples=60,variable=\a] (\a,{(sqrt(15)-sqrt(1.5+\a))^2-5.5}) -- (1,0) -- cycle;
  \end{scope}
  \begin{scope}
    \clip (0,0) rectangle (1,1);
    \fill[soil] (0,2) -- plot[domain=0:1,samples=60,variable=\a] (\a,{(sqrt(15)-sqrt(1.5+\a))^2-5.5}) -- (1,2) -- cycle;
    \fill[pattern=north west lines,pattern color=clay] (0,2) -- plot[domain=0:1,samples=60,variable=\a] (\a,{(sqrt(15)-sqrt(1.5+\a))^2-5.5}) -- (1,2) -- cycle;
  \end{scope}
  \draw[thin,sea] (.075,1.15)--(-.14,1.32) node[left,align=right] {Water\\omitted};
  \draw[thin,clay] (.88,.65)--(1.12,.51) node[right,align=left] {Land\\included};
\fi
\draw[slate] (0,0) rectangle (1,2) (0,1)--(1,1);
\begin{scope}\clip(0,0) rectangle (1,2);\draw[shore] \arcpath;\end{scope}
\draw[openpt] (.5,1.5) circle (2.15pt);
\fill[ink] (.5,.5) circle (1.75pt);
\ifnum\s=0
  \draw[clay,line width=1.65pt] (.086667,1.126667)--(.246667,1.206667) (.534375,.314375)--(.684375,.404375);
  \node[left=3pt] at (.5,1.5) {$(2,7)$};
  \node[left=3pt] at (.5,.5) {$(2,6)$};
\else
  \node[anchor=west,slate] at (.59,1.5) {0};
  \node[anchor=east,ink] at (.42,.5) {1};
\fi
\end{scope}}
\end{tikzpicture}%
}
\caption[Two mistakes in opposite directions.]{\textbf{Two mistakes in opposite directions.}
The hatching on the right shows water omitted above and land
counted as water below. Between the two squares we have counted
one square unit of water. The lake occupies only about three
fifths of a square unit. Keep an eye on the lower dot. We shall
have some trouble with it.}
\label{fig:shore}
\end{figure}

Put the squares back for a moment. In Figure~\ref{fig:shore} the
center of the lower square is in the lake, although nearly half the
square is on dry land. We have counted all that land as water. In the
square just above it we have left out a little of the lake.

If all we want is the area of the lake, we shall be glad to let the
two mistakes make up for one another as best they can.

Now put two pencil marks on the shore. How much does the stretch
between them contribute to the error in our estimate?

There is a small difficulty. A square has a center, but the center
has no address on the shore. We shall give it one in two different
ways. Each counts every point of the lake once.

We shall want to know the area exactly, if only to see how far
out we are. So let us give our lake a somewhat improbable shape.
The integration, at any rate, will give us no trouble.

\begin{figure}[t]
\centering
\resizebox{.98\linewidth}{!}{\begin{tikzpicture}[font=\sffamily\small,>=Stealth,ink,thick,
                    line join=round,line cap=round]
\begin{scope}[x=.405cm,y=.405cm]
\node[letter,sea] at (7.5,16.9) {All 56 centers};
\fill[lake] (0,0)--(15,0) ..controls (5,0) and (0,5)..(0,15)--cycle;
\foreach \i in {0,1,...,15}{
\draw[guide] (\i,0)--(\i,15) (0,\i)--(15,\i);}
\draw[shore] (15,0)..controls(5,0) and (0,5)..(0,15);
\draw[slate,->] (-.25,0)--(16,0) node[right] {$i$};
\draw[slate,->] (0,-.25)--(0,16) node[above] {$j$};
\foreach \a in {5,10,15}{\node[below] at (\a,0){$\a$};\node[left] at (0,\a){$\a$};}
\node[below left] at (0,0) {0};
\foreach \i/\n in {0/14,1/8,2/6,3/4,4/3,5/2,6/2,7/1,8/1,9/0,10/0,11/0,12/0,13/0,14/0}{
  \foreach \j in {0,...,\n}{\fill[ink] (\i,\j) circle (1.2pt);}}
\draw[dguide,thick] (0,7.5)--(7.5,0);
\draw[slate,thin] (5.8,1.7)--(8,3.8) node[right,fill=white,inner sep=2pt] {$i+j=15/2$};
\draw[sea,->,line width=.95pt] (13.58,1.03)..controls(11.9,1.12)and(10.3,1.36)..(8.74,1.80)
  node[midway,above=5pt,xshift=4pt,fill=white,inner sep=1.15pt,tinylabel] {Increasing $t$};
\draw[ochre] (0,4)--(7.8,11.8) node[right,fill=white,inner sep=2pt] {$j-i=4$};
\foreach \i in {0,1,2}{\fill[clay] (\i,4+\i) circle (2.35pt);}
\draw[clay] (2,6) circle (4.6pt);
\draw[clay,thin] (1.9,6.48)--(1.35,9.7) node[above,fill=white,inner sep=2pt] {$P$};
\end{scope}
\begin{scope}[xshift=9.56cm,yshift=2.44cm,x=1.83333cm,y=1.83333cm]
\node[letter,sea] at (.49,2.4) {At the last center};
\begin{scope}
\clip (-1,-1) rectangle (2,2);
\fill[lake] (-2,-2)--plot[domain=-9:6,samples=35,variable=\u] ({1-.22*\u+.0001*\u*\u},{1+.38*\u+.0001*\u*\u})--(-2,3.4)--cycle;
\draw[shore] plot[domain=-9:6,samples=35,variable=\u] ({1-.22*\u+.0001*\u*\u},{1+.38*\u+.0001*\u*\u});
\draw[ochre] (-1,-1)--(2,2);
\draw[slate,thin,dashed] (0,0)--(1,0) node[midway,below=1pt] {$1/60$} --(1,1) node[pos=.29,left=2pt,inner sep=0pt] {$1/60$};
\end{scope}
\draw[faint,thin] (-1,-1) rectangle (2,2);
\fill[clay] (0,0) circle (2.4pt) node[left=3pt] {$P$};
\draw[openpt] (1,1) circle (2.45pt) node[above=8pt,xshift=1pt,fill=white,inner sep=1pt] {$B$};
\node[sea] at (-.43,1.55) {Water};
\node[slate] at (1.61,.91) {Land};
\node[below] at (.5,-1.10) {$P=(2,6)$};
\end{scope}
\end{tikzpicture}%
}
\caption[Is the last dot in the lake?]{\textbf{Is the last dot in the lake?}
The grid joins the centers of the squares in drawing $15$.
Start at $(0,4)$ and take one step up for every step to the
right. We meet $(1,5)$ and $P=(2,6)$. Only in the enlargement
can we see that we must go another $1/60$ of a step in each
coordinate to reach the shore at $B$. Two of our dots are
already on the side of the dashed tangent containing the origin.}
\label{fig:opening}
\end{figure}
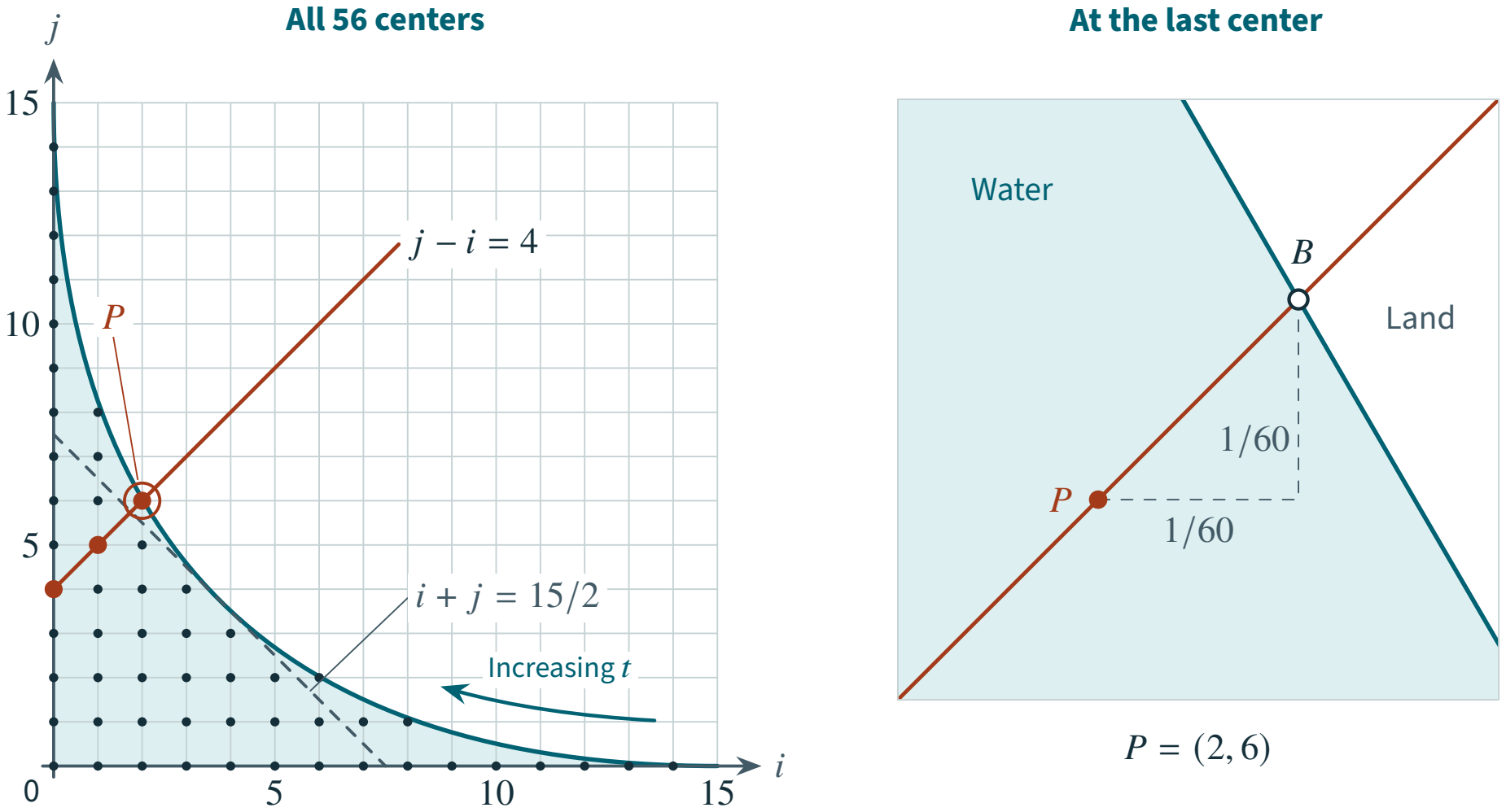

\subsection{Three points on a diagonal}\label{sec:three-points}

Two straight banks meet at right angles. Take them for coordinate
axes and put the centers of the unit squares at the lattice points
$(i,j)$. In drawing number $n$, for $n=1,2,\ldots$, we count the
points in the region
\begin{equation}\label{eq:corner}
 i,j\ge0,\qquad \sqrt i+\sqrt j<\sqrt n .
\end{equation}
The third bank is the parabolic arc
\begin{equation}\label{eq:arc}
 (i,j)=n\big((1-t)^2,t^2\big),\qquad 0\le t\le1 .
\end{equation}
As $t$ increases we walk up the shore from $(n,0)$ to $(0,n)$.
Left and right will refer to the $t$-axis. We count points on
the straight banks and leave out the arc, ends and all.
The area of the lake is
\[
             \int_0^n(\sqrt n-\sqrt x)^2\,dx=\frac{n^2}{6}.
\]
In drawing $15$ we count $56$ square units of water. There are
only $37\half$. Before we blame the parabola, notice that
$15+15-1=29$ of our points lie on the two straight banks. We
shall make allowance for the banks in Section~\ref{sec:diag}.

On the diagonal $j-i=4$ in Figure~\ref{fig:opening} we find just
three points,
\[
                 (0,4),\qquad (1,5),\qquad (2,6).
\]
The last is the lower dot of Figure~\ref{fig:shore}. It has very
little to spare. Since $j-i=15(2t-1)$ on the
parabola, the diagonal meets it at $t=19/30$, at a height of
$15(19/30)^2=6+1/60$. If we count by diagonals, all three points
go to the arc containing $19/30$. For the moment let us take
the arc from $3/5$ to $2/3$.

Now count a point as soon as a tangent cuts it off. Start
with the tangent at $t=1/2$, the dashed line $i+j=15/2$.
There go two of our three points already. What becomes of $(2,6)$?

For a point $(i,j)$ write
\[
 F(t)=ti+(1-t)j-nt(1-t).
\]
If we substitute for $(i,j)$ the point of the parabola with
parameter $s$, we get simply $n(t-s)^2$. Thus the line $F(t)=0$
touches the parabola at $s=t$. For $0<t<1$ the points cut off
on the side of the origin satisfy $F(t)<0$. For $P=(2,6)$ the
test reduces to asking where $(5t-3)(3t-2)$ is negative.
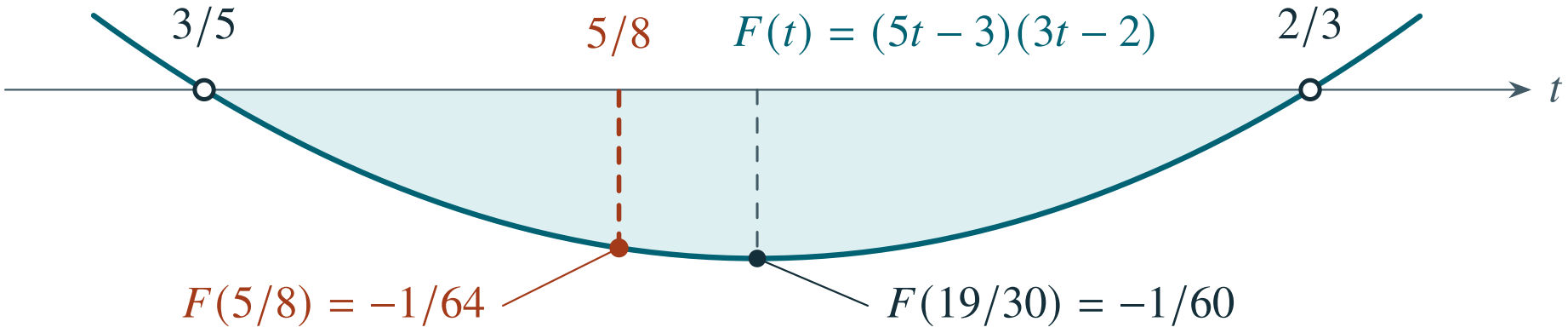
\begin{center}
\resizebox{.98\linewidth}{!}{\begin{tikzpicture}[font=\sffamily\small,>=Stealth,ink,thick,
                    line join=round,line cap=round]
\begin{scope}[x=8.2cm,y=5cm]
\fill[lake] (0,0)--plot[domain=0:1,samples=60,variable=\w] (\w,{\w*(\w-1)})--cycle;
\draw[slate,thin,->] (-.18,0)--(1.20,0) node[right] {$t$};
\draw[shore,domain=-.10:1.10,samples=70,variable=\w] plot(\w,{\w*(\w-1)});
\foreach \x/\tag in {0/{3/5},1/{2/3}}{
\draw[openpt] (\x,0) circle (2pt) node[above=5pt,ink] {$\tag$};}
\draw[ochre,dashed] (.375,-.234375)--(.375,0) node[above=3pt,clay] {$5/8$};
\draw[dguide] (.5,0)--(.5,-.25);
\fill[clay] (.375,-.234375) circle(2pt);
\fill[ink] (.5,-.25) circle(1.85pt);
\draw[thin,clay] (.375,-.234375)--(.27,-.32) node[left] {$F(5/8)=-1/64$};
\draw[thin,ink] (.5,-.25)--(.60,-.32) node[right] {$F(19/30)=-1/60$};
\node[sea] at (.67,.082) {$F(t)=(5t-3)(3t-2)$};
\end{scope}
\end{tikzpicture}%
}
\end{center}
So there was a reason for our choice of the ends. The point lies
on \emph{both} tangents. Any parameter strictly between $3/5$ and
$2/3$ will do. If we add fractions in the way we were once warned
never to add them, we get $(3+2)/(5+3)=5/8$. Sure enough,
\mbox{$F(5/8)=-1/64$}.

\subsection{Two ways of shortening an arc}
We shall see in Section~\ref{sec:farey} what recommends this
curious arithmetic. For the moment let us go on with it, keeping
$2/3$ fixed and bringing its left neighbor closer and closer,
\[
          \frac35,\quad\frac58,\quad\frac7{11},\quad\frac9{14},
          \quad\ldots\quad\longrightarrow\quad\frac23 .
\]
Draw the tangents at $3/5$ and $2/3$. The tangent at $5/8$ cuts
off a little triangle between them (Figure~\ref{fig:cut}).
Count the points in it. Now keep the gap between $5/8$ and $2/3$
and repeat. We shall never return to the gap on the left.
Leave the marks at $5/8$ and $2/3$. We shall want them again.

Start anywhere on the list, at denominator $Q=5,8,11,\ldots$.
The arc has width $1/(3Q)$ in $t$. We take every diagonal meeting
it. Of the cuts inside the arc we follow just the path towards
$2/3$. It will pay us to find out what we have missed.

From the count on each diagonal we subtract its length in lattice
steps and allow half a unit for rounding, except at an exact hit.
From the count in each triangle we subtract its area and a linear
term. We shall work out both allowances. In each experiment we add
the errors over the first $N$ drawings.

In drawing $n$ about $\sqrt n$ neighboring diagonals can have
rounding errors of much the same sign. If they persist in doing
so, we must add up the first $N$ square roots. This suggests
$N^{3/2}$. The $27$ below is the cube of the denominator of $2/3$.
We shall come by it twice.

If we first let $N$ tend to infinity and \emph{then} let $Q$ tend
to infinity, the sums, divided by $N^{3/2}/27$, have precisely the
same limit,
\[
 K=\frac{\zeta(3/2)}{3\pi}=0.27718163\ldots ,
 \qquad \zeta(s)=\sum_{m=1}^{\infty}m^{-s}\quad(s>1).
\]
Now let $Q$ tend to infinity with $N=Q^2$. The limits of the
same normalized sums are
\[
 \begin{array}{c@{\qquad}c@{\qquad}c}
   \text{diagonals}&\text{successive cuts}&\text{difference}\\[3pt]
   5/18&7/36&1/12
 \end{array}
\]
The $1/12$ is large enough to catch the eye. The tiny excess of
$5/18=0.277777\ldots$ over $K$ is easier to miss. In
Section~\ref{sec:dissection} we shall divide the shore into
short arcs, each abutting a rational point. Count by diagonals
and follow any one fraction on one side. The limit is positive.
Yet all the fractions of sufficiently large denominator, taken
together, give a negative limit. The cuts behave quite differently.

\subsection{Why this shore?}

Our choice of a lake may have seemed a little perverse. There is
a way of arriving at its shore in which we have scarcely any choice.

Join $(0,n)$ to $(n,0)$ by a convex polygonal line with lattice
vertices in the triangle bounded by the axes and $i+j=n$.
Choose one of these lines at random, giving each the same chance.
Divide both coordinates by $n$. A theorem of B\'ar\'any
\cite[Theorem~2]{Barany} says that, with probability tending to
one, the whole line lies as close as we please to our shore.

Each edge has a normal with coprime integer coordinates.
So does the tangent at a reduced fraction $a/p$. Its normal is
$(a,p-a)$. Suppose we can afford only normals whose coordinates
add up to at most eight. We can already cut off $(2,6)$.
With seven we cannot. The first tangent tells us just when a
point disappears as we refine a polygonal approximation.
The diagonal tells us where to look for it on the curve.

\subsection{What we shall prove}

The whole curve was studied by Kalinin, Lupercio and Shkolnikov
\cite[Theorem~6.1 and Corollary~6.2]{KLS}. They found the leading
terms of the two means in Theorem~\ref{th:global}. Our question
begins when we put down the two pencil marks.

\emph{Moving both marks.} Stand at a reduced fraction $a/p$ and
measure signed distances in units of $1/(p\sqrt N)$. Read off
the values of a single function $H$ at the two marks. Multiply
the difference by $N^{3/2}/p^3$ and add over all reduced fractions
in $[0,1]$. Theorem~\ref{th:arc} gives the diagonal sum to within
$O(N\log^2(2N))$, wherever we put the marks. Even a fraction
outside the arc has a say.

\emph{Keeping one mark fixed.} Let the other be a Farey neighbor
of denominator $Q>p$. Theorem~\ref{th:channel} follows the
successive cuts towards $a/p$. Equation~\eqref{eq:gap} gives
the difference of the two limiting curves as an area.
We get the twelfth without any Fourier series.

\emph{Keeping all the cuts.} Theorem~\ref{th:between} compares
the sums for every $N,p,Q$ as above. Chord areas and a share
of the exact contacts account for the difference to within
$O(N)$, with an absolute constant. At $2/3$ take $N=Q^2$,
subtract $Q^3/324$ from the difference and divide by $Q^2$.
The limit is $7/324$ from the left and $11/324$ from the right.
Appendix~\ref{sec:dedekind} explains why.

\section{How far does a rational point reach?}\label{sec:diag}

\subsection{The cost of a strict inequality}

Count by columns and the very first thing we must do is round
off a square root, for the height at $i$ is $n+i-2\sqrt{ni}$.
Turn the sheet through $45$ degrees. Eliminating $t$ in
\eqref{eq:arc} gives
\[
 i+j=\frac n2+\frac{(j-i)^2}{2n}.
\]
That settles any doubts about calling our curve a parabola.
Number the diagonals by $k=n+j-i$. On the shore $k=2nt$,
$j=k^2/(4n)$ and $i=(2n-k)^2/(4n)$. Both are rational for integral $k$.

Write $C(n)$ for the number of integer pairs in \eqref{eq:corner}.
Since $0\le i,j<n$, only $0<k<2n$ can contribute. On diagonal
$k$ we have $i=n+j-k$ and count the integers
$\max(0,k-n)\le j<k^2/(4n)$. Include the empty diagonal $k=0$.
The lower ends contribute $1+\cdots+(n-1)$, so
\begin{equation}\label{eq:diagonal}
 C(n)=\sum_{k=0}^{2n-1}\left\lceil\frac{k^2}{4n}\right\rceil
       -\frac{n(n-1)}2 .
\end{equation}
For $n=15$, $k=19$, we are back to counting
the integers in $[4,6+1/60)$. There are three, an excess of $59/60$
over the length of the interval. Lower the top by $1/60$ and the
whole excess disappears.

Slide the upper end uniformly through one lattice step and
the excess averages half a unit. How far off is the average
excess at our prescribed heights? With $\{x\}=x-\lfloor x\rfloor$
and $\mathbf 1$ denoting an indicator, put
\[
 b(x)=
 \begin{cases}
  1/2-\{x\},&x\notin\Z,\\
  0,&x\in\Z .
 \end{cases}
 \qquad
 \lceil x\rceil=x+\half+b(x)-\half\mathbf 1_{x\in\Z}.
\]
Thus $b(6+1/60)=29/60$, whereas $b(6)=0$. We have given $b$
the average of its two limiting values at a jump, as its Fourier
series will insist on doing anyway. It takes the last half unit
in the formula for the ceiling to restore the strict inequality.

Write $m=ds^2$ with $d$ squarefree and put $\kappa(m)=s$.
A prime occurring to exponent $e$ in $m$ must occur to exponent
at least $\lceil e/2\rceil$ in $r$ if $m\mid r^2$. This suffices, so
\begin{equation}\label{eq:roots}
   m\mid r^2\quad\Longleftrightarrow\quad ds\mid r .
\end{equation}
There are $s=\kappa(m)$ such residues modulo $m$. In particular
$4n\mid k^2$ forces $k=2r$ and then $n\mid r^2$, so exactly $\kappa(n)$
of the terms in \eqref{eq:diagonal} need the correction.

For a positive integer $N$ and an interval
$I=[\alpha,\beta]\subset[0,1]$ of positive length put
\[
 A_n(I)=\sum_{k/(2n)\in I}^{*} b\big(k^2/(4n)\big),\qquad
 A(N,I)=\sum_{n\le N}A_n(I).
\]
We have put $k=2n$ back, since $b(n)=0$. The star gives full
weight inside $I$ and half at either end. Two adjacent pieces
thus share the diagonal at their common end.

On each diagonal we subtract its length and half a unit,
restoring the half at an \emph{exact hit}, when the upper end
is a lattice point.

On $[0,1]$ both end values of $b$ vanish. The polynomial
part of \eqref{eq:diagonal} is
\[
 \frac{(2n-1)(2n)(4n-1)}{24n}+n-\frac{n(n-1)}2
       =\frac{n^2}6+n+\frac1{12}.
\]
The first term is the area of our lake. The second allows half
a unit for each of the $n$ lattice steps along each straight bank.
Subtracting both gives
\begin{equation}\label{eq:C}
 D_n:=C(n)-\frac{n^2}6-n
          =\frac1{12}+A_n([0,1])-\frac{\kappa(n)}2 .
\end{equation}
For $n=15$ this leaves $56-37\half-15=3\half$.

Have we already found the $1/12$ of Section~\ref{sec:start}?
This one gives only $N/12$ in $N$ drawings. We need a term of
order $N^{3/2}$. Even the exact hits cannot supply it, since
we can count \emph{all} square divisors and still have
\begin{equation}\label{eq:ksum}
  \sum_{m\le X}\kappa(m)
   \le \sum_{s\le\sqrt X}s\lfloor X/s^2\rfloor
   \le X(1+\log X) \qquad(X\ge1).
\end{equation}

Integrate $2b$ from $0$ to $y$. We get $f(y)=\{y\}(1-\{y\})$,
a continuous function of period one and mean $1/6$, with
derivative $2b$ between the integers. We shall meet it again
on the graph paper.

\subsection{Two averages over residues}

What can the diagonal through $2/3$ itself contribute?
Even if we had one in every drawing, at most $N/2$ in absolute
value. Where are we to find enough neighbors to reach $N^{3/2}$?

Complete the square about any reduced fraction $r=a/p$, writing
$d=|k-2nr|$. The identity
\begin{equation}\label{eq:localphase}
 \frac{k^2}{4n}=\frac{ak}{p}-\frac{na^2}{p^2}+\frac{d^2}{4n}
\end{equation}
lets us move a distance of order $\sqrt n$ in one residue class
of $k$ modulo $p$ before the last term changes by one. The first
two together stay put modulo one.

Look a distance $x/(p\sqrt N)$ along the shore, with $x>0$.
Since $t=k/(2n)$ we have $d\le 2nx/(p\sqrt N)$. Put $s=n/N$,
$v=pd/(2\sqrt n)$. The condition becomes $v\le x\sqrt s$.
Two averages over residues will turn the argument of $b$ into
$v^2$. For real $x$ put
\begin{equation}\label{eq:H}
 H(x)=2\int_0^1\sqrt s\int_0^{x\sqrt s} b(v^2)\,dv\,ds .
\end{equation}
The inner integral runs across the diagonals of one drawing,
the outer through the pile of drawings. We have $H(0)=0$ and $H$
is odd. We write $U=O(V)$ or $U\ll V$ if $|U|\le CV$, with
subscripts listing the parameters on which $C$ may depend.

\begin{proposition}[A short arc]\label{prop:short}
Fix $L>0$ and a reduced fraction $r=a/p\in[0,1]$ with $p>0$.
Let $-L\le u<v\le L$ and suppose that
\[
 I=\left[r+\frac{u}{p\sqrt N},\ r+\frac{v}{p\sqrt N}\right]
     \subset[0,1].
\]
Then, uniformly in $u$ and $v$,
\begin{equation}\label{eq:short}
 A(N,I)=\frac{N^{3/2}}{p^3}\big(H(v)-H(u)\big)+O_{p,L}(N).
\end{equation}
In particular $H(x)=x/2-2x^3/9$ for $0\le x\le1$.
\end{proposition}

\begin{proof}
Thanks to the stars and the oddness of $H$, it will do to go a
distance $\eta=x/(p\sqrt N)$ from $r$ on one side, with $0<x\le L$.
For an interval straddling $r$ we add two such answers, and for
one lying entirely on one side we take their difference.

Fix $n$ and take one class $k\equiv c\pmod p$. As we move away
from $r$ the distances $d=|k-2nr|$ in this class increase by $p$.
By \eqref{eq:localphase} this class contributes
\[
 \frac1p\int_0^{2n\eta}
 b\!\left(\frac{ac}{p}-\frac{na^2}{p^2}+\frac{z^2}{4n}\right)\,dz
       +O_{p,L}(1)
\]
to $A_n(I)$. The spacing supplies the first factor $1/p$.
Indeed the argument travels at most $n\eta^2\le L^2/p^2$.
Between successive jumps the integrand is monotone and bounded
by $1/2$, so upper and lower rectangle sums differ by $O(1)$
after division by the spacing. End weights and samples at the
boundedly many jumps cost $O_L(1)$.

Add the $p$ translates and we get our sawtooth back, drawn
on a finer scale. This is the \emph{multiplication formula}.
Indeed, the fractional parts of $y+j/p$ for
$0\le j<p$ are the numbers $(\{py\}+j)/p$ in some order, so
\[
 \sum_{j=0}^{p-1}b(y+j/p)=b(py).
\]
At a jump exactly one term on the left takes the midpoint value,
as does the right side. For $a/p=2/3$, for instance, the three
classes of $k$ give $b(y),b(y+2/3),b(y+1/3)$ in that order.
Their sum is $b(3y)$. In general multiplication by $a$ permutes
the residues. Summing the integrals and putting
$z=2\sqrt n\,w$ gives
\[
 A_n(I)=\frac{2\sqrt n}{p}\int_0^{\eta\sqrt n}
             b(pw^2-na^2/p)\,dw+O_{p,L}(1).
\]
Can we play the same trick with $n$? It occurs in three places.
In a block of $p$ drawings beginning at $m$ replace both copies
of $\sqrt n$ by $\sqrt m$, leaving $-na^2/p$ alone. For $m\le n$
and $|g|\le1/2$,
\[
 \left|\sqrt n\int_0^{\eta\sqrt n}g
            -\sqrt m\int_0^{\eta\sqrt m}g\right|
 \le \frac{\eta}2(\sqrt n+\sqrt m)(\sqrt n-\sqrt m).
\]
Use the same $g(w)=b(pw^2-na^2/p)$ in both integrals.
Including the factor $2/p$, a block costs at most
$(\eta/p)\sum_{j=0}^{p-1} j=\eta(p-1)/2$. Since $\gcd(a^2,p)=1$,
\[
 \frac1p\sum_{n=m}^{m+p-1}b(pw^2-na^2/p)=\frac1p b(p^2w^2).
\]
There is the second $1/p$. Restore the square roots at the same
cost and put $v=pw$ for the third. The incomplete block costs
$O_{p,L}(\sqrt N)$ either way, with fewer than $p$ drawings of
at most $2n\eta+1$ samples each or a comparable integral. Thus
\[
 A(N,I)=\frac2{p^3}\sum_{n\le N}\sqrt n
              \int_0^{x\sqrt{n/N}} b(v^2)\,dv+O_{p,L}(N).
\]
Use the same estimate once more, with $g(v)=b(v^2)$ and
$\eta$ replaced by $x/\sqrt N$. Replacing the $n$th summand by
its integral over $[n-1,n]$ costs at most $x/(2\sqrt N)$ before
the factor $2/p^3$. Rescale the interval $[0,N]$ to $[0,1]$
and we have \eqref{eq:short} by \eqref{eq:H}. For $x\le1$ we
integrate $1/2-v^2$ directly, ignoring the values at isolated points.
\end{proof}

\begin{figure}[htbp]
\centering
\resizebox{.98\linewidth}{!}{\begin{tikzpicture}[font=\sffamily\small,>=Stealth,ink,thick,
                    line join=round,line cap=round]
\begin{scope}[x=10cm,y=12.8cm,xshift=0cm]
\draw[clay!30,line width=4.8pt,domain=-1:-.5,samples=36,variable=\u] plot(\u,{.5*\u-2*\u*\u*\u/9});
\draw[slate,thin,->] (-1.07,0)--(.09,0) node[right] {$z$};
\draw[slate,thin,->] (0,-.32)--(0,.085) node[above] {$H(z)$};
\draw[shore,domain=-1:0,samples=60,variable=\u] plot(\u,{.5*\u-2*\u*\u*\u/9});
\draw[dguide] (-1,0)--(-1,-.277778)--(0,-.277778) node[right] {$-5/18$};
\draw[dguide] (-.5,0)--(-.5,-.222222)--(0,-.222222) node[right] {$-2/9$};
\foreach \x/\y/\val in {-1/-.277778/-1,-.5/-.222222/{-1/2},0/0/0}{
\fill[sea] (\x,\y) circle(2.35pt);
\node[above=2pt,fill=white,inner sep=1.5pt] at (\x,0) {$\val$};}
\node[clay,letter] at (-.74,-.093) {Interval B};
\draw[ochre,<->] (-.22,-.277778)--(-.22,-.222222);
\node[left=2pt,clay] at (-.22,-.25) {$1/18$};
\draw[dguide] (-1,-.282)--(-1,-.48) (-.5,-.23)--(-.5,-.48) (0,-.28)--(0,-.48);
\draw[sea,line width=2pt] (-1,-.372)--(0,-.372);
\draw[clay,line width=2pt] (-1,-.45)--(-.5,-.45);
\foreach \x in {-1,0}{\fill[sea] (\x,-.372) circle (2.4pt);}
\foreach \x in {-1,-.5}{\fill[clay] (\x,-.45) circle (2.4pt);}
\node[left=3pt,sea] at (-1,-.372) {A};
\node[left=3pt,clay] at (-1,-.45) {B};
\foreach \x/\v in {-1/{5/8},-.5/{31/48},0/{2/3}}{\node[below=1pt] at (\x,-.485) {$\v$};}
\draw[dguide] (-.8,-.342)--(-.8,-.48) node[below=3pt,ink] {$19/30$};
\node[left=6pt] at (-1.03,-.51) {$t$};
\node[right] at (.04,-.51) {$N=64$};
\end{scope}
\end{tikzpicture}%
}
\caption[What if we stop short of $2/3$?]{\textbf{What if we stop short of $2/3$?}
Use the upper scale $z=3\sqrt N(t-2/3)$. For interval A the
change in height is $0-(-5/18)=5/18$. For B it is
$-2/9-(-5/18)=1/18$, though $2/3$ lies outside. These are
\emph{limits} in units of $N^{3/2}/27$. The lower scale is
for $N=64$. Our diagonal at $19/30$ meets both arcs. The sums
at $64$ in these units are $0.17971$ and $-0.00313$
to five places. For B even the sign is different.}
\label{fig:window}
\end{figure}
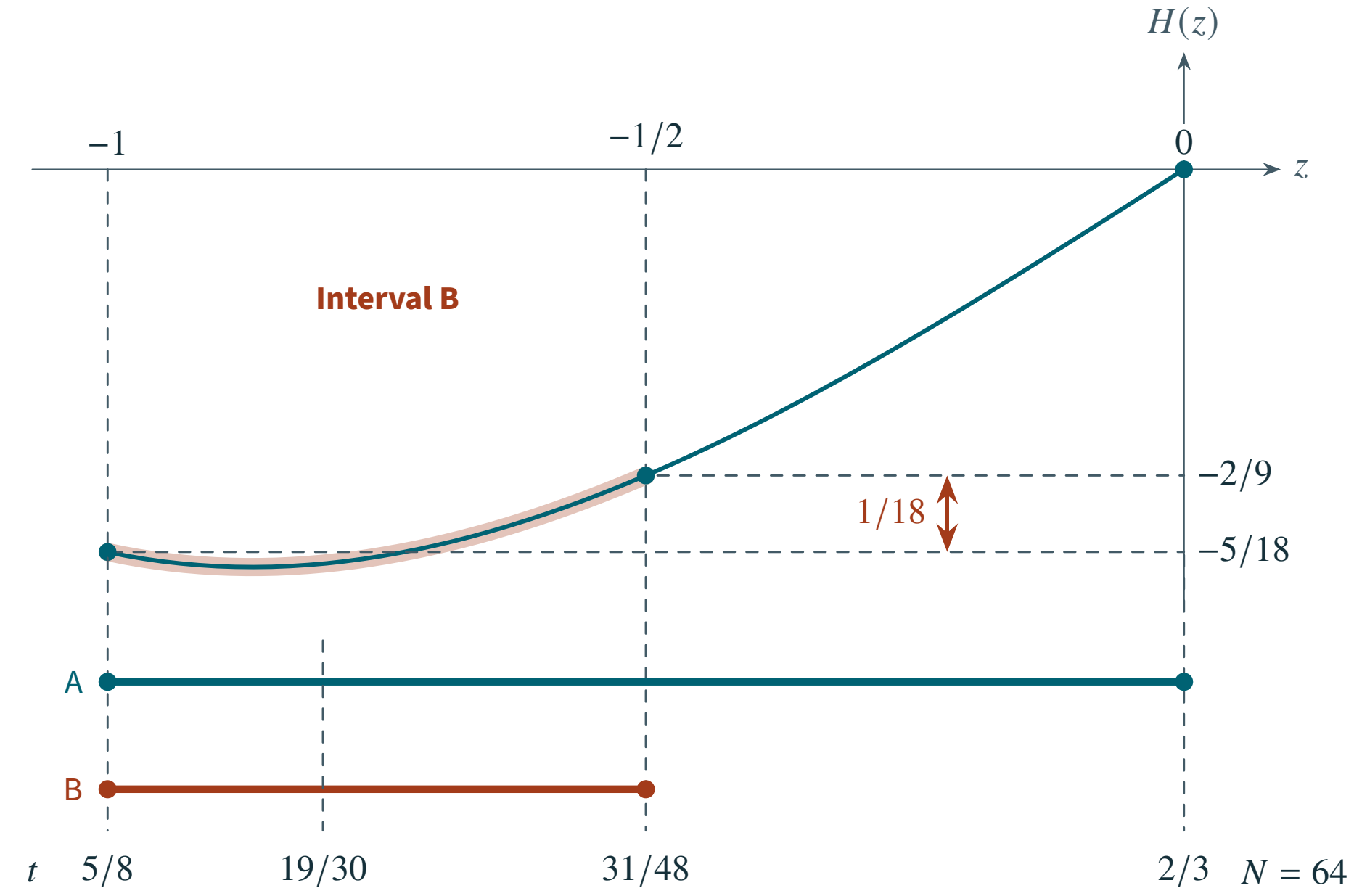

Start a distance $1/(3\sqrt N)$ to the left of $2/3$ and go
halfway towards it. We have taken $u=-1$, $v=-1/2$. We miss
$2/3$ altogether and still get $1/18$ in units of $N^{3/2}/27$
(Figure~\ref{fig:window}). In looking for a formula valid on
a long arc we had better look a little beyond its ends.

\subsection{An interval with two moving ends}

For $I=[\alpha,\beta]$ and $r=a/p$ in lowest terms write
\[
 \Delta_r(N,I)=H\big(p\sqrt N(\beta-r)\big)
                   -H\big(p\sqrt N(\alpha-r)\big).
\]
Can we add all these contributions? Our elementary estimate
allowed its error to depend on the denominator.

\begin{theorem}[The bias on an arc]\label{th:arc}
Uniformly for $0\le\alpha<\beta\le1$, with $I=[\alpha,\beta]$,
\begin{equation}\label{eq:uniform}
 A(N,I)=N^{3/2}
 \sum_{\substack{r=a/p\in[0,1]\\\gcd(a,p)=1}}
 \frac{\Delta_r(N,I)}{p^3}+O(N\log^2(2N)).
\end{equation}
The error constant is absolute. The function $H$ is bounded and
$H(x)=K+O(x^{-3})$ for $x\ge1$.
\end{theorem}

The series converges absolutely by comparison with
$\sum_{p\ge1}(p+1)/p^3$. On a sufficiently short interval
the error may exceed the answer. Near a fixed fraction
\eqref{eq:short} is sharper.

\subsection{An interval drawn once and for all}

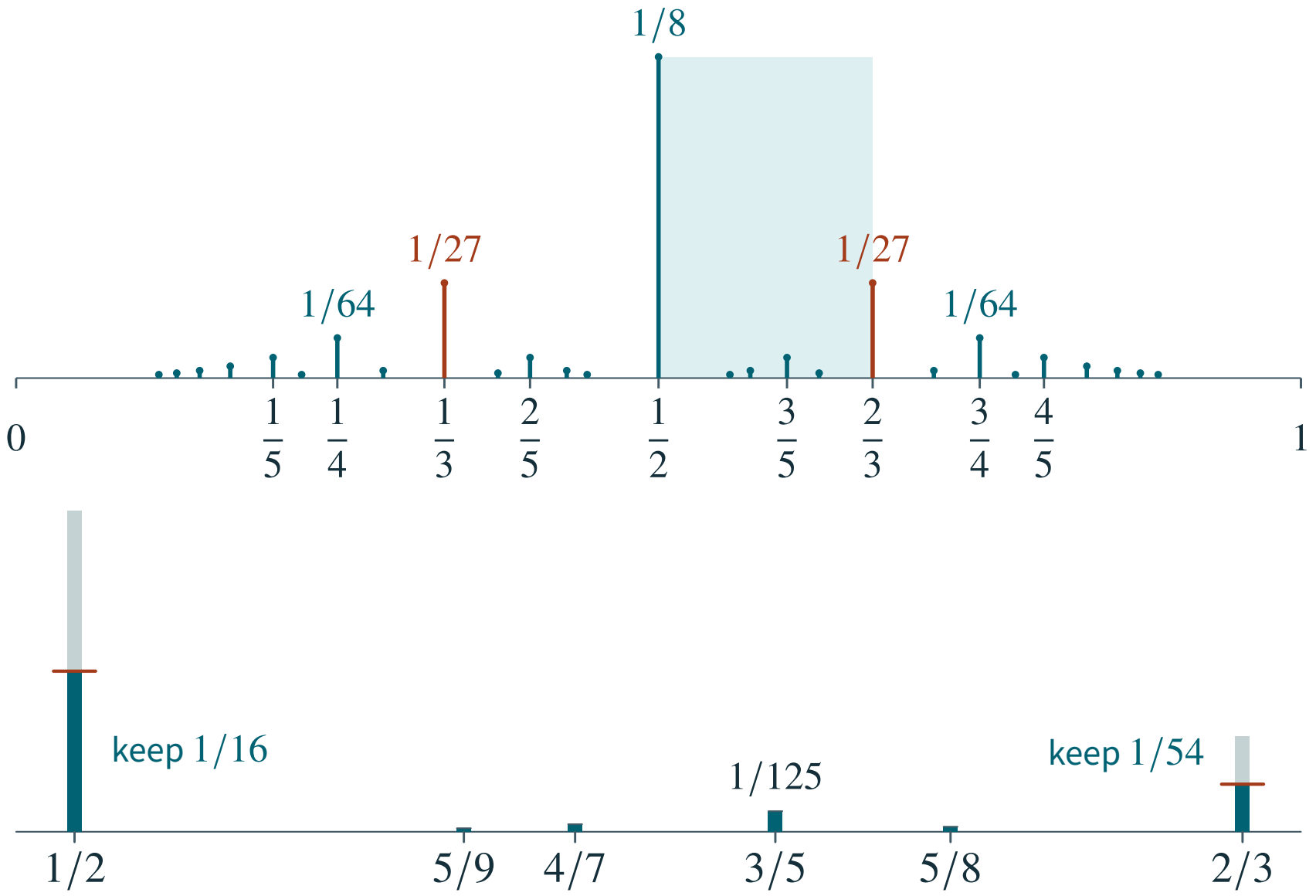
\begin{figure}[htbp]
\centering
\begin{tikzpicture}[x=11cm,y=22cm,font=\small,ink]
\fill[lake] (.5,0) rectangle ({2/3},.125);
\draw[slate,thin] (0,0)--(1,0);
\foreach \x in {0,1} {
 \draw[slate,line width=.55pt] (\x,0)--++(0,-.004)
   node[ink,below=2pt,inner sep=0pt] {$\vphantom{\dfrac12}\x$};
}
\foreach \p/\a in {9/1,9/2,9/4,9/5,9/7,9/8,8/1,8/3,8/5,8/7,7/1,7/2,7/3,7/4,7/5,7/6,6/1,6/5,5/1,5/2,5/3,5/4,4/1,4/3,3/1,3/2,2/1} {
  \def\barcolor{sea}
  \ifnum\p=3\def\barcolor{clay}\fi
  \draw[\barcolor,line width=1.05pt] (\a/\p,0)--(\a/\p,{1/(\p*\p*\p)});
  \fill[\barcolor] (\a/\p,{1/(\p*\p*\p)}) circle (.92pt);
  \ifnum\p<6
    \draw[slate,line width=.55pt] (\a/\p,0)--++(0,-.004)
      node[ink,below=2pt,inner sep=0pt] {$\dfrac{\a}{\p}$};
  \fi
}
\node[above,sea] at (.5,.125) {$1/8$};
\foreach \a in {1,2} {\node[above,clay] at (\a/3,{1/27}) {$1/27$};}
\foreach \a in {1,3} {\node[above,sea] at (\a/4,{1/64}) {$1/64$};}
\end{tikzpicture}\par\medskip
\begin{tikzpicture}[font=\sffamily\small,>=Stealth,ink,thick,
                    line join=round,line cap=round]
\begin{scope}[x=10cm,y=22cm]
\draw[slate,thin] (-.05,0)--(1.05,0);
\foreach \x/\p/\tag in {0/2/{1/2},.333333/9/{5/9},.428571/7/{4/7},.6/5/{3/5},.75/8/{5/8},1/3/{2/3}}{
 \pgfmathsetmacro{\h}{1/(\p*\p*\p)}
 \fill[sea] (\x-.006,0) rectangle (\x+.006,\h);
 \ifnum\p>3
 \draw[slate,line width=.4pt] (\x-.006,\h)--(\x+.006,\h);
 \fi
 \ifnum\p<4
 \fill[faint] (\x-.006,0.5*\h) rectangle (\x+.006,\h);
 \draw[clay] (\x-.018,0.5*\h)--(\x+.018,0.5*\h);
 \fi
 \draw[slate,line width=.55pt] (\x,0)--++(0,-.004)
   node[ink,below=2pt,inner sep=0pt,font=\normalsize] {$\tag$};}
 \node[sea,right] at (.019,.03125) {keep $1/16$};
 \node[sea,left] at (.98,.03) {keep $1/54$};
 \node[above] at (.6,.008) {$1/125$};
\end{scope}
\end{tikzpicture}%
\caption[How much of a bar do we keep?]{\textbf{How much of a bar do we keep?}
In units of $2K$ a reduced fraction of denominator $p$ has weight
$1/p^3$. Above we have drawn the interior fractions up to
denominator nine. Below we have stretched the interval from $1/2$
to $2/3$ horizontally. We keep all of $1/125$ at $3/5$, but only
$1/16$ and $1/54$ at the two ends.}
\label{fig:weights}
\end{figure}

Continue Figure~\ref{fig:weights} indefinitely. Any interval
we draw contains infinitely many bars of finite total height.

\begin{corollary}\label{cor:fixed}
Fix $I=[\alpha,\beta]\subset[0,1]$ of positive length. Giving
each rational endpoint half weight in the starred sum, we have
\begin{equation}\label{eq:atomic}
 \lim_{N\to\infty}\frac{A(N,I)}{N^{3/2}}
   = 2K\sum_{\substack{a/p\in I\\ \gcd(a,p)=1}}^{*}\frac1{p^3}.
\end{equation}
More precisely, for every $B\ge1$ the error before division by
$N^{3/2}$ is $O(N\log^2(2N)+B^3)$ uniformly over all intervals
with rational endpoints of denominators at most $B$. The constant
is absolute, even when $B$ and the endpoints vary with $N$.
\end{corollary}

\begin{proof}
An interior fraction gives $K-(-K)=2K$, one at an endpoint gives
$K-0$ or $0-(-K)$, and one outside gives zero in the limit.
The sum of $(p+1)/p^3$ converges, so the tail is uniformly small.
For an endpoint $\gamma$ of denominator at most $B$ and $a/p\ne\gamma$,
we have $p|\gamma-a/p|\ge1/B$ by cross multiplication. Replacing
$H$ there by its limiting value costs $O((B/\sqrt N)^3)$, using
boundedness if $B>\sqrt N$. Sum with weights $p^{-3}$.
\end{proof}

Did we get half a bar at an endpoint because we gave it half
weight to begin with? Counting both end samples in full would
change $A(N,I)$ by at most $N$. The half in \eqref{eq:atomic}
comes from the equal division of the contribution of an interior
fraction $r=a/p$ between its two sides. Indeed,
\begin{equation}\label{eq:oneside}
 \lim_{\eta\downarrow0}\lim_{N\to\infty}
 \frac{A(N,[r-\eta,r])}{N^{3/2}}=\frac K{p^3},
\end{equation}
and likewise from the right. Every other fraction eventually
leaves the interval, and the same tail bound applies.

Interchange the limits. For fixed $N$ only samples at $r$ survive,
a total of $O(N)$. Divide by $N^{3/2}$ and let $N$ grow. We get
zero. Between the two experiments lies Proposition~\ref{prop:short}.

The proof of Theorem~\ref{th:arc} occupies Section~\ref{sec:frequency}.
In the meantime we have a point to account for.

\section{Which tangent gets the point?}\label{sec:farey}

If all we wanted was a tangent that cut off $(2,6)$, we could
have taken the one at $19/30$, where our diagonal meets the parabola.
Why did we go to the trouble of finding $5/8$?

The fractions $3/5$ and $2/3$ occur side
by side in the first list in John Farey's letter of 1816 \cite{Farey}.
In looking over Henry Goodwyn's tables of decimal quotients, Farey
had noticed that, of any three consecutive fractions, the middle one
could be recovered by adding the numerators and the denominators of
the other two and reducing if necessary. He asked for a proof.
Haros had already used such a rule to \emph{construct}
a table in 1802 \cite[pp.~65--66]{BA}.

Farey's first list allows denominators up to five. How far can we
raise the bound before $3/5$ and $2/3$ cease to be neighbors?
If $3/5<c/d<2/3$, both $5c-3d$ and $2d-3c$ are positive integers,
and on eliminating $c$ we find
\[
 d=3(5c-3d)+5(2d-3c)\ge 3+5.
\]
At eight we have just room for both integers to be one. This gives
$5/8$, the unique parameter of least denominator that will do.

\subsection{The first separating tangent}

Starting with $0/1$ and $1/1$, insert between each pair of
neighbors $a/p<b/q$ their \emph{mediant} $(a+b)/(p+q)$, and
repeat. This is the Stern--Brocot subdivision \cite{Hatcher}.
Both new pairs inherit $bp-aq=1$ since
$p(a+b)-a(p+q)=bp-aq=b(p+q)-q(a+b)$.
In particular the mediant is reduced. For $a/p<c/d<b/q$,
\[
 (c,d)=(bd-cq)(a,p)+(cp-ad)(b,q),
\]
so $d\ge p+q$ with equality only at the mediant. Stop subdividing
a gap when $p+q>M$. The sums increase strictly along each branch,
so we stop, and the inequality shows we have missed no reduced
fraction of denominator at most $M$. The resulting list is the
\emph{Farey sequence of order $M$}.

For a point of the lake, integral or otherwise, put $k=n+j-i$.
Completing the square gives
\begin{equation}\label{eq:vertex}
 F(t)=ti+(1-t)j-nt(1-t)
     =j-\frac{k^2}{4n}+n\left(t-\frac{k}{2n}\right)^2 .
\end{equation}
By Section~\ref{sec:diag}, $0<k<2n$ and $j<k^2/(4n)$, whereas
$F(0)=j$ and $F(1)=i$ are nonnegative. The parameters of the tangents
that cut off our point thus form an open interval centered at
its diagonal address $k/(2n)$.

If a mediant misses this interval, even by landing on an end,
we need pursue only one child. The gaps shrink to zero since
$1/(pq)\le1/(p+q-1)$. Eventually we find parents with
\begin{equation}\label{eq:first}
 F(a/p)\ge0,\qquad F(b/q)\ge0,\qquad
 F\big((a+b)/(p+q)\big)<0.
\end{equation}
Conversely these inequalities put the open interval between
the parents and across their mediant. This forces every earlier
choice and gives the unique separator of least denominator.

\subsection{The point becomes the origin}

Turn the question around. Given two parents,
which points go to their mediant? At $n=15$ the tangents at $3/5$
and $2/3$ have equations $3i+2j=18$ and $2i+j=10$. Adding, we get
the left side of the new equation $5i+3j=225/8$ exactly, but on
the right we fall short by $225/8-18-10=1/8$. If we take
$\xi=3i+2j-18$ and $\eta=2i+j-10$ as coordinates, the new cut
is therefore the little triangle of Figure~\ref{fig:cut}, with
our point $(2,6)$ at the origin.

\begin{figure}[htbp]
\centering
\begin{tikzpicture}[font=\sffamily\small,>=Stealth,ink,thick,
                    line cap=round,line join=round]
\begin{scope}[x=4cm,y=6.28cm]
  \draw[slate,->] (.115,.395)--(.115,.533)
    node[above=2pt,inner sep=0pt,ink] {$5i+3j$};
  \draw[slate,->] (.115,.395)--(.332,.395)
    node[right=2pt,inner sep=0pt,ink] {$i$};
  \fill[soil] (-.125,.125)--(0,0)--(.25,.125)--cycle;
  \draw[shore] (-.53515625,.59375)
    .. controls (-.14453125,-.03125) and (.32421875,-.03125)
    .. (.87109375,.59375);
  \draw[slate] (-.575,.575)--(.041,-.041);
  \draw[slate] (-.082,-.041)--(.895,.4475);
  \draw[ochre,dashed] (-.575,.125)--(.895,.125);
  \node[slate,below left,inner sep=2pt] at (-.394,.394) {$2/3$};
  \node[slate,below right,inner sep=2pt] at (.716,.358) {$3/5$};
  \node[clay,below] at (.768,.125) {$5/8$};
  \draw[openpt] (-.125,.125) circle (1.7pt) (.25,.125) circle (1.7pt);
  \foreach \u/\v in {-.333333/.333333,.109375/.125,.4/.2}
    \path[draw=white,line width=.55pt,fill=sea] (\u,\v)
      ++(0,3.3pt)--++(3.3pt,-3.3pt)--++(-3.3pt,-3.3pt)
      --++(-3.3pt,3.3pt)--cycle;
  \fill[ink] (0,0) circle (2.1pt) node[below=7pt] {$P=(2,6)$};
\end{scope}
\draw[slate,->] (3.91,1.57)--(4.74,1.57);
\begin{scope}[shift={(5.60cm,0)},x=3cm,y=3cm]
  \fill[soil] (0,0)--(1,0)--(0,1)--cycle;
  \draw[slate,->] (-.07,0)--(1.24,0) node[right] {$\xi$};
  \draw[slate,->] (0,-.07)--(0,1.24) node[above] {$\eta$};
  \draw[ochre,dashed] (1,0)--(0,1);
  \draw[openpt] (1,0) circle (1.7pt) (0,1) circle (1.7pt);
  \fill[ink] (0,0) circle (2.1pt) node[below=7pt] {$P=(0,0)$};
  \node[left=2pt] at (0,1) {$\tfrac18$};
  \node[below=2pt] at (1,0) {$\tfrac18$};
  \node[clay,rotate=-45,above=2pt] at (.5,.5) {$\xi+\eta=\tfrac18$};
\end{scope}
\end{tikzpicture}%
\caption[How can a triangle this small contain a lattice point?]{\textbf{How can a triangle this small contain a lattice point?}
The old tangents meet at $P=(2,6)$. On the left we plot
$5i+3j$ against $i$ to make the new tangent horizontal.
The diamonds mark the contacts. On the right the old tangents
have become the axes. Both coordinates of every lattice point
are integers in this example. The triangle has room for the
origin alone. Its dashed edge is excluded.}
\label{fig:cut}
\end{figure}

In general the normals $\lambda=(a,p-a)$ and $\mu=(b,q-b)$
are primitive, that is, each has relatively prime coordinates.
Their sum is the primitive normal at the mediant.
Write $\gamma_\lambda=a(p-a)/p$, and similarly for $\mu$ and
$\lambda+\mu$. Our new coordinates are
\[
 \xi=pF(a/p)=\lambda\cdot(i,j)-n\gamma_\lambda,\qquad
 \eta=qF(b/q)=\mu\cdot(i,j)-n\gamma_\mu .
\]
Write $\gamma_\lambda=a-a^2/p$. The linear terms cancel in
the difference
\begin{equation}\label{eq:defect}
 \gamma_{\lambda+\mu}-\gamma_\lambda-\gamma_\mu
 =\frac{a^2}p+\frac{b^2}q-\frac{(a+b)^2}{p+q}
 =\frac{(bp-aq)^2}{pq(p+q)}=\frac1{pq(p+q)}.
\end{equation}
After multiplication by $n$ this gives the side of the triangular
\emph{cell} in \eqref{eq:first},
\begin{equation}\label{eq:tri}
 \xi,\eta\ge0,\qquad \xi+\eta<u,\qquad u=\frac{n}{pq(p+q)} .
\end{equation}
The whole triangle lies in the lake.
By \eqref{eq:first} both roots of $F$ lie between the parents,
endpoints included, so $j=F(0)\ge0$ and $i=F(1)\ge0$. At the
mediant $t$ we have $0<t<1$ and $F(t)<0$. Now
\[
       (\sqrt i+\sqrt j)^2\le\frac{i}{1-t}+\frac jt<n.
\]
The first inequality is Cauchy's, and the second is just $F(t)<0$
after division by $t(1-t)$.

The matrix with rows $\lambda,\mu$ has determinant $-1$.
It preserves area and maps $\Z^2$ onto itself. In the new quadrant
the lattice becomes $(\xi_0,\eta_0)+\Z_{\ge0}^2$, where
\[
 \xi_0=\{-n\gamma_\lambda\}=\{na^2/p\},\qquad
 \eta_0=\{-n\gamma_\mu\}=\{nb^2/q\}.
\]
Write $M_{p,q}(n)$ for the number of these points in the cell.
For $s,t$ nonnegative integers, $(\xi_0+s,\eta_0+t)$ qualifies
precisely when $s+t\le m-1$, where
\begin{equation}\label{eq:count}
 m=\lceil u-\xi_0-\eta_0\rceil,\qquad M_{p,q}(n)=\frac{m(m+1)}2 .
\end{equation}
For $m>0$ the rows have lengths $m,m-1,\ldots,1$. Since
$u-\xi_0-\eta_0>-2$, an empty cell gives $m=0$ or $-1$, and the formula
conveniently takes care of both.

\subsection{Counting several drawings at once}

Each time we draw the parabola the graph paper slips a little
under our triangle. Give each point a third coordinate to say
\emph{in which drawing} we counted it.

\begin{lemma}\label{lem:coins}
Put $r=p+q$. Then $M_{p,q}(n)$ counts the solutions of
\begin{equation}\label{eq:coins}
 qrX+prY+pqZ=n,\qquad X,Y\in\Z_{\ge0},\quad Z\in\Z_{\ge1}.
\end{equation}
In particular the first point appears at $n=pq$.
\end{lemma}

\begin{proof}
Put $X=p\xi$, $Y=q\eta$. The shifts require
$X\equiv na^2\pmod p$ and $Y\equiv nb^2\pmod q$.
Since $aq\equiv-1\pmod p$ and $bp\equiv1\pmod q$, these say
\[
 qrX\equiv n\pmod p,\qquad prY\equiv n\pmod q.
\]
Thus $n-qrX-prY$ is divisible by $pq$ as $\gcd(p,q)=1$.
The strict inequality in \eqref{eq:tri} makes it positive, say
$pqZ$. Conversely \eqref{eq:coins} gives both congruences and
the inequality. The least possible $n$ comes from $(0,0,1)$.
\end{proof}

For Figure~\ref{fig:cut} the equation reads $24X+40Y+15Z=15$.
It is the condition $Z\ge1$ that remembers which edge we left out.
Notice also that interchanging $p,q$ leaves the count unchanged.

\subsection{What to subtract from a cut}

Write $m=u+\delta$ in \eqref{eq:count}. After subtracting the
area $u^2/2$ we are left with a linear term $(1/2+\delta)u$
and a bounded remainder. The rounding error
$\{\xi_0+\eta_0-u\}$ in the ceiling is just the shift of the
third tangent by \eqref{eq:defect}. Thus
\[
 \delta=\theta_0-\xi_0-\eta_0,\qquad \theta_0=\{-n\gamma_{\lambda+\mu}\}.
\]
Since $\gcd(a,p)=1$, the shift $\xi_0$ visits
$0,1/p,\ldots,(p-1)/p$ once in $p$ drawings. Likewise for
$\eta_0,\theta_0$ with periods $q,p+q$. Averaging over a common period gives
\[
 \bar\delta=\frac{p+q-1}{2(p+q)}-\frac{p-1}{2p}-\frac{q-1}{2q},
 \qquad
 c_{p,q}:=1+2\bar\delta=\frac1p+\frac1q-\frac1{p+q}.
\]
Subtract the area and the mean linear term to get
\begin{equation}\label{eq:cell}
 \begin{aligned}
 T_{p,q}(n)&=M_{p,q}(n)-\frac{u^2}2-\frac{u}2c_{p,q}\\
           &=u(\delta-\bar\delta)+B(\delta),\qquad
               B(v)=\frac{v(v+1)}2 .
 \end{aligned}
\end{equation}
For our one point, $u=1/8$, $c_{5,3}=49/120$ and
$T_{5,3}(15)=29/30$. The diagonal through it had three points
and gave us just half as much, $29/60$. We have averaged only
the coefficient of $u$. To see what we have achieved by doing so,
let us put the cells back together.

\begin{proposition}\label{prop:reconstruction}
In drawing $n$ take a gap with parent denominators $p,q$.
For all the cuts with mediant strictly inside this gap, the
areas and the linear allowances in \eqref{eq:cell} sum respectively to
\[
  \frac{n^2}{6p^3q^3}\qquad\text{and}\qquad
  \frac n2 W(p,q),\qquad W(p,q)=\frac{p^{-2}+q^{-2}}{pq}.
\]
For the whole shore we have the absolutely convergent identity
\begin{equation}\label{eq:reconstruct}
 D_n=\sum_{\substack{p,q\ge1\\\gcd(p,q)=1}}T_{p,q}(n).
\end{equation}
\end{proposition}

\begin{proof}
The pairs are ordered. Starting at $(1,1)$, we pass from $(p,q)$
to $(p,p+q)$ and $(p+q,q)$. Subtracting the smaller entry from the larger undoes
the last step and takes every coprime pair uniquely back to $(1,1)$.

The counts add up to $C(n)$, with only $pq\le n$ contributing.
A gap of length $d=1/(pq)$ splits into lengths
$d_1=1/[p(p+q)]$ and $d_2=1/[q(p+q)]$. Now
\[
 \frac{n^2}6(d^3-d_1^3-d_2^3)
   =\frac{n^2}2\,d d_1 d_2=\frac{u^2}2.
\]
There is the area of our triangle. The remaining lengths sum
to $d$ and their maximum tends to zero, so the sum of their
cubes tends to zero. The triangles in this gap thus have total area $n^2d^3/6$.

For the linear term weight the length by $p^{-2}+q^{-2}$.
The loss at a split is
\[
 \begin{aligned}
 &W(p,q)-W(p,p+q)-W(p+q,q)\\
 &\quad=\frac{q^{-2}-(p+q)^{-2}}{p(p+q)}
       +\frac{p^{-2}-(p+q)^{-2}}{(p+q)q}
       =\frac{c_{p,q}}{pq(p+q)} .
 \end{aligned}
\]
For the phase calculation \eqref{eq:defect} and the cell count
\eqref{eq:count} see also \cite[Appendix~E.3--E.5]{KLS}.
The weight $W_{p,q}$ in (56) there is just what our $W$ loses
at a split.

After $j$ subdivisions the gaps with both
denominators greater than $M$ have total weight at most $2/M^2$,
since their lengths add up to at most one. Each of the finitely
many fractions of denominator at most $M$ touches at most two
gaps, whose lengths tend to zero with $j$. Letting $j$ and then
$M$ tend to infinity, we see that the losses add up to the whole
initial weight $W(1,1)=2$. Multiplication by $n/2$ gives the
required $n$. Starting at any gap $(p,q)$ gives $nW(p,q)/2$
for its entire family. Each of the three sums has nonnegative terms and
a finite total, which also proves absolute convergence.
\end{proof}

Recall from \eqref{eq:C} that
$D_n-A_n([0,1])=1/12-\kappa(n)/2$. Over the first $N$ drawings
this difference costs us $O(N\log(2N))$ by \eqref{eq:ksum}.
On the scale of $N^{3/2}$ the two ways of subtracting therefore
agree for the whole arc.

\subsection{Keeping one tangent fixed}

Put a finger on $2/3$ and keep it there. On the left the successive
neighbors are $3/5$, $5/8$, $7/11$, \ldots, and on the right
$3/4$, $5/7$, $7/10$, \ldots. The denominators go up by three.

In general fix one side of a reduced fraction $a/p$ and at each
subdivision keep the gap touching it. From here on $p$ belongs
to the end we keep, on either side. The denominator $q$ of its
neighbor $b/q$ goes up by $p$. Both progressions occur already
in Cauchy's proof of 1816 \cite[pp.~146--148]{Cauchy}, one for
$aq-bp=1$, the other for $aq-bp=-1$.

The clockmaker Achille Brocot had occasion to follow both
progressions \cite{Brocot}. He wanted periods of $23$ and $191$
minutes, but $191$ was prime and a wheel with $191$ teeth
would have been too large. Removing the integer part of $191/23$,
he looked up $7/23$ in a table with denominators at most $100$
and found
\[
                  \frac{24}{79}<\frac7{23}<\frac{25}{82}.
\]
Both cross differences are one, and the next denominators, $102$
and $105$, explain where the table stops. Brocot went on, looking
on both sides for ratios with convenient factors
\cite[PDF pp.~6, 8]{Kirk}.

If we followed every path we would count each cell twice, once
from each end of its gap. We give the cell to the end of smaller
denominator, leaving only $(1,1)$ unassigned. On our chosen
side of $a/p$ we thus retain the cells with $q>p$, forming what
we call a \emph{channel} $\mathcal C$. The denominators are
\[
 q=q_0,\ q_0+p,\ q_0+2p,\ldots,\qquad p<q_0\le 2p .
\]
Indeed, when an interior fraction first appears, both its neighbors
have smaller denominators, to which the next insertion on either
side adds $p$. At $0/1$ and $1/1$ we start with $q_0=2$.

We can write $p$ first on either side by the symmetry of
\eqref{eq:coins} and \eqref{eq:cell}, interchanging $\xi,\eta$ and
$X,Y$ when we interchange the parents. Our first cut to the left of
$2/3$ gives $T_{3,5}=T_{5,3}$, the cell in Figure~\ref{fig:cut}.
At $1/2$ the two lists of denominators coincide, though the
paths are distinct.

Join the progression at $Q=q_0+jp$ for some integer $j\ge0$.
Let $I_Q$ be the interval between $a/p$ and its neighbor of
denominator $Q$, of length $1/(pQ)$.
Our two experiments now begin with exactly the same interval.
For the diagonals we have $A(N,I_Q)$. For the cuts we have
\[
 P_{\ge Q}(N)=\sum_{q\ge Q}'\,\sum_{n\le N}T_{p,q}(n),
 \qquad P_{\mathcal C}(N)=P_{\ge q_0}(N),
\]
where the prime restricts $q$ to $Q,Q+p,Q+2p,\ldots$ and
Proposition~\ref{prop:reconstruction} assures absolute convergence.
Write $P^\circ(N,I_Q)$ for the sum of the same centered counts
through drawing $N$ over \emph{all} cells whose mediants lie
strictly inside $I_Q$.
The two bounding tangents have already been drawn. The path
$P_{\ge Q}$ omits a branch of this family at every step.
We shall count the cost of those omissions.

\section{The first parabolic segment}\label{sec:first}

Start with $[3/5,2/3]$, always keeping $2/3$. In the first
$25$ drawings we cut off just two points. We met $(2,6)$ at $n=15$.
The next cut takes $(3,10)$ at $n=24$, for which
$F(t)=(8t-5)(3t-2)$. The third cut must wait till $n=3\cdot11$.
There are, however, infinitely many areas to subtract.

\subsection{One triangle for a whole path}

Keep $a/p$ fixed and start with its neighbor of denominator $Q$.
In units of $1/(p\sqrt N)$ the width of $I_Q$ is $x=\sqrt N/Q$.
We chose $N=25$ to make $x=1$. Suppose $0<x\le1$.
In \eqref{eq:coins} we have
\[
 n=q(q+p)X+p(q+p)Y+pqZ,\qquad X,Y\ge0,\quad Z\ge1 .
\]
Since $q(q+p)>Q^2\ge N$, we must have $X=0$.

Look what this says on the graph paper. We put $X=p\xi=p^2F(a/p)$,
with $p$ assigned to the end we keep. Every point we cut off
lies on the \emph{old tangent} at $a/p$. At $2/3$ its equation
is $2i+j=2n/3$. Sure enough, $2\cdot2+6=10$ and $2\cdot3+10=16$.

Let us borrow the letter $j$ for a row number in a new drawing.
Put $q=Q+\nu p$, $\nu\ge0$, and $j=Y+Z$. We are left with
\[
 n=pQj+p^2(\nu j+Y),\qquad 0\le Y<j .
\]
For fixed $j\ge1$ the successive cuts yield successive blocks of
$j$ integers as values of $m=\nu j+Y$. Conversely, division of $m$
by $j$ recovers both the cut $\nu$ and the remainder $Y$. Imposing
$n\le N$ leaves us a single triangle for the whole path,
\begin{equation}\label{eq:pathtriangle}
 \#\{(j,m)\in\Z^2:j\ge1,\ m\ge0,\ pQj+p^2m\le N\}
   =\frac{N^2}{2p^3Q}+O\left(\frac N{p^2}\right).
\end{equation}
Our two points have $j=1$ and $m=0,1$, giving $15$ and $24$.
Replacing each nonempty row by its length $(N-pQj)/p^2$ costs
at most $N/(pQ)$ in all. Replacing the sum of these decreasing
lengths by the integral costs at most the initial height $N/p^2$.

Put $d=q(q+p)$. For the subtractions in \eqref{eq:cell} we need
\[
 \sum_{q\ge Q}'\frac1d=\frac1{pQ},\qquad
 \sum_{q\ge Q}'\frac1{d^2}
       =\frac1{3pQ^3}+O(Q^{-4}).
\]
The first telescopes since $p/d=1/q-1/(q+p)$. There is a little
telescoping even in the second. Both $d^{-2}$ and the mean of
$s^{-4}$ over $[q,q+p]$ lie between $(q+p)^{-4}$ and $q^{-4}$,
and the differences of these bounds add up to just $Q^{-4}$.

Since $u=n/(pd)$ and $c_{p,q}=1/p+p/d$, we must subtract
\begin{align*}
 \sum_{q\ge Q}'\sum_{n\le N}\frac{uc_{p,q}}2
 &=\frac{N(N+1)}4
   \left(\frac1{p^3Q}+\sum_{q\ge Q}'\frac1{d^2}\right)
   =\frac{N^2}{4p^3Q}+O\left(\frac N{p^2}\right),\\
 \sum_{q\ge Q}'\sum_{n\le N}\frac{u^2}2
 &=\frac{N(N+1)(2N+1)}{12p^2}\sum_{q\ge Q}'\frac1{d^2}
   =\frac{N^3}{18p^3Q^3}+O\left(\frac N{p^2}\right).
\end{align*}
Here we have used $Np\le Q^3$ and $N^2\le Q^4$. The linear
terms alone have taken half the main term in \eqref{eq:pathtriangle}.
What remains, with an absolute error constant, is
\begin{equation}\label{eq:firsttail}
 P_{\ge Q}(N)=\frac{N^{3/2}}{p^3}
    \left(\frac x4-\frac{x^3}{18}\right)
      +O\left(\frac N{p^2}\right),\qquad 0<x\le1 .
\end{equation}
We shall need the dependence on $p$ when we add the answers in
Section~\ref{sec:dissection}. At $N=Q^2$ we have $x=1$.
The two cubics of Proposition~\ref{prop:short} and \eqref{eq:firsttail}
give $1/2-2/9=5/18$ and $1/4-1/18=7/36$. Subtracting, we find
\begin{equation}\label{eq:critical}
 A(N,I_Q)-P_{\ge Q}(N)=\frac{N^{3/2}}{12p^3}+O_p(N)
 \qquad(N=Q^2).
\end{equation}
For $2/3$ the coefficient of $N^{3/2}$ is $1/324$.

Why expect agreement when we subtracted different things?
Over the whole shore the sums differ by only $O(N\log(2N))$
by \eqref{eq:C}, \eqref{eq:ksum} and \eqref{eq:reconstruct}.

But we left a branch behind at every turn. Could that be
where the twelfth went?

\needspace{9\baselineskip}
\begin{proposition}[The whole gap]\label{prop:branches}
Equation~\eqref{eq:critical} holds with $P^\circ(N,I_Q)$ in
place of $P_{\ge Q}(N)$. For every $N$ and every starting
denominator $Q$ on the chosen side of $a/p$,
\begin{equation}\label{eq:branches}
 \big|P^\circ(N,I_Q)-P_{\ge Q}(N)\big|
 \le\sum_{\text{discarded cells }(r,s)}
       \left|\sum_{n\le N}T_{r,s}(n)\right|
 \ll\frac{N^2}{pQ^3}=x^3\frac{\sqrt N}{p}.
\end{equation}
The constant is absolute. For $x\le1$ the two tangent counts
before subtraction agree in every drawing through $N$.
\end{proposition}

\begin{proof}
The first turn at which we part company with a discarded cell
puts it in exactly one of the gaps $(q,q+p)$, $q=Q,Q+p,\ldots$.
In that branch the parent denominators satisfy $rs\ge q(q+p)>Q^2$.
By Lemma~\ref{lem:coins} the first missed point occurs at
$n=Q(Q+p)$, with $(X,Y,Z)=(0,0,1)$. For $[5/8,2/3]$ this is
drawing $88$.

Put $y=N/(rs)$. The linear allowances through $N$ cost at most
$y^2/2$ since $c_{r,s}\le(r+s)/(rs)$, the areas at most
$y^3/8$ since $(r+s)^2\ge4rs$. For $y<1$ there are no points
and $y^3<y^2$.

For $y\ge1$ count the points and subtract the areas together.
By \eqref{eq:coins} we want the lattice points of the tetrahedron
\[
 s(r+s)X+r(r+s)Y+rsZ\le N,\qquad X,Y,Z\ge0,
\]
omitting the face $Z=0$. Draw unit cubes. Those with strictly
positive upper corners in the tetrahedron fit inside. Those with
nonnegative lower corners there cover it. Both our count and the
volume lie between the two cube counts. The latter differ by at
most $3(1+y)^2$, since on any coordinate plane the other two
coordinates are at most $y$.

Put $D=rs(r+s)$. The three coefficients have product $D^2$,
so the volume is $N^3/(6D^2)$. The areas we subtracted exceed
it by $(3N^2+N)/(12D^2)\le y^2/12$. In either case the absolute
value of the centered sum for one cell is at most $13y^2$.

Now the weight $W$ in Proposition~\ref{prop:reconstruction}
does a second piece of work. Its loss at a split is
\[
 \frac{c_{r,s}}{rs(r+s)}
   =\frac1{(rs)^2}\left(1-\frac{rs}{(r+s)^2}\right)
   \ge\frac{3}{4(rs)^2}.
\]
The losses telescope and the remaining weights are nonnegative.
Thus the sum of $(rs)^{-2}$ throughout a branch costs at most
$4/3$ times its initial weight. Now
\[
 \sum_{q\ge Q}' W(q,q+p)
   \le \frac2{Q^2}\sum_{q\ge Q}'\frac1{q(q+p)}
   =\frac2{pQ^3}.
\]
Multiplying by $13N^2\cdot4/3$ proves \eqref{eq:branches}.
At $N=Q^2$ this costs only $O(\sqrt N/p)$ in \eqref{eq:critical}.
\end{proof}

For bounded $x$ we can even take absolute values \emph{before}
adding the drawings. Indeed, if $x\le L$ then $y\le L^2$,
so the area bound is $O_L(y^2)$. For $y\ge1$ the box
$0\le X,Y\le y$, $1\le Z\le y$ contains at most
$(1+y)^2y=O_L(y^2)$ points. The same weights give a total
$O_L(\sqrt N/p)$.

\medskip
\noindent\emph{What did the empty triangles cost us?}
At $N=Q^2$ we threw away no points. We did throw away
infinitely many subtractions. Each discarded gap has length
$1/d$, $d=q(q+p)$. Proposition~\ref{prop:reconstruction} gives
\phantomsection\label{eq:costs}
\[
 P^\circ(N,I_Q)-P_{\ge Q}(N)
 =-\frac{N(N+1)}4\sum_{q\ge Q}' W(q,q+p)
  -\frac{N(N+1)(2N+1)}{36}\sum_{q\ge Q}'\frac1{d^3}.
\]
Both signs are minus. Earlier we compared $1/d^2$ with a mean
over $[q,q+p]$. Evaluate that mean and one more,
\[
 \begin{aligned}
 \frac1p\int_q^{q+p}\frac{ds}{s^4}
    &=\frac1{d^2}+\frac{p^2}{3d^3},\\
 \frac1p\int_q^{q+p}\frac{ds}{s^6}
    &=\frac1{d^3}+\frac{p^2}{d^4}+\frac{p^4}{5d^5}.
 \end{aligned}
\]
The intervals fit end to end. In the second line the last
two terms together are at most $6p^2/(5Q^2)$ times the first,
since $d\ge Q^2$ and $p<Q$. Thus, writing $J=\sum_{q\ge Q}'d^{-3}$,
\[
 J\le\frac1{5pQ^5}\le\left(1+\frac{6p^2}{5Q^2}\right)J,
 \qquad J=\frac1{5pQ^5}+O\left(\frac p{Q^7}\right).
\]
Since $W(q,q+p)=2/d^2+p^2/d^3$, the first line gives
\[
 \sum_{q\ge Q}' W(q,q+p)=\frac{2}{3pQ^3}+\frac{p^2}3 J .
\]
Put $N=Q^2$. The linear allowances give us $-Q/(6p)$ and the
areas $-Q/(90p)$, each to within $O(p/Q)$. In all,
\begin{equation}\label{eq:empty}
 P^\circ(Q^2,I_Q)-P_{\ge Q}(Q^2)
      =-\frac8{45}\frac Qp+O\left(\frac pQ\right)
\end{equation}
with an absolute constant. Thus the order in \eqref{eq:branches}
is sharp here. For fixed $p$ we were looking for a twelfth on
the scale of $Q^3/p^3$. The empty triangles cost us only a sum
of order $Q$.

Does $8/45$ overstate the cost? Put
$v=1/Q^2$, $t=p^2/Q^2$, $\rho=5pQ^5J$. Exactly,
\[
 \frac pQ\big(P_{\ge Q}(Q^2)-P^\circ(Q^2,I_Q)\big)
 =\frac{1+v}6+\frac{(1+v)(2+v+3t)}{180}\rho .
\]
Since $\rho\ge(1+6t/5)^{-1}$ and $2+3t>2(1+6t/5)$,
this exceeds $8/45$ for every $p<Q$. The signed difference
in \eqref{eq:empty}, multiplied by $p/Q$, therefore tends to
$-8/45$ from below whenever $p/Q\to0$.

Back to the first $25$ drawings. Our two points leave
$0.403638945\ldots$ after subtraction along the path. Multiply
by $27/25^{3/2}$ to get the first entry under \emph{Path}.
All three rows are on the left of $2/3$, in units of $N^{3/2}/27$.
\begin{center}
\begin{tabular}{@{}rrrrr@{}}
\toprule
$Q$ & $N=Q^2$ & Diagonals & Path & Difference\\
\midrule
  5 &     25 & $0.0218759$ & $0.0871860$ & $-0.0653101$\\
 17 &    289 & $0.2235529$ & $0.1197015$ &  $0.1038514$\\
335 & $112\,225$ & $0.2750402$ & $0.1900113$ & $0.0850289$\\
\midrule
\multicolumn{2}{@{}l}{Limit} & $5/18$ & $7/36$ & $1/12$\\
\bottomrule
\end{tabular}
\end{center}
The cuts actually come out ahead at first. By $Q=17$ the sign
has changed. We summed $1/d$ exactly. For $1/d^2$ the integral
comparison above bounds the tail from $q=Q+600\,000$ by
$10^{-10}$ in the displayed units.

\subsection{How far apart can the answers be?}

All three rows have $x=1$. For $x>1$ we can no longer count
on $X=0$. Let us borrow one result from Section~\ref{sec:channel}.
In units of $N^{3/2}/p^3$ the path sum is
$H_{\mathrm{cut}}(x)+O_p(N^{-1/2})$. To describe it we need
the mean of the little arches $f(v)=\{v\}(1-\{v\})$ up to $Y$,
\[
 G(Y)=\frac1Y\int_0^Y f(v)\,dv,\qquad
 H_{\mathrm{cut}}(x)=\frac12\int_{1/x}^{\infty}G(1/s^2)\,ds
 \qquad(Y,x>0).
\]
Since $0\le f(v)\le\min(v,1/4)$ for $v\ge0$, we have
$G(Y)\le\min(Y/2,1/4)$, which ensures convergence and allows us to
set $H_{\mathrm{cut}}(0)=0$ by continuity. As a check, $G(Y)=Y/2-Y^2/3$
for $0<Y\le1$, and for $x\le1$ we recover exactly the cubic
in \eqref{eq:firsttail}.

\begin{figure}[htbp]
\centering
\resizebox{.98\linewidth}{!}{\input{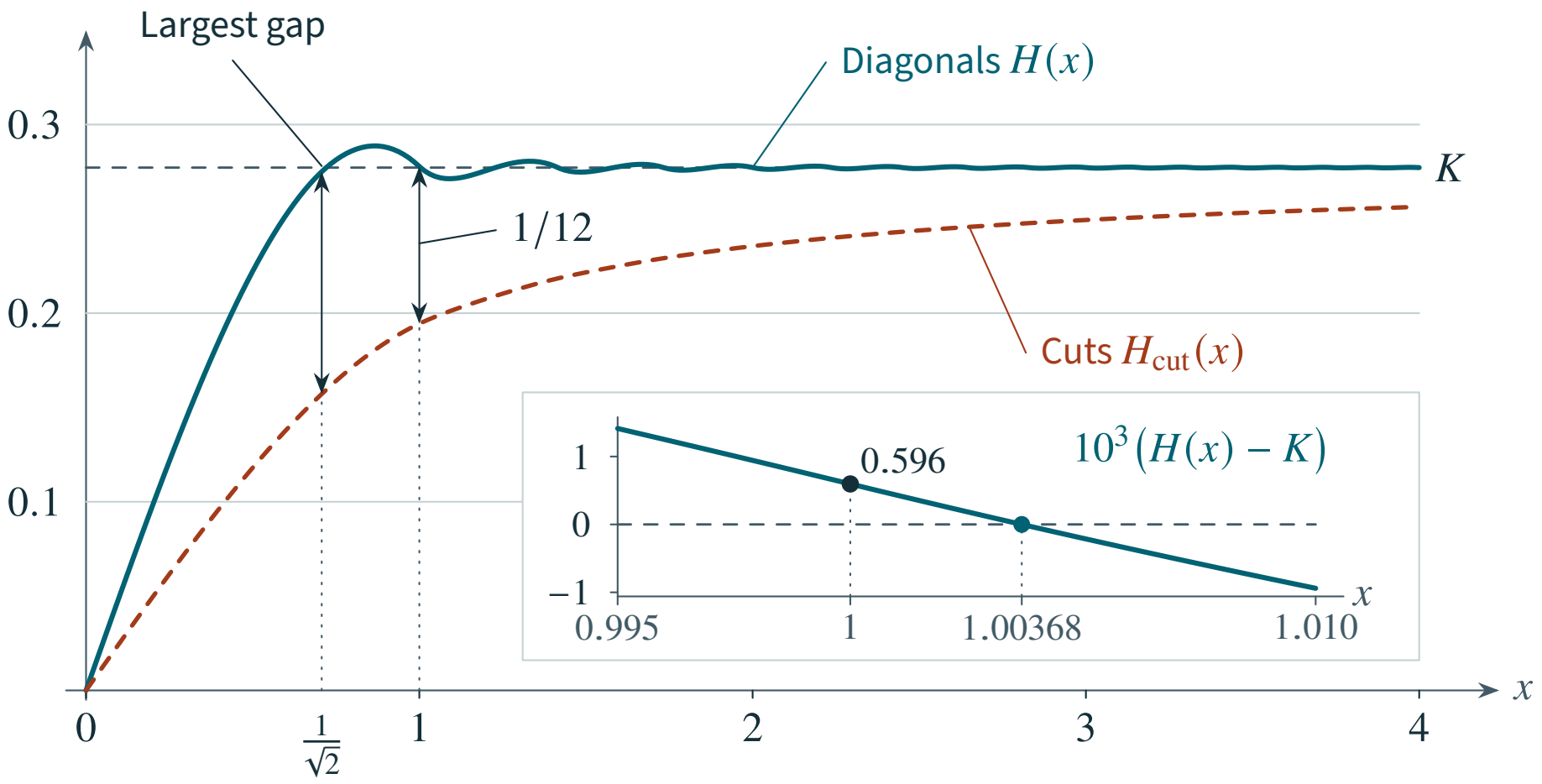}}
\caption[Are the curves furthest apart at $x=1$?]{\textbf{Are the curves furthest apart at $x=1$?}
In units of $N^{3/2}/p^3$, the gap at $x=1$ is $1/12$.
It is a little larger at $x=1/\sqrt2$. There is something else
here, too small to see at this scale. The inset magnifies the
difference $H(x)-K$ a thousandfold. At $x=1$ the solid curve is
\emph{above} $K$ by $0.00059614\ldots$. We shall need the sign
in Section~\ref{sec:dissection}.}
\label{fig:profiles}
\end{figure}

To get $f$ into both formulas, use $f'=2b$ between integers
in the first and undo the averaging in the second.
In \eqref{eq:H} integrate in $s$ first, from $v^2/x^2$ to $1$.
For $x>0$ this gives
\begin{align}
 H(x)&=\frac43\int_0^x(1-v^3/x^3)b(v^2)\,dv \notag\\
     &=\frac16\int_0^{x^2}\frac{f(y)}{y^{3/2}}\,dy
       +\frac1{3x^3}\int_0^{x^2} f(y)\,dy .\label{eq:Hf}
\end{align}
In the second line we have written $4v b(v^2)$ as $(f(v^2))'$,
integrated by parts with multiplier $(1/v-v^2/x^3)/3$ and set $y=v^2$.
Continuity of $f$ cancels the boundary terms at the joins, and
$f(v^2)/v\to0$ at zero.

For the cuts $y=1/s^2$ brings the limits into agreement. Here too
the lower end contributes nothing on integrating by parts, since
$\int_0^y f(v)\,dv=O(y^2)$. We find
\begin{align}
 H_{\mathrm{cut}}(x)
 &=\frac14\int_0^{x^2} y^{-5/2}\int_0^y f(v)\,dv\,dy \notag\\
 &=\frac16\int_0^{x^2}\frac{f(y)}{y^{3/2}}\,dy
       -\frac1{6x^3}\int_0^{x^2} f(y)\,dy .\label{eq:Hcutf}
\end{align}
The less tractable of the two terms is the very one that cancels,
leaving
\begin{equation}\label{eq:gap}
 H(x)-H_{\mathrm{cut}}(x)=\frac1{2x^3}\int_0^{x^2} f(y)\,dy
                         =\frac{G(x^2)}{2x}.
\end{equation}

To draw the difference in \eqref{eq:gap}, take the parabola
$y=v^2$. Join two of its points, with abscissae $a<b$, by a chord.
The height of the chord above the curve has to be $(v-a)(b-v)$,
since we know its two zeros and its leading coefficient. If $a$
and $b$ are consecutive integers, this is precisely $f(v)$. Thus
to find the difference in \eqref{eq:gap} we need only measure the
area between the chords and the curve up to abscissa $x^2$,
continuing Figure~\ref{fig:chords} as far as necessary, and
divide by $2x^3$.

\begin{figure}[htbp]
\centering
\begin{tikzpicture}[font=\sffamily\small,>=Stealth,ink,thick,
                    line join=round,line cap=round]
\begin{scope}[x=5.1cm,y=5.1cm]
\fill[lake] (0,0)--(1,1)--plot[domain=1:0,samples=60,variable=\v] (\v,{\v*\v})--cycle;
\begin{scope}
\clip (0,0) rectangle (.5,1);
\fill[pattern=north east lines,pattern color=sea] (0,0)--(1,1)--plot[domain=1:0,samples=60,variable=\v] (\v,{\v*\v})--cycle;
\end{scope}
\draw[guide] (0,0) rectangle (1,1);
\draw[slate,->,thin] (0,0)--(1.09,0) node[right] {$v$};
\draw[slate,->,thin] (0,0)--(0,1.08) node[above] {$y$};
\draw[dguide] (.5,0)--(.5,.53);
\draw[ochre] (0,0)--(1,1) node[pos=.70,above left=3pt] {$y=v$};
\draw[shore,domain=0:1,samples=70,variable=\x] plot(\x,{\x*\x});
\draw[sea,thin] (.82,.6724)--(1.14,.55) node[right] {$y=v^2$};
\draw[slate,thin] (.32,.213)--(.15,.57) node[above] {$1/12$};
\draw[slate,thin] (.70,.59)--(.86,.245) node[below] {$1/12$};
\foreach \x/\v in {0/0,.5/{1/2},1/1}{\node[below=1pt] at (\x,0) {$\v$};}
\end{scope}
\begin{scope}[xshift=7.6cm,yshift=4.5cm]
\node[anchor=west,letter,sea] at (0,0) {Height of a strip};
\node[anchor=west] at (0,-.62) {$v-v^2=v(1-v)$};
\node[anchor=west,letter,sea] at (0,-1.62) {Area of the segment};
\node[anchor=west] at (0,-2.36) {$\displaystyle\int_0^1 v(1-v)\,dv=\frac16$};
\node[anchor=west,letter,sea] at (0,-3.48) {Gap at $x=1$};
\node[anchor=west] at (0,-4.21) {$\displaystyle\frac12\cdot\frac16=\frac1{12}$};
\end{scope}
\end{tikzpicture}%
\caption[Half the first segment.]{\textbf{Half the first segment.}
The height $v(1-v)$ is the same at $v$ and $1-v$, so the
hatching covers half the segment. Read \eqref{eq:gap} twice.
At $x=1$ take the whole area $1/6$ and divide by two. At
$x=1/\sqrt2$ stop at $x^2=1/2$. Take the hatched $1/12$ and
divide by $2x^3=1/\sqrt2$. This gives the larger gap $1/(6\sqrt2)$.}
\label{fig:chords}
\end{figure}

It makes no difference how steep the chord is. The area of the
segment depends only on its horizontal span,
\[
           \int_a^b(v-a)(b-v)\,dv=\frac{(b-a)^3}{6}.
\]
We can read off from this calculation the theorem of Archimedes
\cite[Proposition~24]{Arch}. His triangle has the same
base as the segment and its third vertex where the tangent is
parallel to the chord. Since the slope of the chord is $a+b$,
this vertex lies at abscissa $(a+b)/2$, a vertical distance
$(b-a)^2/4$ below the chord. The triangle has area $(b-a)^3/8$,
and the segment is, as it should be, four thirds as large.

At $x=1$ we have used the whole first chord. Half of its $1/6$
is our $1/12$.

The diagonal curve lies above the other for every $x>0$.
For $0\le x\le1$ the gap is $x/4-x^3/6$, with maximum $1/(6\sqrt2)$ at
$x=1/\sqrt2$. To see that we shall never do as well again,
keep the first segment intact and bound the height of every
subsequent one by $1/4$. For $x\ge1$,
\[
 H(x)-H_{\mathrm{cut}}(x)
 \le\frac{1/6+(x^2-1)/4}{2x^3}
 =\frac1{8x}-\frac1{24x^3}\le\frac1{12},
\]
since the middle expression decreases for $x\ge1$. By \eqref{eq:Hf}
the two functions therefore have a common limit,
$\tfrac16\int_0^\infty f(y)y^{-3/2}\,dy$.

\subsection{The sign of a twelfth}

In his letter to Hardy of 27 February 1913 Ramanujan assigns
$-1/12$ to $1+2+3+\cdots$ \cite[p.~53]{Letters}. The same
little arches will give us the minus sign. On a unit interval
with integer ends, two integrations by parts give, for $g$ of
class $C^2$,
\begin{equation}\label{eq:trap}
 \frac{g(j)+g(j+1)}2-\int_j^{j+1}g(v)\,dv
       =\frac12\int_j^{j+1} f(v)g''(v)\,dv .
\end{equation}
Indeed $f$ vanishes at both ends, its slopes there from within
are $1$ and $-1$, and $f''=-2$ in between.

Put $g(v)=v e^{-\varepsilon v}$, $\varepsilon>0$, and sum from
$j=0$ to infinity. We may replace $f$ by its mean $1/6$ at
cost $O(\varepsilon)$, since $f-1/6$ has a bounded primitive
vanishing at zero and $\int_0^\infty|g'''|=O(\varepsilon)$ by
rescaling. Since $\int_0^\infty g(v)\,dv=1/\varepsilon^2$,
we obtain
\[
 \sum_{j\ge1}j e^{-\varepsilon j}-\frac1{\varepsilon^2}
 =\frac1{12}\int_0^\infty g''(v)\,dv+O(\varepsilon)
 =-\frac1{12}+O(\varepsilon).
\]
The slope starts at one and ends at zero, however small we make
$\varepsilon$. It is the difference of the damped sum and its
integral that has a limit. The ordinary partial sums go on
increasing without bound.

\section{What cancels between consecutive cuts?}\label{sec:channel}

For $Q\ge\sqrt N$ equation \eqref{eq:coins} forced $X=0$.
For smaller $Q$ we shall follow each layer of constant $X$
from one cut to the next.

\begin{theorem}[A path of cuts]\label{th:channel}
Fix one side of $a/p$. For every starting denominator
$Q=q_0+jp$ on that side, $j=0,1,\ldots$, we have
\begin{align}
 P_{\ge Q}(N)&=\frac{N^{3/2}}{p^3}H_{\mathrm{cut}}(\sqrt N/Q)
                  +O_p(N),\label{eq:tail}\\
 P_{\mathcal C}(N)&=\frac{N^{3/2}}{p^3}H(+\infty)+O_p(N).
                   \label{eq:channel}
\end{align}
The error constants may depend on $p$ but are independent of $Q$.
\end{theorem}

For fixed $p$ and $L>0$, Proposition~\ref{prop:short},
\eqref{eq:tail} and \eqref{eq:gap} now give
\begin{equation}\label{eq:boundedgap}
 A(N,I_Q)-P_{\ge Q}(N)
   =\frac{N^{3/2}}{p^3}\frac{G(x^2)}{2x}+O_{p,L}(N),
 \qquad 0<x\le L.
\end{equation}
Replacing $P_{\ge Q}$ by $P^\circ$ costs $O_L(\sqrt N/p)$ by
Proposition~\ref{prop:branches}. Section~\ref{sec:between}
treats all the cuts directly, at every width.

Could the twelfth come from the ends? A whole cut at either end
costs only $O(N)$. For parent denominators $r,s$ put $D=rs(r+s)$.
The shifts in \eqref{eq:cell} repeat after $D$ drawings, so
$\delta-\bar\delta$ has partial sums $O(D)$. With weights $u=n/D$
the sum is $O(N)$ by \eqref{eq:psum} below. The bounded term
$B(\delta)$ costs as much. At $0$ and $1$ there is no cut to add.

\subsection{A row of length zero can contain a point}

\begin{lemma}\label{lem:block}
Uniformly in $Q$,
\begin{equation}\label{eq:model}
 P_{\ge Q}(N)=
 \frac1{2p^2}\sum_{q\ge Q}'\,\sum_{n\le N}
    f\left(\frac n{q(q+p)}\right)+O_p(N).
\end{equation}
\end{lemma}

\begin{proof}
Write $r=q+p$ and $d=qr$, so $u=n/(pd)$ and $c_{p,q}=1/p+p/d$.
For $q>N/p$ the count vanishes by Lemma~\ref{lem:coins}.
Both subtractions in \eqref{eq:cell} and the summand on the
right of \eqref{eq:model} are then $O_p(n/q^2)$, so we may
omit these $q$ on both sides at a total cost of $O_p(N)$.

In $dX+prY+pqZ\le N$ fix $X$ with $t=N-dX\ge0$.
Put $w=t/p$ and use the old rows $j=Y+Z$,
\begin{equation}\label{eq:row}
       0\le Y<j,\qquad qj+pY\le w,\qquad j=1,2,\ldots .
\end{equation}
Compare the last two columns of Figure~\ref{fig:rows}.

\begin{figure}[htbp]
\centering
\resizebox{.98\linewidth}{!}{\begin{tikzpicture}[font=\sffamily\small,>=Stealth,ink,thick,
                    line join=round,line cap=round]
\begin{scope}[x=3cm,y=1cm]
\foreach \a in {0,1,2}{\draw[guide] (\a,.22)--(\a,-3.18); \node[above] at (\a,.25) {$\a$};}
\node[above,slate] at (-.65,.25) {Row};
\node[above,slate] at (2.69,.25) {Length};
\node[above,slate] at (3.40,.25) {Count};
\foreach \i/\lengthval/\countval in {1/1/1,2/2/2,3/{5/3}/2,4/0/1}{
\node at (-.65,1-\i) {$j=\i$};
\node at (2.69,1-\i) {$\lengthval$};
\node[letter,sea] at (3.40,1-\i) {\countval};}
\draw[sea,line width=1.6pt] (0,0)--(1,0) (0,-1)--(2,-1) (0,-2)--(1.666667,-2);
\draw[openpt] (1,0) circle(2.8pt) (2,-1) circle(2.8pt);
\draw[clay] (1.666667,-1.89)--(1.666667,-2.11);
\node[above=2pt,clay] at (1.666667,-1.89) {$5/3$};
\foreach \x/\y in {0/0,0/-1,1/-1,0/-2,1/-2,0/-3}{\fill[ink] (\x,\y) circle(2.7pt);}
\draw[clay,thin,->] (1.07,-3)--(.07,-3);
\node[right,clay] at (1.07,-3) {Only $Y=0$};
\end{scope}
\end{tikzpicture}%
}
\caption[How long is the last row?]{\textbf{How long is the last row?}
Put $p=3$, $q=5$, $N=100$ and $X=1$, so $w=20$. The circles
at $Y=j$ are open. Row three includes $5/3$, though we can count
only $0$ and $1$. On row four the two ends coincide. Run a ruler
along it and you get zero. Count the dots and you get one.}
\label{fig:rows}
\end{figure}

With $v_+=\max(v,0)$ the row has length
$((w-qj)_+-(w-rj)_+)/p$. For $j\le w/r$ this is $j$, the exact
count. For \emph{partial rows} $w/r<j\le w/q$ add
$1-\{(w-qj)/p\}$, including one when $w=qj$. Later rows are empty.

\emph{The lengths.}
Sum the arithmetic progression up to $\lfloor w/a\rfloor$ to get
\begin{equation}\label{eq:ramp}
 \sum_{j\ge1}(w-aj)_+
   =\tfrac12\big(w^2/a-w+a f(w/a)\big)
   \qquad(a>0,\ w\ge0).
\end{equation}
Taking the difference for $a=q,r$ and dividing by $p$, we
find that the lengths add up to
\begin{equation}\label{eq:rowmass}
 \frac{t^2}{2p^2d}+\frac{q f(w/q)-r f(w/r)}{2p}.
\end{equation}
At the next cut $r$ plays the part of $q$. Can the terms in
$r$ cancel even though $w$ changes? For fixed $X$ the arguments are
\[
 \frac{N-qrX}{pr}=\frac N{pr}-\frac{qX}p,\qquad
 \frac{N-r(r+p)X}{pr}=\frac N{pr}-\frac{(q+2p)X}p .
\]
They differ by $2X$, an integer. In Figure~\ref{fig:rows}
we have $w=20$. At the next cut $w=(100-8\cdot11)/3=4$.
The two terms are $-8f(5/2)/6=-1/3$ and $8f(1/2)/6=1/3$.
They cancel, although the next layer is empty!

For fixed $X$ the conditions $q\le N/p$, $q(q+p)X\le N$ leave
an initial stretch of the progression, possibly empty. Only its
ends count. For $X=0$ they cost $O_p(N)$ together. For $X\ge1$
we have $r\le2q\le2\sqrt{N/X}$, so the remaining ends cost
$O(\sum_{1\le X\le N}\sqrt{N/X})=O(N)$.

\emph{The integer corrections.}
As $j$ runs through $p$ consecutive partial rows, $\lfloor w\rfloor-qj$
visits each residue modulo $p$ once, since $q$ is coprime to $p$.
The mean correction is therefore
\[
 \frac1p\sum_{\ell=0}^{p-1}\left(1-\frac{\ell+\{w\}}p\right)
    =\frac12+\frac{1/2-\{w\}}p .
\]
With $w/q-w/r+O(1)=t/d+O(1)$ partial rows, we add this mean
times $t/d$, up to $O_p(1)$ for a last incomplete block.
The errors total $O_p(N)$ since there are at most
$\sum_{q\le N/p}(1+N/d)=O(N)$ pairs $(q,X)$.

So far we have varied $j$ in one layer. Keep $q$ fixed and
move from layer to layer. As $X$ varies,
$\{w\}=\{(N-dX)/p\}$ visits $0,1/p,\ldots,(p-1)/p$ once per
period, since $d$ too is coprime to $p$. Hence $1/2-\{w\}$ has
mean $1/(2p)$, with partial sums of its deviations bounded by $p$.

Put $U_j=a_1+\cdots+a_j$ and $U_0=0$. Writing $a_j=U_j-U_{j-1}$
gives summation by parts,
\begin{equation}\label{eq:psum}
 \sum_{j=1}^m a_j w_j=U_m w_m+
                    \sum_{j=1}^{m-1} U_j(w_j-w_{j+1}).
\end{equation}
For $|U_j|\le B$ and nonnegative weights the bound is $Bw_1$
if the weights decrease, and $B(2w_m-w_1)\le2Bw_m$ if they
increase. Here $t/d$ decreases from $N/d$.
We can therefore replace $1/2-\{w\}$ by its mean at a cost of
$O_p(N/d)$, or $O_p(N)$ in all.

\emph{One more difference.}
Adding the averaged correction to the first term of \eqref{eq:rowmass}
and summing over $X$ gives
\[
 R_q(N)=\frac1{2p^2d}\sum_{X\ge0}
       \big((N-dX)_+^2+(p^2+1)(N-dX)_+\big).
\]
Thus the count through $N$ is $\sum_q R_q(N)+O_p(N)$ over
the chosen $q\le N/p$. To recognize the subtractions, difference
$R_q$ alone. The error belongs to the sum over all cuts.

For each of the $\lceil n/d\rceil$ indices $X\ge0$ with $dX<n$
the numerator increases by $2(n-dX)+p^2$, and \eqref{eq:ramp},
now including $X=0$, gives
\[
 2\sum_{X\ge0}(n-dX)_+=n^2/d+n+d f(n/d).
\]
Thus, with $u=n/(pd)$ and $c_{p,q}=1/p+p/d$ as before,
\begin{align*}
 R_q(n)-R_q(n-1)
 &=\frac{n^2/d+n+d f(n/d)+p^2\lceil n/d\rceil}{2p^2d}\\
 &=\frac{u^2}2+\frac{u}2c_{p,q}
   +\frac{f(n/d)}{2p^2}+\frac{\lceil n/d\rceil-n/d}{2d}.
\end{align*}
The first two terms are our subtractions. This time $f$ stays.
The last term costs at most $\sum_q N/(2d)=O(N)$.
Sum from $R_q(0)=0$ to get \eqref{eq:model}.
\end{proof}

\needspace{7\baselineskip}
\subsection{The spacing of the neighbors}

\begin{proof}[Proof of Theorem~\ref{th:channel}]
Put $d=q(q+p)$. The continuous function $f$ has slopes between
$-1$ and $1$, so $|f(y)-f(z)|\le|y-z|$. Compare each summand
with the integral over the preceding unit interval to get
\[
 \sum_{n\le N}f(n/d)=N G(N/d)+O(N/d).
\]
The errors add up to $O(N)$. If we write $g(s)=G(N/s^2)$, the
main term samples $g$ at the geometric mean of $q$ and $q+p$.
This is almost as good as having the midpoint. We claim that
\begin{equation}\label{eq:quadrature}
 \sum_{q\ge Q}'g\big(\sqrt{q(q+p)}\big)
      =\frac1p\int_Q^\infty g(s)\,ds+O_p(1).
\end{equation}

For $q\le N^{1/3}$ use $G(Y)=1/6+O(1/Y)$, since $f$ has mean
$1/6$. On $[q,q+p]$ this gives $g(s)=1/6+O(q^2/N)$ at total
cost $O(1)$. For larger $q$ the midpoint $m=q+p/2$ differs
from our sample by $O_p(1/q)$ since $m^2-q(q+p)=p^2/4$. Now
\[
 g'(s)=-\frac2s\big(f(N/s^2)-g(s)\big),\qquad |g'(s)|\ll 1/s .
\]
Thus we can move the sample to $m$ at cost $O_p(q^{-2})$.
The linear term $g'(m)(s-m)$ averages to zero and
\[
 |g'(s)-g'(m)|\ll(q^{-2}+Nq^{-4})|s-m|.
\]
Indeed $1/s$, $g(s)$ and $N/s^2$ vary at rates $O(q^{-2})$,
$O(1/q)$ and $O(N/q^3)$, and $f$ is Lipschitz even across an
integer. Integration gives an error $O_p(q^{-2}+Nq^{-4})$ in
the linear approximation, summable for $q>N^{1/3}$ with total
$O_p(1)$. This proves \eqref{eq:quadrature}.

Restoring the factor $N/(2p^2)$ and setting $s=\sqrt N\,v$ gives
\[
 P_{\ge Q}(N)=\frac{N^{3/2}}{2p^3}
    \int_{Q/\sqrt N}^\infty G(1/v^2)\,dv+O_p(N),
\]
which proves \eqref{eq:tail}. For a complete path we start at
$q_0\le2p$, so that extending the integral down to zero costs
only $O_p(N)$ in the count, since $G\le1/4$. The new coefficient
$H_{\mathrm{cut}}(+\infty)$ equals $H(+\infty)$ by \eqref{eq:gap},
as asserted in \eqref{eq:channel}.
\end{proof}

\subsection{Between the two old tangents}\label{sec:between}

Rub out all the tangents in Figure~\ref{fig:cut} except the two
at $3/5$ and $2/3$. Put the diagonals back in. We can count the
points in all the triangles at once by moving the lower end of
the interval on each diagonal.

\begin{theorem}[All the interior cuts]\label{th:between}
For either available side of a reduced $a/p$, every Farey neighbor
on that side of denominator $Q>p$, and every integer $N\ge1$,
\begin{equation}\label{eq:between}
 A(N,I_Q)-P^\circ(N,I_Q)
 =\frac{NQ}{2p^3}G(N/Q^2)
  +\frac1{2pQ}\sum_{n\le N}\kappa(n)+O(N).
\end{equation}
The error constant is absolute and the order $N$ is best possible.
\end{theorem}

In units of $N^{3/2}/p^3$ the first term is the area
$G(x^2)/(2x)$ of \eqref{eq:gap}, where $x=\sqrt N/Q$.
The second gives the arc its share by length of the allowance
for exact hits on the whole shore. On a very short arc both terms
may be smaller than the error. We shall see sharpness at $N=Q^2$
in Section~\ref{sec:quarter} and Appendix~\ref{sec:dedekind},
and on a fixed half in Section~\ref{sec:half}.

\emph{Where does the diagonal begin?}
By reflection take $\alpha=a/p<\beta=c/Q$, $\delta=\beta-\alpha=1/(pQ)$.
Indeed $k$ goes to $2n-k$ and $(2n-k)^2/(4n)$ differs from
$k^2/(4n)$ by an integer. The two parent denominators of each
cut change places, leaving \eqref{eq:cell} unchanged.

Put $w=n(\alpha+\beta)$ and $L=L_n=n\delta$. On a diagonal
$w-L\le k\le w+L$ the points taken by the interior cuts are
precisely the integers $j$ with
\begin{equation}\label{eq:betweenheight}
 \underbrace{\max\{\alpha k-n\alpha^2,\ \beta k-n\beta^2\}}_{h(k)}
 \le j<\underbrace{\frac{k^2}{4n}}_{g(k)} .
\end{equation}
Indeed $F(t)=j-kt+nt^2$ is then nonnegative at the marks and
negative at its minimum $k/(2n)$ between them. The whole interval
where $F<0$ lies in the gap, so the first separating tangent
comes from it. Also $j=F(0)$ and $i=F(1)$ are nonnegative.
Conversely an interior cut has denominator at least $p+Q$.
Both old tangents had their turn earlier. Thus $F$ is nonnegative
at both ends and negative somewhere between them, putting the
vertex in the gap and giving \eqref{eq:betweenheight}.

The lower lines cross at $w$. The length $g(k)-h(k)$ is
$(L-|k-w|)^2/(4n)$, of integral $n^2\delta^3/6$, precisely
the area in Proposition~\ref{prop:reconstruction}.
Its sum differs from the integral by $O(1)$. Extend the length
by zero. On the smooth pieces the second derivative is zero
or $1/(2n)$, so \eqref{eq:trap} costs $O(1)$ in all.
At most three unit steps straddle a join, and the absolute
slope is at most $1/2$ on either side.

Put $s(y)=\lceil y\rceil-y-\half=b(y)-\half\mathbf1_{y\in\Z}$.
The count exceeds the length by $s(g(k))-s(h(k))$.
Use $w-L\le k<w+L$, since length and count vanish at the ends.
Restoring stars on bounded terms costs $O(1)$. By \eqref{eq:roots}
the exact hits are at $0,1/\kappa(n),\ldots,1$, of which
$\delta\kappa(n)+O(1)$ are in our interval. Thus the upper
end contributes $A_n(I_Q)-\delta\kappa(n)/2+O(1)$. Write
$P^\circ_n$ for the contribution of drawing $n$ to $P^\circ(N,I_Q)$.
Subtracting the area and linear allowance gives
\begin{equation}\label{eq:lower}
 A_n(I_Q)-P^\circ_n
 =\frac{\delta}2\kappa(n)+\frac n2 W(p,Q)+E_n+O(1),
 \qquad E_n=\sum_{w-L\le k<w+L}s(h(k)).
\end{equation}

\emph{Whole periods.}
For a reduced $u/r$ the mean over any $r$ consecutive integers $k$ is
\[
 \frac1r\sum_k s\left(\frac{uk}r-\frac{nu^2}{r^2}\right)
   =\frac1r s(-nu^2/r)=:\mu_{u,r}(n).
\]
The multiplication formula holds for $s$ too. At a jump just
one summand changes by $-1/2$. Apply it again in $n$.
The mean of $\mu_{u,r}$ is $s(0)/r^2=-1/(2r^2)$. The deviations
are at most $1/r$ in magnitude and sum to zero in each period,
so their partial sums are bounded by one. Summation by parts
\eqref{eq:psum}, with $W(p,Q)=\delta(p^{-2}+Q^{-2})$, gives
\[
 \sum_{n\le N} L_n\big(\mu_{a,p}(n)+\mu_{c,Q}(n)\big)
 =-\sum_{n\le N}\frac n2 W(p,Q)+O(N\delta).
\]
That cancels the linear allowance. An unfinished period, even
on the shorter side, might still cost us $p$ in each drawing.

\begin{lemma*}[Unfinished periods]
On any block of $p^2$ consecutive drawings the mean of
\[
 E_n-L_n\big(\mu_{a,p}(n)+\mu_{c,Q}(n)\big)
       -\frac{Q}{2p^3}f(n/Q^2)
\]
is bounded in absolute value by an absolute constant.
\end{lemma*}

\begin{proof}
Slide each drawing so that its first mark is at zero.
In the coordinate $v=k-2n\alpha$ the grid is $\Z-2n\alpha$.
Put $Y_n(v)=n\alpha^2+\alpha v$. Then
\[
 h(k)=
 \begin{cases}
 Y_n(v),&0\le v<L_n,\\
 Y_n(v)+\delta(v-L_n),&L_n\le v<2L_n.
 \end{cases}
\]
Take $\alpha=1/3$, $\beta=2/5$. Lay drawings $10,13,16$ one
over another. The grids coincide. At $v=1/3$ the heights
$11/9,14/9,17/9$ on the first line give us a whole period
without moving along the line at all.

Arrange the block in $p$ rows, $n=r+jp$, with $m\le r<m+p$
and $0\le j<p$, starting at drawing $m$.
Along a row $2n\alpha=2r\alpha+2ja$, so the grid stays put and
$Y_n(v)=Y_r(v)+ja^2/p$. Give all intervals the length
$\ell=L_{m+p^2-1}$ of the \emph{last} drawing. Since
$0\le\ell-L_n<p^2\delta=p/Q<1$, moving the division to $\ell$
and the far end to $2\ell$ changes only $O(1)$ terms per drawing.
For now keep the original equations of the lines.

On the right remove whole periods of length $Q$ from the far end.
Each contains $Q$ grid points. This leaves $[\ell,\ell+T)$,
where $T=\ell-Q\lfloor\ell/Q\rfloor$. The removed periods give
$(\ell-T)\mu_{c,Q}(n)=L_n\mu_{c,Q}(n)+O(1)$ since
$|\mu_{c,Q}(n)|\le 1/(2Q)$.

Why the last drawing? We want to replace $L_n$ by $\ell$
in the \emph{height} too. Widen our first gap $[3/5,2/3]$ to
$[1/2,2/3]$. Take drawings $13$ to $16$. On diagonal $19$ of
drawing $15$ we have $v=4$ and $6\le j<6+1/60$. Try the
\emph{first} length $13/6$ in place of $15/6$. We raise the lower
end by $(15-13)/36=1/18$. There goes $(2,6)$! With the last
length $16/6$ we lower it by $1/36$ and keep our dot.
In all three cases $v=4$ lies on the right and there is no
whole period to remove.

In general the height falls by $\delta(\ell-L_n)<1/Q^2$.
The old height $\beta k-n\beta^2$ is a multiple of $1/Q^2$.
Its ceiling therefore stays put, even at an integer. At most
$Q$ points remain, so the changes in $s$ total at most $1/Q$.

\emph{Along a row.}
At $v=k-2r\alpha$ we have $pY_r(v)=ak-ra^2/p$.
As $\gcd(a^2,p)=1$, the mean on the left is
\[
 \frac1p\sum_{j=0}^{p-1}s(Y_r(v)+ja^2/p)
    =\frac1p s(-ra^2/p)=\mu_{a,p}(r).
\]
There are $\ell+O(1)$ such points and $\mu_{a,p}(n)$ is constant
along the row. This gives the row mean of $L_n\mu_{a,p}(n)$
to within $O(1)$.

On the right put $z=v-\ell$. The same average gives
$p^{-1}s(z/Q-ra^2/p)$ since $p\delta=1/Q$. On $[0,T)$ this is
bounded by $1/(2p)$ and monotone on either side of at most
one jump. As in Proposition~\ref{prop:short}, the rectangle sum
on our translated grid differs by $O(1/p)$ from
\[
 R_r(T),\qquad R_r(u)=\frac1p\int_0^u
           s\left(\frac zQ-\frac{ra^2}p\right)\,dz .
\]
This time we can restore the whole periods for nothing.
The integral of $s$ over a period is zero, so $R_r(T)=R_r(\ell)$.

\emph{Down the rows.}
The upper limit is now common to all rows. As $-ra^2$ runs
through the residues modulo $p$ we get
\[
 M(u):=\frac1p\sum_{r=m}^{m+p-1}R_r(u)
   =\frac1{p^2}\int_0^u s(pz/Q)\,dz
   =\frac{Q}{2p^3}f(pu/Q).
\]
Indeed $s=b$ off the integers and $\int_0^y b=f(y)/2$.
Since $|s|\le1/2$, we have
$|M(\ell)-M(L_n)|\le|\ell-L_n|/(2p^2)<1/(2p^2)$.
Now $pL_n/Q=n/Q^2$, as claimed.
\end{proof}

\begin{proof}[Conclusion of the proof of Theorem~\ref{th:between}]
The complete blocks cost $O(N)$. In an unfinished block the
expression in the lemma is $O(1+N\delta)$ per drawing by counting
grid points and using $|M(L_n)|\le L_n/(2p^2)$. Even if this is our only block the cost is
\[
 O\big(\min(N,p^2)(1+N\delta)\big)=O(N),
 \qquad p^2\delta=p/Q<1 .
\]
Finally $f$ has slopes of absolute value at most one, so
$\sum_{n\le N} f(n/Q^2)=NG(N/Q^2)+O(N/Q^2)$.
Sum \eqref{eq:lower} and cancel the linear allowance to obtain
\eqref{eq:between}.
\end{proof}

How much room did we have for whole periods on the right?
At $N=Q^2$ the length $L_n\le Q/p$ falls short of $Q$ in every
drawing except the last when $p=1$.

For fixed marks the exact hits take the lead. By Appendix~\ref{sec:last},
\[
 A(N,I_Q)-P^\circ(N,I_Q)
 =\frac{NQ}{2p^3}G(N/Q^2)
  +\frac{3N\log N}{2\pi^2pQ}+O(N).
\]

\subsection{An empty diagonal}\label{sec:quarter}

Must we allow an error of order $N$ even at $N=Q^2$?
Put $I_Q=[0,1/Q]$ and go one term beyond the twelfth.

By \eqref{eq:betweenheight} the cuts require
$0\le j<k^2/(4n)\le n/Q^2\le1$. Thus $j=0$ and we need just
$0<k\le n/Q$. Counting by $k$ first gives
\[
 \sum_{n=1}^{Q^2}\lfloor n/Q\rfloor
 =\sum_{k=1}^Q(Q^2-Qk+1)=\frac{Q^3}2-\frac{Q^2}2+Q .
\]
Subtracting $n^2/(6Q^3)+n(1/Q+1/Q^3)/2$ per drawing
(Proposition~\ref{prop:reconstruction}) gives
\[
 P^\circ(Q^2,I_Q)=\frac7{36}Q^3-\frac12Q^2+\frac5{12}Q-\frac5{18Q}.
\]

Now for the diagonals. In drawing $n$ put $z=2n/Q$ and
$g_n(u)=1/2-u^2/(4n)$. We have exactly
\[
 \sum_{0\le k\le z}^{*} b(k^2/(4n))
 =\sum_{0\le k\le z}^{*}g_n(k)-\frac14+\frac14\mathbf1_{n=Q^2}.
\]
The diagonal $k=0$ is empty. We want $b(0)=0$ and have counted
half of $g_n(0)=1/2$. We give back a quarter just once, when
$n=Q^2$ and $k=2Q$, since $g_n(2Q)=-1/2$ and $b(1)=0$.

The trapezoidal rule up to $m=\lfloor z\rfloor$ costs $O(m/n)=O(1/Q)$
by \eqref{eq:trap}. If \mbox{$m<z$}, add $g_n(m)/2$ to the sum and
$\int_m^z g_n(u)\,du$ to the integral. For $m=0$ there are no trapezoids
and we get just the required $g_n(0)/2$ in the sum.
The difference is $(1/2-\{z\})g_n(z)+O(1/Q)$ since $|g_n'|\le1/Q$.
For $m=z$ we add nothing. Thus
\[
 A_n(I_Q)=\frac nQ-\frac{2n^2}{3Q^3}-\frac14
  +b(2n/Q)\left(\frac12-\frac n{Q^2}\right)
  +\frac14\mathbf1_{n=Q^2}+O(1/Q).
\]
In a block of $Q$ drawings, pair the residues $r$ and $Q-r$.
The values of $b(2n/Q)$ cancel, and the factor beside them
varies by at most $1/Q$. This costs $O(1)$ per block, $O(Q)$
in all. Hence $A(Q^2,I_Q)=5Q^3/18-Q^2/4+O(Q)$.

Subtract the cuts and we get $Q^3/12+Q^2/4+O(Q)$, even for
the single path by \eqref{eq:empty}. Since $G(1)=1/6$, the
remainder in \eqref{eq:between} is, by Appendix~\ref{sec:last},
\begin{equation}\label{eq:quarter}
 A(Q^2,I_Q)-P^\circ(Q^2,I_Q)-\frac{Q^3}{12}
 -\frac1{2Q}\sum_{n\le Q^2}\kappa(n)
 =\frac{Q^2}4-\frac{3Q\log Q}{\pi^2}+O(Q).
\end{equation}
There is the $+N/4$. We have subtracted the $-N/2$ of the cuts
from the $-N/4$ of the empty diagonal.

We might have saved ourselves the quarter. The only exact hits
are at the left end in every drawing and the right end in the last.
Half a unit apiece with half weight gives $(Q^2+1)/4$. Deduct this
instead of the share by length in \eqref{eq:quarter} and only $O(Q)$ remains.

At $2/3$ even the side we come from matters.
We shall do the arithmetic in Appendix~\ref{sec:dedekind}.

\subsection{Two moving marks}\label{sec:neighbors}

Can we save a factor $p$ in the $O(N)$ of \eqref{eq:between}
when $p$ grows? Take two consecutive reciprocals,
\[
 I_Q=\left[\frac1Q,\frac1p\right],\qquad Q=p+1,\quad p\ge2.
\]
Let us keep track of what is left over,
\[
 \mathcal R=A(N,I_Q)-P^\circ(N,I_Q)
       -\frac{NQ}{2p^3}G(N/Q^2)-\frac1{2pQ}\sum_{n\le N}\kappa(n).
\]
Stop at drawing $\lfloor Q^2/2\rfloor$ and the remainder is
positive for large $Q$. Go on to $Q^2$ and it is negative.
Where does it change sign in the limit?

\begin{proposition}\label{prop:neighbors}
Put $y=N/Q^2$. Uniformly for $1\le N\le Q^2$,
\begin{equation}\label{eq:neighborlimit}
 \frac{\mathcal R}{N}
 =f(y)-G(y)+O(1/Q)
 =\frac y2-\frac{2y^2}3+O(1/Q).
\end{equation}
The error constant is absolute.
\end{proposition}

\begin{proof}
Through drawing $Q^2$ the cuts take just one point.
In \eqref{eq:pathtriangle} only $(j,m)=(1,0)$ is possible,
since $Q^2-pQ=Q<p^2$. The discarded branches are empty.
In drawing $pQ$ the two old tangents meet at $(p(p-1),1)$.
Here is the test of Section~\ref{sec:three-points} again,
\[
                       F(t)=(pt-1)(Qt-1).
\]
Up to drawing $N$ its contribution is $\mathbf1_{N\ge pQ}\le N/(pQ)$.
By Proposition~\ref{prop:reconstruction} the two allowances cost
$O(N^3/Q^6+N^2/Q^4)=O(N/Q^2)$. The chord term is also
$O(N/Q^2)$, and the share of the exact hits is $O(N/Q)$ since
$\kappa(n)\le\sqrt n\le Q$. Thus $\mathcal R=A(N,I_Q)+O(N/Q)$.

Read the diagonals in the other order. In row $k\ge1$ we want
the drawings
\[
               pk/2\le n\le Qk/2,\qquad n\le N .
\]
Put $T=2N/Q$. For $k\le T$ the row is complete. If $k$ is even,
both ends are integers and we take two halves. If $k$ is odd,
just one end is integral and we take one half. Either way the
starred count is exactly the length $k/2$.

For $k<2p$ there is no jump of $b$ to worry about,
\[
  0<\frac{k}{2Q}\le\frac{k^2}{4n}\le\frac{k}{2p}<1 .
\]
The two bounds differ by less than $1/Q$. Replace the summand
by $1/2-k/(2Q)$ at a total cost of $O(T^2/Q)=O(N/Q)$ over
these complete rows.

At most three complete rows have $k\ge2p$, since $T\le2Q$.
At most three more are cut short, since $2N/p-T\le 2Q/p\le3$.
Stopping at $N$ gives no half weight of its own. Each such row costs
$O(k)=O(N/Q)$, replacement included for a complete row.

Adding up the complete rows gives
\[
 A(N,I_Q)=\sum_{1\le k\le T}\frac k2\left(\frac12-\frac{k}{2Q}\right)
    +O(N/Q)=\frac{T^2}8-\frac{T^3}{12Q}+O(N/Q).
\]
Indeed the summand, as a function of $k$, has bounded slope on
$[0,T]$. Replacing the sum by the integral costs $O(T)$ even
if $T<1$ and the sum is empty. Substitute $T=2N/Q$ and divide
by $N$ to get \eqref{eq:neighborlimit}.
\end{proof}

Look again at Figure~\ref{fig:chords}. We are comparing the
height of the arch at $y$ with its mean height up to $y$.
At $y=1/2$ the height exceeds its mean by $1/12$.
At $y=3/4$ they agree. By $y=1$ the arch has come down to
zero and its mean is still $1/6$. Thus
\[
             \mathcal R=-N/6+O(\sqrt N)\qquad(N=Q^2).
\]
There goes our proposed saving.

Which fraction would have suggested the whole curve?
The one just \emph{outside} the interval. Put $x=\sqrt y$.
Measured from zero in units of $1/\sqrt N$, our marks are at
$x$ and $x+x/p$. Differentiate the second line of \eqref{eq:Hf}
to find
\[
                  x^2H'(x)=f(x^2)-G(x^2)\qquad(x>0).
\]
Even at $x=1$ this works, since $f$ is continuous. In fact
$H'$ is Lipschitz on $[0,3/2]$ by the cubic of
Proposition~\ref{prop:short} up to $1$ and the last identity
beyond it. Replacing the increment of $H$ by $(x/p)H'(x)$
costs $O(x^2/p^2)$. The contribution of zero in
Theorem~\ref{th:arc}, divided by $N$, is therefore
\[
 \sqrt N\big(H(x+x/p)-H(x)\big)
 =\frac Qp x^2 H'(x)+O(1/Q)=f(y)-G(y)+O(1/Q).
\]
The error in that theorem is too large to prove
\eqref{eq:neighborlimit}. Counting by $k$ has settled it.

\section{Completing all the squares at once}\label{sec:frequency}

In Section~\ref{sec:diag} we knew where to complete the square.
We had chosen $2/3$ ourselves. When both ends of the arc move,
a change in the order of summation lets us complete the square
at every rational point at once.

\subsection{From one sum to another}

Write $\e(x)=e^{2\pi i x}$. Our sawtooth has Fourier series
\begin{equation}\label{eq:series}
 b(x)=\frac1\pi\sum_{h\ge1}\frac{\sin(2\pi h x)}{h}.
\end{equation}
Integration by parts gives the coefficients. At a jump every
sine vanishes. We check convergence in Section~\ref{sec:reciprocity}.

In drawing $n$ there are only finitely many diagonals.
Collecting their $h$th harmonics gives
\[
 G_{n,h}(I):=\sum_{k/(2n)\in I}^{*}\e\big(hk^2/(4n)\big),\qquad
 A_n(I)=\lim_{M\to\infty}\frac1\pi\operatorname{Im}
              \sum_{h=1}^M\frac{G_{n,h}(I)}h .
\]
Huang and Li \cite[Theorem~1]{HL} sum $\lfloor k^2/(4n)\rfloor$
for one drawing. We want to follow a single harmonic through
many drawings.

Read the last formula of the lemma first. In this identity of
Landsberg and Schaar \cite[formula~(1)]{AR} there are just $h$
terms on the right, however large $n$ gets.

\begin{lemma}[Transformation of a quadratic sum]\label{lem:transform}
Let $n,h$ be positive integers and $I=[\alpha,\beta]$ with
$0\le\alpha<\beta\le1$. For either endpoint $\gamma$ and each
integer $r$ put
\[
 U_{h,r}(\gamma,n)=2\sqrt{n/h}
        \int_0^{\sqrt{nh}(\gamma-r/h)}\e(v^2)\,dv .
\]
Then, with an absolute error constant,
\begin{equation}\label{eq:transform}
 G_{n,h}(I)=\sum_{r=0}^h \e(-nr^2/h)
 \big(U_{h,r}(\beta,n)-U_{h,r}(\alpha,n)\big)+O(\log(2h)).
\end{equation}
On the full interval we also have the exact identity
\begin{equation}\label{eq:complete}
 G_{n,h}([0,1])=(1+i)\sqrt{n/h}\sum_{r=0}^{h-1}\e(-nr^2/h).
\end{equation}
\end{lemma}

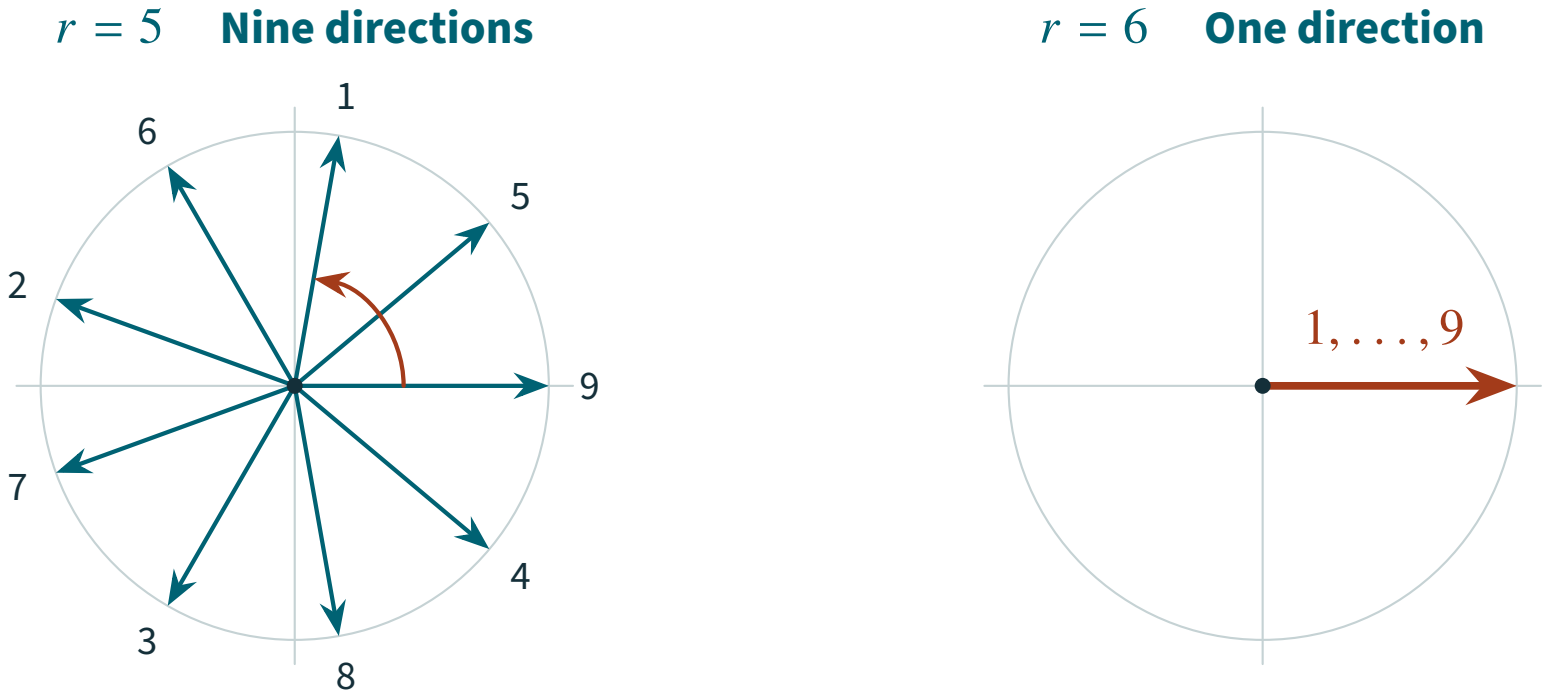
\begin{figure}[htbp]
\centering
\begin{tikzpicture}[font=\sffamily\small,>=Stealth,ink,thick,
                    line join=round,line cap=round]
\foreach \h in {0,1}{
\begin{scope}[xshift={\h*6.4cm}]
\draw[guide] (0,0) circle (1.68);
\draw[guide] (-1.84,0)--(1.84,0) (0,-1.84)--(0,1.84);
\ifnum\h=0
\node[above,letter,sea] at (0,2.14) {$r=5$ \quad Nine directions};
\foreach \n in {1,...,9}{
\draw[sea,->] (0,0)--({80*\n}:1.68);
\node[tinylabel] at ({80*\n}:1.95) {\n};}
\draw[clay,->] (0:.72) arc (0:80:.72);
\else
\node[above,letter,sea] at (0,2.14) {$r=6$ \quad One direction};
\draw[clay,->,line width=1.45pt] (0,0)--(1.68,0);
\node[above=3pt,clay] at (.80,0) {$1,\ldots,9$};
\fi
\fill[ink] (0,0) circle(1.5pt);
\end{scope}}
\end{tikzpicture}%
\caption[Four whole turns are as good as none.]{\textbf{Four whole turns are as good as none.}
In \eqref{eq:complete} we fix $n$ and sum over $r$. Here we fix
$r$ and draw $\e(-nr^2/9)$ for $n=1,\ldots,9$. Follow the numbers
on the left. A turn of $-25/9$ of a revolution lands us exactly
where a turn of $2/9$ would. We visit each ninth root of unity
once. On the right each step takes us four times round the circle
and leaves us at $1$.}
\label{fig:phases}
\end{figure}

Take $h=9$. For $r=5$ the nine arrows in Figure~\ref{fig:phases}
add up to zero. Giving the $n$th arrow length $\sqrt n$ spoils
the cancellation. But the partial sums of the unit arrows
are bounded by nine, so \eqref{eq:psum} gives $O(\sqrt N)$ for
the first $N$ weighted arrows. For $r=6$ they all point the
same way. We get $\sum_{n\le N}\sqrt n$, of order $N^{3/2}$,
from the fraction $6/9=2/3$.

On a shorter arc \eqref{eq:transform} keeps both $r=0$ and $r=h$.
Their exponentials agree but their integrals have different ends.
For any $r$, the arrow stays put as $n$ varies just when $h\mid r^2$.
Writing $r/h=a/p$ in lowest terms, set $h=mp$, $r=ma$.
Then $p\mid ma^2$ forces $p\mid m$, so
\begin{equation}\label{eq:ray}
   (h,r^2/h,r)=\ell(p^2,a^2,pa),\qquad \ell=1,2,\ldots .
\end{equation}
Thus $(P,Q,W)=(h,r^2/h,r)$ runs along a ray on the cone $PQ=W^2$.
For $2/3$ we get $(9,4,6)$, $(18,8,12)$, $(27,12,18),\ldots$.

Where do the numbers $9,4,6$ occur on our graph paper?
At $t=2/3$ the ninth parabola passes through $(1,4)$
(Figure~\ref{fig:corner}). There is the $4$. The $6$ is half
the number $k=9+4-1=12$ of its diagonal. In drawing $P$
the point at $t=W/P$ is
\[
       P\big((1-t)^2,t^2\big)=(P-2W+Q,Q).
\]

For real $p,a$ not both zero,
\[
                 [p:a]\longmapsto[p^2:a^2:pa]
\]
is the \emph{quadratic Veronese map} of the projective line onto
the conic $PQ=W^2$. Multiplying all entries in brackets by the
same nonzero number changes nothing. Thus $[3:2]=[6:4]$.
For $P\ne0$ we can read off $[p:a]=[P:W]$, and the remaining
point $[0:1:0]$ comes from $[0:1]$.

Projective geometry allows us to forget a common factor.
Arithmetic promptly asks us to put it back. For reduced $a/p$
the height $na^2/p^2$ is integral just when $p^2\mid n$,
and then the other coordinate is integral too. The drawings
with a hit at $a/p$ are precisely the frequencies on its ray.

\medskip
\noindent\emph{The sawtooth comes back.}
Let us sum one whole ray for the endpoint $\gamma$.
We justify the rearrangement in Section~\ref{sec:stationary}.
Put $z=p\sqrt n(\gamma-a/p)$. For $h=\ell p^2$ the upper
limit in $U_{h,r}$ is $\sqrt\ell\,z$. Substitute $v=\sqrt\ell\,w$,
multiply by $1/(\pi h)$ and take imaginary parts. We get
\begin{equation}\label{eq:combine}
 \frac{2\sqrt n}{\pi p^3}\sum_{\ell\ge1}\frac1\ell
       \int_0^z \sin(2\pi\ell w^2)\,dw
 =\frac{\sqrt n}{p^3} F_0(z),\qquad
 F_0(z)=2\int_0^z b(w^2)\,dw .
\end{equation}
We have used \eqref{eq:series} backwards. The factors $1/h$ and
$1/\sqrt h$ supply the $p^{-3}$ that cost us two averages
in Section~\ref{sec:diag}.

Put $x=p\sqrt N(\gamma-a/p)$, so $z=x\sqrt{n/N}$. On adding
the drawings and dividing by $N^{3/2}$ we recognize a Riemann sum
\[
 \frac1{p^3N}\sum_{n\le N}\sqrt{n/N}\,F_0(x\sqrt{n/N})
 \qquad\text{for}\qquad
 \frac1{p^3}\int_0^1\sqrt s\,F_0(x\sqrt s)\,ds
 =\frac{H(x)}{p^3}.
\]
The difference at $\beta$ and $\alpha$ gives the contribution
of $a/p$ in Theorem~\ref{th:arc}.

For the general van der Corput transformation see Vandehey
\cite[Theorem~1.2]{Vandehey}, and for an endpoint passing a
critical point in a quadratic sum see Paris \cite[Theorem~1]{Paris}.
For $y=x^2/4$ Huang \cite[\S3, (3.12)--(3.14)]{Huang} obtains
the same dual phase $-nr^2/h$.

Some arrows turn very slowly. On a first reading, allow
$O(N\log^2(2N))$ for the rotating terms and the two steps
leading to them. Go straight to Section~\ref{sec:stationary}
to see what happens when $x$ moves with $N$.

\needspace{9\baselineskip}
\subsection{The calculation behind reciprocity}\label{sec:reciprocity}

The half weights in Poisson summation and the value of $b$
at a jump come from the same calculation. Let $w$ have period one.
Divide a period into finitely many intervals on each of which
$w$ is smooth up to both ends, allowing jumps between intervals.
In the Fourier sum at $x$ insert the coefficients
$\int_0^1 w(t)\e(-ht)\,dt$. After translation we are integrating
$w(x-t)$ against the Dirichlet kernel
\[
 D_M(t)=\sum_{|h|\le M}\e(ht)
       =\frac{\sin((2M+1)\pi t)}{\sin(\pi t)}
       \qquad(t\notin\Z).
\]
This kernel is even with integral one. Pairing $t$ and $-t$
and subtracting the mean of $w(x+)$ and $w(x-)$ leaves
\[
 \int_0^{1/2}
 \frac{w(x+t)+w(x-t)-w(x+)-w(x-)}{\sin(\pi t)}
          \sin((2M+1)\pi t)\,dt .
\]
The quotient has a smooth right extension at zero, so integration
by parts on each piece gives $O_{w,x}(1/M)$. This proves
\eqref{eq:series}. See also \cite[Chapter~2]{SS}.

We also need the Fresnel integral and its tail,
\begin{equation}\label{eq:fresnel}
 \int_{\R}\e(c v^2)\,dv=\frac{1+i}{2\sqrt c},
 \qquad
 \left|\int_T^\infty \e(c v^2)\,dv\right|\ll\frac1{cT}
 \qquad(c,T>0).
\end{equation}
Insert $e^{-\pi\epsilon v^2}$ with $\epsilon>0$. The square of
the damped integral is $(\epsilon-2ic)^{-1}$ by polar coordinates.
Choose the root continuous from the positive Gaussian integral
at $c=0$. On $[T,\infty)$ write
the integrand as its derivative divided by $-2\pi(\epsilon-2ic)v$
and integrate by parts. The boundary term and the integral
involving $v^{-2}$ are both $O(1/(cT))$ uniformly for
$\epsilon\ge0$. We may therefore let $\epsilon$ decrease to zero,
first on a finite interval and then in the whole integral.

\begin{proof}[Proof of Lemma~\ref{lem:transform}]
Put $u=2n\alpha$, $v=2n\beta$. By Poisson summation,
\begin{equation}\label{eq:poisson}
 G_{n,h}(I)=\lim_{M\to\infty}\sum_{r=-M}^{M} J_r,\qquad
 J_r=\int_u^v \e\big(hx^2/(4n)-rx\big)\,dx .
\end{equation}
Indeed, take $F(x)=\e(hx^2/(4n))$ on $[u,v]$ and zero elsewhere.
Join up the unit intervals to see that the periodic sum
$\sum_{j\in\Z} F(x+j)$ has $r$th Fourier coefficient $J_r$.
At zero its two one-sided limits average to the starred sum.

Completing the square gives
\begin{equation}\label{eq:square}
 J_r=\e(-nr^2/h)
     \int_{u-2nr/h}^{v-2nr/h}\e\big(hy^2/(4n)\big)\,dy .
\end{equation}
Changing $r$ to $r+h$ leaves the exponential unchanged and slides the
interval to the left by $2n$. For $I=[0,1]$ this is its length.
For each class modulo $h$ the intervals fit end to end and in
the limit fill the line. The integral is $(1+i)\sqrt{n/h}$
by \eqref{eq:fresnel}. Restoring the phases and summing the
$h$ classes gives \eqref{eq:complete}.

On a shorter arc the intervals leave gaps. For $0\le r\le h$,
substitution of $y=2\sqrt{n/h}\,v'$ gives the sum in
\eqref{eq:transform}. For $-2h\le r<0$ the nearer end in
\eqref{eq:square} is at least $2n|r|/h$ to the right of zero.
Subtracting two tails in \eqref{eq:fresnel} gives $J_r\ll1/|r|$.
Likewise $J_r\ll1/(r-h)$ for $h<r\le2h$. Together these cost
$O(\log(2h))$.

For $|r|>2h$ the derivative $hx/(2n)-r$ has magnitude at
least $|r|/2$. Integrating by parts gives
\[
 J_r=-\left[\frac{\e(hx^2/(4n))\e(-rx)}{2\pi i r}\right]_u^v
      +O(h/r^2).
\]
Indeed, the reciprocal derivative is $-1/r+O(h/r^2)$
and the second derivative of the phase integrates to at most $h$.
The errors sum to $O(1)$. Pairing $r$ and $-r$ leaves boundary
terms involving tails of $\sum_{r\ge1}\sin(2\pi r x)/r$.

The partial sums are bounded \emph{uniformly} in $x$.
Write $\dist{x}$ for the distance to the nearest integer.
At an integer every sine vanishes. Otherwise use
$|\sin(2\pi r x)|\le2\pi r\dist{x}$ up to $r=1/\dist{x}$.
Above this cutoff use \eqref{eq:psum} and
\[
 \left|\sum_{j=1}^m\e(jx)\right|\le \frac2{|1-\e(x)|}
 \le\frac1{2\dist{x}},
\]
by concavity of sine on $[0,\pi/2]$. The first weight $1/r$
is then less than $\dist{x}$, so both ranges cost $O(1)$.
\end{proof}

By \eqref{eq:fresnel}, $U_{h,r}(\gamma,n)\ll\sqrt{n/h}$ uniformly.
For $h\gamma\ne r$, extending the upper limit to $+\infty$
or $-\infty$ according to its sign gives
\begin{equation}\label{eq:far}
 U_{h,r}(\gamma,n)=
 \operatorname{sgn}(h\gamma-r)\frac{1+i}{2}\sqrt{n/h}
       +O\big(1/|h\gamma-r|\big).
\end{equation}

\subsection{How close is a square to a multiple?}\label{sec:error}

A square $k^2$ near a multiple of $4n$ puts us close to a jump
of $b$. After transformation a square $r^2$ near a multiple of
$h$ gives us an arrow that turns slowly. One estimate covers both.

\begin{lemma}\label{lem:roots}
Let $\tau(m)$ count the positive divisors of $m$. Then
\[
 \mathcal D(m)=\sum_{\substack{0\le x<m\\m\nmid x^2}}
       \frac1{\dist{x^2/m}}\ll m\,\tau(m)\log(2m).
\]
\end{lemma}

\begin{proof}
It is easier to compare two roots than to find either of them.
Fix a sign and $1\le d\le m/2$. Each root of $x^2\equiv\pm d
\pmod m$ contributes $m/d$, allowing a double count if $2d=m$.
If $y$ is one root, then $m\mid(x-y)(x+y)$ for every root $x$.
Put $a=\gcd(m,x-y)$ and $b=m/a$. Then $a\mid x-y$ and $b\mid x+y$,
determining $x$ modulo $\operatorname{lcm}(a,b)=m/g$ with
$g=\gcd(a,b)$.

This allows at most $g$ roots modulo $m$ for each factorization $m=ab$.
But $g$ divides $2y$ and $g^2\mid m$, so $g^2\mid4d$.
Thus $d$ is a multiple of $g^2/\gcd(4,g^2)$, and
\[
 \frac{\mathcal D(m)}m
 \le 2\sum_{ab=m} g\sum_{\substack{1\le d\le m/2\\g^2\mid4d}}\frac1d
 \ll \log(2m)\sum_{ab=m}\frac1g
 \le \tau(m)\log(2m). \qedhere
\]
\end{proof}

\subsection{The rotating terms}\label{sec:rotating}

The proof of Theorem~\ref{th:arc} requires five estimates.
Here are the costs over $N$ drawings, uniform in both endpoints.
\[
\begin{array}{@{}ll@{}}
 \text{Fourier cutoff, transformation, rotating terms} & O(N\log^2(2N))\ \text{each}\\
 \text{Completion of rays, Riemann sum} & O(N\log(2N))\ \text{each}
\end{array}
\]

Stop \eqref{eq:series} at $h=N$. The error is zero at integers
and $O(1/(N\dist{x}))$ elsewhere by \eqref{eq:psum} and the geometric
sum bound. Since $k=0,\ldots,2n$ are distinct modulo $4n$,
the truncation error in $A(N,I)$ satisfies, by Lemma~\ref{lem:roots},
\begin{equation}\label{eq:trunc}
 |E_{\mathrm{trunc}}|
 \ll \frac1N\sum_{n\le N}\mathcal D(4n)\ll N\log^2(2N),
\end{equation}
using $\sum_{m\le X}\tau(m)=\sum_{a\le X}\lfloor X/a\rfloor
\le X(1+\log X)$.

The cost of \eqref{eq:transform} is
$O(N\sum_{h\le N}\log(2h)/h)=O(N\log^2(2N))$.
For each endpoint $\gamma$ we are left with
\begin{equation}\label{eq:remaining}
 \frac1\pi\operatorname{Im}
 \sum_{h\le N}\frac1h\sum_{r=0}^h\sum_{n\le N}
      \e(-nr^2/h)\,U_{h,r}(\gamma,n).
\end{equation}

\begin{lemma*}[Rotating phases]
The terms with $h\nmid r^2$ in \eqref{eq:remaining}
contribute $O(N\log^2(2N))$ uniformly for $0\le\gamma\le1$.
\end{lemma*}

\begin{proof}
The partial sums of $\e(-nr^2/h)$ are $O(1/\dist{r^2/h})$.
For $V$ continuously differentiable on $[1,N]$, write
$V(n)=V(N)-\int_n^N V'(t)\,dt$ and collect partial sums under
the integral. This gives
\begin{equation}\label{eq:abel}
 \left|\sum_{n\le N}\e(-nr^2/h)V(n)\right|
 \ll\frac{|V(N)|+\int_1^N|V'(t)|\,dt}{\dist{r^2/h}}.
\end{equation}

For $|h\gamma-r|\ge1/2$ use \eqref{eq:far}. Its errors sum over
$r$ to $O(\log(2h))$ per drawing and frequency, hence to
$O(N\log^2(2N))$ in all. For the main terms take $V(t)=\sqrt t$
in \eqref{eq:abel}. Lemma~\ref{lem:roots} bounds their total by
a constant times
\[
 \sqrt N\sum_{h\le N}\frac{\mathcal D(h)}{h^{3/2}}
 \ll\sqrt N\log(2N)\sum_{h\le N}\frac{\tau(h)}{\sqrt h}
 \ll N\log^2(2N).
\]
For the last step write $h=ab$ and sum $(ab)^{-1/2}$ over $b$ first.

At most one $r$ satisfies $|h\gamma-r|<1/2$. Here keep the integral.
For $V(t)=U_{h,r}(\gamma,t)$, differentiating the prefactor and
the upper limit separately gives
\[
 |V'(t)|\ll (th)^{-1/2}+|\gamma-r/h|
              \ll (th)^{-1/2}+1/h .
\]
Since $\dist{r^2/h}\ge1/h$, \eqref{eq:abel} gives
$O(\sqrt{Nh}+N)$. Multiply by $1/h$ and sum over $h\le N$
to get $O(N\log(2N))$.
\end{proof}

\subsection{Adding the terms with constant phase}\label{sec:stationary}

For $0\le r\le h$ there are $\kappa(h)+1$ solutions to $h\mid r^2$,
counting the zero class twice. To restore all frequencies $h>N$
on the rays, use $U_{h,r}\ll\sqrt{n/h}$ and \eqref{eq:ksum}
on $2^jN<h\le2^{j+1}N$. The cost is bounded by a constant times
\[
 N^{3/2}\sum_{h>N}\frac{\kappa(h)+1}{h^{3/2}}
       \ll N\log(2N).
\]
This proves absolute convergence
of the series of integrals and permits grouping by rays.

In \eqref{eq:combine} the geometric sum bound gives uniform convergence
outside arbitrarily short intervals about the finitely many $w$
between $0$ and $z$ with $w^2\in\Z$. On those intervals the
partial sums are uniformly bounded by the proof of
Lemma~\ref{lem:transform}. We may therefore sum under the integral.

By \eqref{eq:fresnel} the integral of each sine in
\eqref{eq:combine} is $O(\ell^{-1/2})$ uniformly in $z$
and tends to $1/(4\sqrt\ell)$ as $z\to+\infty$. Since
$\sum\ell^{-3/2}$ converges, $F_0$ is bounded and we obtain
\[
 F_0(+\infty)=\frac{\zeta(3/2)}{2\pi},\qquad
 H(+\infty)=\int_0^1\sqrt s\,F_0(+\infty)\,ds=K .
\]
For the second limit omit $0\le s\le\epsilon$ at cost
$O(\epsilon^{3/2})$ and use uniform convergence on the rest.

Finally compare the Riemann sum with its integral. For $p>\sqrt N$
both together cost $O(N^{3/2}\sum_{p>\sqrt N}(p+1)/p^3)=O(N)$.
For $p\le\sqrt N$ put $c=p(\gamma-a/p)$. Since $F_0$ is bounded
and $|F_0(z)-F_0(w)|\le|z-w|$, for $n-1\le t\le n$ we have
\[
 \big|\sqrt n F_0(c\sqrt n)-\sqrt t F_0(c\sqrt t)\big|
 \ll \sqrt n-\sqrt t+|c|(n-t).
\]
As $|c|\le p$, the error is $O(\sqrt N+pN)$ per fraction,
or $O(N\log(2N))$ in all with weights $p^{-3}$. Now
$\int_0^N\sqrt t\,F_0(c\sqrt t)\,dt=N^{3/2}H(c\sqrt N)$.
Subtracting the results at the two ends gives \eqref{eq:uniform}.

\subsection{How fast does the contribution settle down?}

Letting $x\to\infty$ in \eqref{eq:Hf} gives
\begin{equation}\label{eq:J}
 \frac16\int_0^\infty f(y)y^{-3/2}\,dy=K .
\end{equation}
Indeed $0\le f(y)\le\min(y,1/4)$ ensures convergence and
the second term in \eqref{eq:Hf} tends to zero.

Why is there no term of order $1/x$? Replace $f$ by its mean
$1/6$ in the missing tail of the integral and in the extra term
of \eqref{eq:Hf}. Each gives $1/(18x)$, with opposite signs.
By periodicity $\int_0^Y(f(y)-1/6)\,dy$ is bounded. This leaves
$O(x^{-3})$ in the extra term. Integration by parts with the
same primitive leaves $O(x^{-3}+\int_{x^2}^\infty y^{-5/2}\,dy)
=O(x^{-3})$ in the tail. This proves Theorem~\ref{th:arc}.

\subsection{The cuts we passed on the way}\label{sec:transitions}

Fix a side of $a/p$, with $Q=q_0+jp$. For the selected path
we can now let $x=\sqrt N/Q$ grow in \eqref{eq:boundedgap}.

\begin{corollary}\label{cor:match}
For every such $Q$ we have
\begin{equation}\label{eq:match}
 A(N,I_Q)-P_{\ge Q}(N)
 =\frac{NQ}{2p^3}G(N/Q^2)
   +O_p\big(N^{3/2}/Q^2+N\log^2(2N)\big).
\end{equation}
For the first admissible $Q\ge N^{1/3}$ we have
\[
 A(N,I_Q)=P_{\mathcal C}(N)+O_p(N\log^2(2N)).
\]
\end{corollary}

\begin{proof}
By oddness of $H$, $r=a/p$ contributes $N^{3/2}H(x)/p^3$
in \eqref{eq:uniform} on either side. Put $\eta=1/(pQ)$.
If $0<|b/d-r|\le2\eta$, then $1/(pd)\le2\eta$, so $d\ge Q/2$.
At most $1+4d\eta$ numerators qualify. As $H$ is bounded,
the total in units of $N^{3/2}$ is
$\ll\sum_{d\ge Q/2}(1+4d\eta)d^{-3}\ll Q^{-2}$.

For $|b/d-r|>2\eta$ the two marks lie on the same side of
$b/d$, each at distance at least $|b/d-r|/2\ge1/(2pd)$.
Both arguments of $H$ have magnitude at least $\sqrt N/(2p)$.
Their limiting values cancel, leaving $O_p(N^{-3/2})$
by Theorem~\ref{th:arc}. Summing with weights $d^{-3}$ gives
\[
 A(N,I_Q)=\frac{N^{3/2}}{p^3}H(x)
           +O_p\big(N^{3/2}/Q^2+N\log^2(2N)\big).
\]
Subtract \eqref{eq:tail} and apply \eqref{eq:gap} to get \eqref{eq:match}.

For the first admissible $Q\ge N^{1/3}$ we have $Q=N^{1/3}+O_p(1)$.
Replacing $H(x)$ by $K$ now costs $O_p(Q^3)=O_p(N)$.
Since $N^{3/2}/Q^2\le N^{5/6}$, \eqref{eq:channel} gives the claim.
\end{proof}

When is the error small? Fix $p$. In units of $NQ$ it is
$O_p(\sqrt N/Q^3+\log^2(2N)/Q)$ in \eqref{eq:match} and
$O((\log N)/Q^2+1/Q)$ in \eqref{eq:between} with hits included.

Since $G(+\infty)=1/6$,
\[
\begin{aligned}
 A(N,I_Q)-P_{\ge Q}(N)&\sim\frac{NQ}{12p^3}
 &\text{if}\quad &N^{1/6}=o(Q),\quad Q=o(\sqrt N),\\
 A(N,I_Q)-P^\circ(N,I_Q)&\sim\frac{NQ}{12p^3}
 &\text{if}\quad &\sqrt{\log N}=o(Q),\quad Q=o(\sqrt N).
\end{aligned}
\]
Here $u=o(v)$ means $u/v\to0$, and $u\sim v$ means $u/v\to1$.
Keep just the lower condition in each line. Both ratios then equal
$6G(N/Q^2)+o(1)$. For $r=\{Y\}$, integrating the last arch gives
\[
                 6G(Y)-1=\frac{r(1-r)(2r-1)}Y .
\]
Thus $Q=o(\sqrt N)$ suffices. Whole arches and half arches
work too, even at $N=Q^2$. But take $p=1$, $N=m^2$, $Q=2m$.
Both ratios now tend to $6G(1/4)=5/8$.

At the lower thresholds the two counts part company.
For $Q\sim c\sqrt{\log N}$ with $c>0$, the exact hits enter.
By \eqref{eq:between} and Appendix~\ref{sec:last},
\[
 \frac{A(N,I_Q)-P^\circ(N,I_Q)}{N\sqrt{\log N}}
 \longrightarrow
 \frac{c}{12p^3}+\frac{3}{2\pi^2pc}.
\]

On the path the fractions \emph{strictly between} the marks enter
at $Q\sim cN^{1/6}$. With $R=\zeta(2)/\zeta(3)$ we claim
\[
 \frac{A(N,I_Q)-P_{\ge Q}(N)}{N^{7/6}}
 \longrightarrow \frac{c}{12p^3}+\frac{KR}{pc^2}.
\]

Write $b/Q$ for the other mark. The determinant condition
makes $(a,p),(b,Q)$ a basis of $\Z^2$. A fraction $m/d$ with
$d>0$ lies strictly inside just when the coordinates $u,v$ of
$(m,d)$ in this basis are positive. As the inverse is integral,
$\gcd(m,d)=\gcd(u,v)$. The interior weights in Corollary~\ref{cor:fixed} sum to
\[
 \sum_{\substack{u,v\ge1\\\gcd(u,v)=1}}\frac1{(pu+Qv)^3}
 =\frac{R}{2pQ^2}+O(Q^{-3}).
\]
Indeed, restoring common divisors multiplies the sum by $\zeta(3)$.
For fixed $v$, integrating over $0<u<\infty$ in place of summing
gives $1/(2pQ^2v^2)$ with error at most $1/(Qv)^3$. Sum over $v$.

Give the ends half weight. The moving end costs $O(N^{3/2}/Q^3)=O(N)$.
In Corollary~\ref{cor:fixed} take $B=Q$, with error
$O(N\log^2(2N)+Q^3)$. For the path use \eqref{eq:tail} and
\eqref{eq:gap}, with $H(x)=K+O(x^{-3})$ and $G(x^2)=1/6+O(x^{-2})$.
We find
\[
 \begin{aligned}
 A(N,I_Q)&=\frac{KN^{3/2}}{p^3}
          +\frac{KR N^{3/2}}{pQ^2}+o(N^{7/6}),\\
 P_{\ge Q}(N)&=\frac{KN^{3/2}}{p^3}
              -\frac{NQ}{12p^3}+O_p(N+Q^3).
 \end{aligned}
\]
Subtract and divide by $N^{7/6}$ to prove the claim.

Finally at the first admissible $Q\ge N^{1/3}$,
\eqref{eq:channel}, \eqref{eq:tail} and \eqref{eq:gap} give
\[
 P_{\mathcal C}(N)-P_{\ge Q}(N)
 =\frac{NQ}{2p^3}G(N/Q^2)+O_p(N)
 =\frac{N^{4/3}}{12p^3}+O_p(N).
\]
Here $G(Y)=1/6+O(1/Y)$. These cuts account for the entire main
term of \eqref{eq:match}.

Back at $2/3$, let $N$ tend to infinity first, then $Q$
through $5,8,11,\ldots$. By \eqref{eq:oneside} and
\eqref{eq:tail} both answers in units of $N^{3/2}/27$ tend
to $K$. Taking $N=Q^2$ gave us the twelfth in \eqref{eq:critical}.

\section{Ramanujan's square roots}\label{sec:columns}

\subsection{Turn the drawing over}

Where shall we put the next vertex after $(1,1)$ in
Figure~\ref{fig:chords}? So far we have gone one unit to the
right and put it at $(2,4)$. Suppose we go one unit \emph{up}
instead. We arrive at $(\sqrt2,2)$, and by the time we get to
$(2,4)$ we have drawn three chords in place of one.

Write $\delta_j=\sqrt{j+1}-\sqrt j$ for the horizontal span
between heights $j$ and $j+1$. Reflect in $y=v$. Our points
become $(j,\sqrt j)$, and there before us is the trapezoidal
rule for $\sqrt v$.

\begin{figure}[htbp]
\centering
\resizebox{.98\linewidth}{!}{\begin{tikzpicture}[font=\sffamily\small,>=Stealth,ink,thick,
                    line join=round,line cap=round]
\begin{scope}[x=1.36cm,y=1.36cm]
\node[letter,sea] at (1,4.44) {Mark the heights};
\foreach \j in {1,2,3,4}{
\draw[guide] (0,\j)--({sqrt(\j)},\j);
\node[left=2pt] at (0,\j) {$\j$};}
\draw[slate,thin,->] (0,0)--(2.42,0) node[right] {$v$};
\draw[slate,thin,->] (0,0)--(0,4.2) node[above left] {$y$};
\fill[soil] (0,0)--(1,1) --plot[domain=1:0,samples=36,variable=\u] (\u,{\u*\u})--cycle;
\draw[shore,domain=0:2,samples=64,variable=\u] plot(\u,{\u*\u});
\foreach \j in {1,...,4}{
\draw[ochre] ({sqrt(\j-1)},\j-1)--({sqrt(\j)},\j);
\fill[ink] ({sqrt(\j)},\j) circle(1.7pt);}
\node[below left] at (0,0) {0};
\draw[dguide] (1,1)--(1,0) node[below] {1};
\node[right] at (1.42,2) {$(\sqrt2,2)$};
\node[sea] at (.51,3.55) {$y=v^2$};
\end{scope}
\begin{scope}[xshift=6.55cm,yshift=1.2cm,x=1.36cm,y=1.36cm]
\node[letter,sea] at (2,3.556) {Interchange the coordinates};
\foreach \j in {1,2,3,4}{
\draw[guide] (\j,0)--(\j,{sqrt(\j)});
\node[below=2pt] at (\j,0) {$\j$};}
\draw[slate,thin,->] (0,0)--(4.32,0) node[right] {$v$};
\draw[slate,thin,->] (0,0)--(0,2.50) node[above] {$y$};
\fill[soil] (0,0)--(1,1)--plot[domain=1:0,samples=36,variable=\u] ({\u*\u},\u)--cycle;
\draw[shore,domain=0:2,samples=64,variable=\u] plot({\u*\u},\u);
\foreach \j in {1,...,4}{
\draw[ochre] (\j-1,{sqrt(\j-1)})--(\j,{sqrt(\j)});
\fill[ink] (\j,{sqrt(\j)}) circle(1.7pt);}
\node[below left] at (0,0) {0};
\draw[dguide] (1,1)--(0,1) node[left] {1};
\node[above left=2pt] at (2,1.42) {$(2,\sqrt2)$};
\node[sea,above] at (3.4,2.25) {$y=\sqrt v$};
\node[anchor=north] at (2,-.55) {The first area stays $1/6$.};
\end{scope}
\end{tikzpicture}%
}\par\medskip
\begin{tikzpicture}[font=\sffamily\small,>=Stealth,ink,thick,
                    line join=round,line cap=round]
\begin{scope}[x=7.6cm,y=85cm]
\fill[soil] (0,0)--plot[domain=0:1,samples=60,variable=\w] (\w,{sqrt(1+\w)-1-(sqrt(2)-1)*\w})--(1,0)--cycle;
\draw[shore,domain=0:1,samples=60,variable=\w] plot(\w,{sqrt(1+\w)-1-(sqrt(2)-1)*\w});
\draw[slate,thin] (0,.021)--(0,0) node[below] {1}--(1,0) node[below] {2}--(1.055,0) node[right] {$v$};
\draw[guide,dashed] (0,.01) node[left,ink] {$0.01$}--(1,.01);
\node[slate,right,align=left] at (1.035,.0105) {Height above\\the chord};
\end{scope}
\end{tikzpicture}%
\caption[The same piece of paper, turned over.]{\textbf{The same piece of paper, turned over.}
The shaded segment on the left has become the error of the
first trapezoid on the right. Can you see the second segment?
Its area is only $(\sqrt2-1)^3/6$. Below, we have subtracted
the chord from $\sqrt v$ on $[1,2]$ and stretched the difference
vertically.}
\label{fig:roots}
\end{figure}
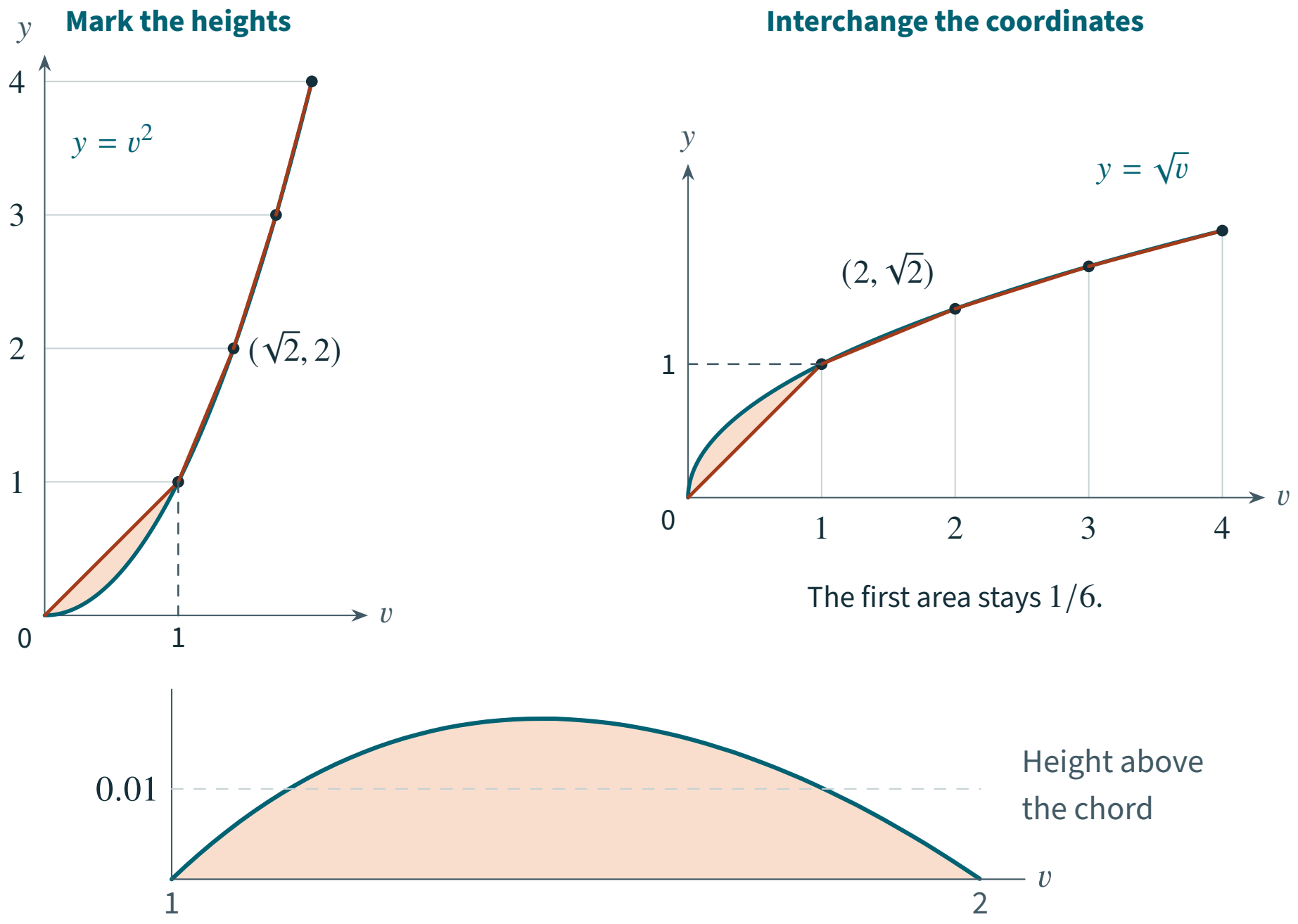

Reflection preserves area, so Section~\ref{sec:first} tells
us just how much we lose on $[j,j+1]$,
\begin{equation}\label{eq:cubes}
 \int_j^{j+1}\sqrt v\,dv-\frac{\sqrt j+\sqrt{j+1}}2
    =\frac{\delta_j^3}{6}.
\end{equation}
\needspace{7\baselineskip}
Or use \eqref{eq:trap}, reversing the sign. Even at the vertical
tangent the boundary term vanishes, since $f(v)/(2\sqrt v)\to0$
as $v\downarrow0$. Equating the answers gives
$\int_j^{j+1}f(v)v^{-3/2}\,dv=4\delta_j^3/3$.
To evaluate the integral in both \eqref{eq:Hf} and
\eqref{eq:Hcutf} we need only add up cubes.

\begin{proposition}\label{prop:roots}
For integers $m\ge1$ put $B_m=(2/9)\sum_{j=0}^{m-1}\delta_j^3$.
Then
\begin{equation}\label{eq:bothroots}
 H(\sqrt m)=B_m+\frac1{18\sqrt m},\qquad
 H_{\mathrm{cut}}(\sqrt m)=B_m-\frac1{36\sqrt m}.
\end{equation}
\end{proposition}

\begin{proof}
Sum over $0\le j<m$. The common term of \eqref{eq:Hf}
and \eqref{eq:Hcutf} is $B_m$. For the other terms use
$\int_0^m f(v)\,dv=m/6$.
\end{proof}

At $m=1$ the single cube is one and we get back $5/18$ and $7/36$.
Let $m$ tend to infinity. Here is a formula tucked away in Ramanujan's
1915 paper on the first $n$ square roots~\cite[\S1, (3)]{RamRoots},
\begin{equation}\label{eq:ram}
 \sum_{j=0}^\infty \big(\sqrt{j+1}-\sqrt j\big)^3
       =\frac92K=\frac{3}{2\pi}\zeta(3/2).
\end{equation}
Had we started with Ramanujan's formula, we might have wondered
where on earth the cubes came from. Having drawn the chords,
we could hardly have avoided them.

We shall need the finite sum too. Add \eqref{eq:cubes}, remembering
that the last trapezoid takes only half the last ordinate.
By \eqref{eq:bothroots} and Theorem~\ref{th:arc},
\begin{equation}\label{eq:sqrt}
 \sum_{j=1}^m\sqrt j-\frac23m^{3/2}-\frac{\sqrt m}{2}
     =-\frac34 B_m=-\frac34 K+O(m^{-1/2}).
\end{equation}
Compare Ramanujan's other treatment that year \cite[\S2, (8), (14)]{RamSum}.
The picture settles the sign. Every chord lies below the graph of $\sqrt v$.

\subsection{Four corners and a sum of fractional parts}

Let us turn the graph paper back and see what we paid to
get rid of the square roots.

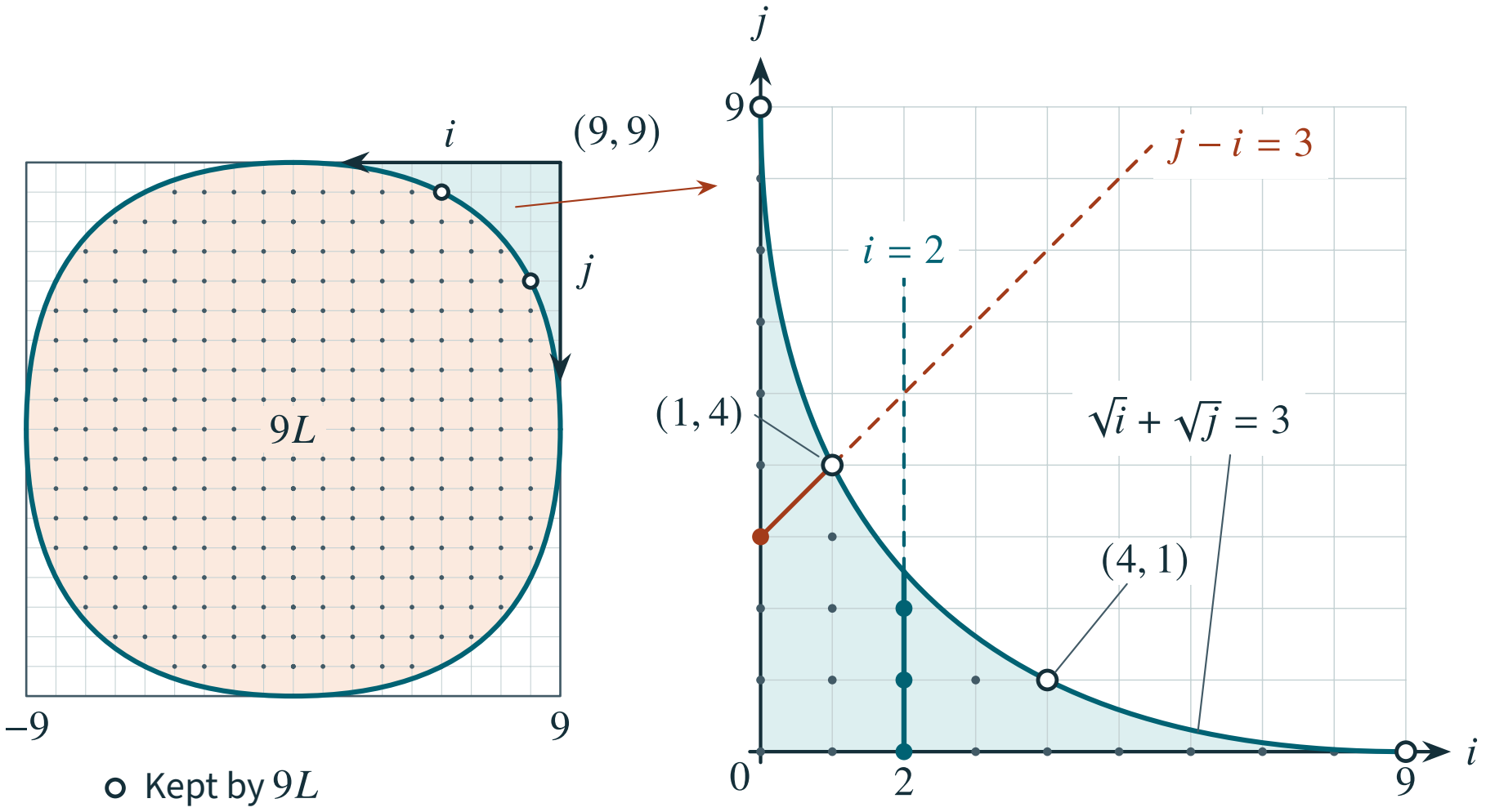
\begin{figure}[htbp]
\centering
\begin{tikzpicture}[font=\sffamily\small,>=Stealth,ink,thick,
                    line cap=round,line join=round]
\begin{scope}[x=2.4mm,y=2.4mm]
  \fill[lake] (9,0)--(9,9)--(0,9)..controls (6,9) and (9,6)..cycle;
  \path[fill=soil!65] (9,0)..controls (9,6) and (6,9)..(0,9)
   ..controls (-6,9) and (-9,6)..(-9,0)
   ..controls (-9,-6) and (-6,-9)..(0,-9)
   ..controls (6,-9) and (9,-6)..cycle;
  \draw[faint,step=2.4mm,line width=.2pt] (-9,-9) grid (9,9);
  \draw[slate,line width=.5pt] (-9,-9) rectangle (9,9);
  \foreach \a/\b in {0/9,1/8,2/8,3/8,4/8,5/8,6/7,7/6,8/5,9/0}{
    \foreach \h in {-\b,...,\b}{
      \fill[slate] (\a,\h) circle (.54pt) (-\a,\h) circle (.54pt);
    }
  }
  \draw[shore] (0,9)..controls (-6,9) and (-9,6)..(-9,0)
   ..controls (-9,-6) and (-6,-9)..(0,-9)
   ..controls (6,-9) and (9,-6)..(9,0);
  \draw[shore] (9,0)..controls (9,6) and (6,9)..(0,9);
  \draw[openpt] (8,5) circle (1.55pt) (5,8) circle (1.55pt);
  \node[fill=soil!65,inner sep=2pt] at (0,0) {$9L$};
  \node[above right,inner sep=2pt] at (9,9) {$(9,9)$};
  \draw[ink,->] (9,9)--(1.6,9) node[midway,above] {$i$};
  \draw[ink,->] (9,9)--(9,1.6) node[midway,right] {$j$};
  \node[below] at (-9,-9) {$-9$};
  \node[below] at (9,-9) {$9$};
  \coordinate (corner) at (7.5,7.5);
  \draw[openpt] (-6,-12.1) circle (1.95pt) node[right=3pt] {Kept by $9L$};
\end{scope}
\begin{scope}[shift={(3.78cm,-2.61cm)},x=5.8mm,y=5.8mm]
  \fill[lake] (0,0)--(9,0)..controls (3,0) and (0,3)..(0,9)--cycle;
  \draw[faint,step=5.8mm,line width=.27pt] (0,0) grid (9,9);
  \draw[->] (-.15,0)--(9.63,0) node[right] {$i$};
  \draw[->] (0,-.15)--(0,9.7) node[above] {$j$};
  \draw[clay,thin,->] (corner)--(-.6,7.9);
  \foreach \a/\b in {0/8,1/3,2/2,3/1,4/0,5/0,6/0,7/0,8/0}{
    \foreach \h in {0,...,\b} \fill[slate] (\a,\h) circle (1pt);
  }
  \draw[sea,very thick] (2,0)--(2,2.51472);
  \draw[sea,dashed] (2,2.51472)--(2,6.6) node[above,fill=white] {$i=2$};
  \foreach \h in {0,1,2} \fill[sea] (2,\h) circle (1.95pt);
  \draw[ochre] (0,3)--(1,4);
  \draw[clay,dashed] (1,4)--(5.45,8.45) node[right,fill=white] {$j-i=3$};
  \fill[clay] (0,3) circle (1.95pt);
  \draw[shore] (9,0)..controls (3,0) and (0,3)..(0,9);
  \draw[openpt] (1,4) circle (2.15pt) (4,1) circle (2.15pt)
                (9,0) circle (2.15pt) (0,9) circle (2.15pt);
  \node[left] at (0,4.7) {$(1,4)$};
  \draw[slate,thin] (-.08,4.7)--(.81,4.12);
  \node[fill=white,inner sep=1pt] at (5.36,2.65) {$(4,1)$};
  \draw[slate,thin] (4.11,1.11)--(5.11,2.34);
  \node[below left,inner sep=2pt] at (0,0) {$0$};
  \node[below] at (2,0) {$2$};
  \node[below] at (9,0) {$9$};
  \node[left] at (0,9) {$9$};
  \node[fill=white] at (5.97,4.65) {$\sqrt i+\sqrt j=3$};
  \draw[slate,thin] (6.55,4.14)--(6.10,{(3-sqrt(6.1))^2});
\end{scope}
\end{tikzpicture}%
\caption[Which side gets the point on the curve?]{\textbf{Which side gets the point on the curve?}
The upper right lake, turned halfway round and enlarged, is
shown on the right. Column $i=2$ loses three points, with
$j=0,1,2$. On the diagonal $j-i=3$ only $(0,3)$ is lost.
The next point, $(1,4)$, lies on the shore. The rings mark
points kept by $9L$.}
\label{fig:corner}
\end{figure}

Cut our lake out of the upper right corner of $[-n,n]^2$,
measuring $i=n-X$, $j=n-Y$ inwards. Repeat at the other three
corners (Figure~\ref{fig:corner}). What remains is $nL$, where
$L$ is the rounded square at $n=1$, boundary included.
In the same paper on the polygonal lines of Section~\ref{sec:start},
B\'ar\'any found $L$ itself as the limit shape of convex lattice
polygons in the square \cite[Theorem~1]{Barany}.

The four lakes are disjoint, each of area $n^2/6$, so
\begin{equation}\label{eq:exact}
 E(n):=\#(nL\cap\Z^2)-\frac{10}{3}n^2
       =(2n+1)^2-4C(n)-\frac{10}{3}n^2 .
\end{equation}
At $n=24$ the figure has area $1920$ and contains $1897$ lattice
points. We are short by $23$ points. Do we generally fall short?
In the very next drawing we have $2085$ points, nearly two too many.

Column $i$, $0\le i<n$, contains
$\lceil n+i-2\sqrt{ni}\rceil=n+i-\lfloor 2\sqrt{ni}\rfloor$
points. We gain $\{2\sqrt{ni}\}$ over its height.
At $i=2$ in Figure~\ref{fig:corner} we gain $3-2.5147\ldots$.
In the preceding column the height is exactly four and we gain nothing.

Allow half a unit for each interior column, even when its height
is integral. Our errors in one drawing and in the first $N$ are
\begin{equation}\label{eq:S}
 S_n=\sum_{1\le i<n}\big(\{2\sqrt{ni}\}-\half\big),\qquad
 S(N)=\sum_{n\le N}S_n .
\end{equation}

Adding the columns, including the $n$ points in column zero, gives
\[
 C(n)=\frac32 n^2-\half-2\sqrt n\sum_{i=1}^{n-1}\sqrt i+S_n.
\]
With $D_n=C(n)-n^2/6-n$ we recognize Ramanujan's sum \eqref{eq:sqrt},
\begin{equation}\label{eq:column}
 \begin{aligned}
 S_n-D_n&=\half+2\sqrt n
 \bigg(\sum_{i=1}^{n-1}\sqrt i+\frac{\sqrt n}{2}
                         -\frac23 n^{3/2}\bigg)\\
 &=\half-\frac{\sqrt n}{3}\sum_{j=0}^{n-1}\delta_j^3 .
 \end{aligned}
\end{equation}
The cubes cost us $\tfrac32 K\sqrt n+O(1)$ in drawing $n$.
Since $\sum_{n\le N}\sqrt n=\tfrac23 N^{3/2}+O(\sqrt N)$,
\begin{equation}\label{eq:cost}
 S(N)=\sum_{n\le N}D_n-K N^{3/2}+O(N).
\end{equation}

How much of that $K$ did the very first chord cost us?
Its cube is one. Its share is $\tfrac13\cdot\tfrac23=2/9$,
just over four fifths of $K=0.27718\ldots$.

Continue the upper picture in Figure~\ref{fig:weights} to all
denominators. We have $\varphi(p)$ bars of denominator $p>1$,
where $\varphi$ is Euler's totient. Restore the omitted bars
at $0$ and $1$ with half weight each. Together they give $\varphi(1)=1$.

Reduce $1/6,\ldots,6/6$. We get $1/6,1/3,1/2,2/3,5/6,1$.
Every reduced fraction in $(0,1]$ whose denominator divides six
turns up once. In general $\sum_{p\mid m}\varphi(p)=m$. Divide by
$m^3$ and sum. Each $p$ occurs at $p,2p,3p,\ldots$, giving
\begin{equation}\label{eq:R}
  \zeta(3)\sum_{p\ge1}\frac{\varphi(p)}{p^3}
       =\sum_{m\ge1}\frac{m}{m^3}=\zeta(2).
\end{equation}
The leading terms below are those of \cite{KLS}, with $R=\zeta(2)/\zeta(3)$.

\begin{theorem}[Two means]\label{th:global}
As $N$ tends to infinity,
\begin{align}
  \sum_{n\le N}E(n)&=-8K R\,N^{3/2}+O(N\log^2(2N)),\label{eq:E}\\
  S(N)&=K(2R-1)N^{3/2}+O(N\log^2(2N)).\label{eq:globalS}
\end{align}
\end{theorem}

\begin{proof}
From \eqref{eq:exact} and \eqref{eq:C} we have
\begin{equation}\label{eq:EA}
 E(n)=1-4D_n=\frac23+2\kappa(n)-4A_n([0,1]).
\end{equation}
By Corollary~\ref{cor:fixed} with $B=1$ and \eqref{eq:R},
$A(N,[0,1])=2K R N^{3/2}+O(N\log^2(2N))$.
Now \eqref{eq:ksum} gives \eqref{eq:E}. Put
$D_n=(1-E(n))/4$ in \eqref{eq:cost} to get \eqref{eq:globalS}.
\end{proof}

So we do fall short, by about $3.0344\sqrt N$ points per drawing
on average. The columns converge exasperatingly slowly. Even at
$N=16384$ we get $0.456206$ instead of $0.48142723\ldots$.
Appendix~\ref{sec:last} explains why.

\clearpage
\begingroup
\setlength{\abovedisplayskip}{5pt plus 1pt minus 1pt}
\setlength{\belowdisplayskip}{5pt plus 1pt minus 1pt}
\setlength{\belowdisplayshortskip}{4pt plus 1pt minus 1pt}
\subsection{One constant, four faces}\label{sec:four-faces}

We have been rather economical in writing $C_{\mathrm{par}}=K(2R-1)$
for the column coefficient in \eqref{eq:globalS}. Let us spend a
little more ink on it. For the moment read $\zeta(-1/2)$ in the
last line as the limit on the left of \eqref{eq:sqrt}.
\begin{equation}\label{eq:four-faces}
\begin{aligned}
 C_{\mathrm{par}}
 &=\frac{\zeta(\tfrac32)}{3\pi}
   \left(2\frac{\zeta(2)}{\zeta(3)}-1\right)
 &&\text{special values of $\zeta$},\\[3pt]
 &=\frac{\zeta(\tfrac32)}{3\pi}
   \sum_{\substack{A,B\ge1\\\gcd(A,B)=1}}\frac1{\max(A,B)^3}
 &&\text{primitive Poisson rays},\\[3pt]
 &=\frac1{3\pi}\sum_{m\ge1}\frac{2\kappa(m)-1}{m^{3/2}}
 &&\text{the square hidden in $m$},\\[3pt]
 &=-\frac43\zeta\!\left(-\frac12\right)
   \left(2\frac{\zeta(2)}{\zeta(3)}-1\right)
 &&\text{Ramanujan's square roots}.
\end{aligned}
\end{equation}

The middle lines count the positive integral points on $PQ=W^2$.
Give a point of height $m=\max(P,Q)$ weight $1/(3\pi m^{3/2})$.
By \eqref{eq:ray} and reflection in $P=Q$ it is uniquely
$\ell(A^2,B^2,AB)$ with $A,B$ coprime. Its height is
$\ell\max(A,B)^2$, so summing along each ray gives the factor
$\zeta(3/2)$. There are $2\varphi(p)$ primitive pairs with
$\max(A,B)=p>1$, but only one for $p=1$. Now use \eqref{eq:R}.

Now keep the height fixed. At $P=9$ and $Q\le9$ we find
\[
                (9,1,3),\qquad (9,4,6),\qquad (9,9,9).
\]
The middle point introduced us to Veronese. The last one stays
put when we reflect, so we gain only two points.
For $P=m$ and $Q\le m$ we can take any $1\le W\le m$ with
$m\mid W^2$. There are $\kappa(m)$ choices by \eqref{eq:roots},
or $2\kappa(m)-1$ points after reflection. What is the combined
weight of the points $(m,m,m)$ we took care not to count twice?
Precisely the $K$ we lost in passing from diagonals to columns.

The last line follows from \eqref{eq:sqrt}. Why call the limit $\zeta(-1/2)$? Put
\[
 Z_m(s)=\sum_{j=1}^m j^{-s}-\frac{m^{1-s}}{1-s}-\frac12 m^{-s}.
\]
The difference $Z_{m+1}(s)-Z_m(s)$ is the trapezoidal error for
$v^{-s}$ on $[m,m+1]$. Since $(v^{-s})''=s(s+1)v^{-s-2}$,
\eqref{eq:trap} bounds it by $C m^{-1-\delta}$ on each compact
subset of $\operatorname{Re}s>-1$, $s\ne1$, for some $\delta>0$. Hence $Z_m$
converges locally uniformly to an analytic function, equal to
$\zeta(s)$ for $\operatorname{Re}s>1$. At $s=-1/2$ we recover \eqref{eq:sqrt}.
In drawing our chords we have proved a case of Riemann's
functional equation,
\[
          \zeta(-1/2)=-\frac34 K=-\frac{\zeta(3/2)}{4\pi}.
\]
\endgroup

\section{Can the answers be added?}\label{sec:dissection}

\subsection{Half a parabola}\label{sec:half}

Put the pencil marks at $0$ and $1/2$ and leave them there.
Fold the drawing along $i=j$. The diagonals match in pairs,
with half the diagonal on the fold for each side. The triangles
match too, with one exception. The very first tangent cut off
a triangle which folds onto itself. Its point of contact belongs
to neither open half. Thus for $I=[0,1/2]$, by \eqref{eq:reconstruct},
\[
 2A(N,I)=A(N,[0,1]),\qquad
 2P^\circ(N,I)=\sum_{n\le N}\big(D_n-T_{1,1}(n)\big).
\]
It is worth doing that one cut in our heads. In drawings
$2j-1$ and $2j$ the triangle contains the same $j(j+1)/2$
points. Subtract the area and the linear term as in
\eqref{eq:cell} and we get
\[
 T_{1,1}(2j-1)=\frac{j+1}{4},\qquad T_{1,1}(2j)=-\frac j4 .
\]
Between them the two drawings cost us just a quarter.
Now subtract the two counts on our half of the parabola.
By \eqref{eq:C}, for every $N$,
\[
 A(N,I)-P^\circ(N,I)
 =\frac14\sum_{n\le N}\kappa(n)-\frac N{24}
       +\frac12\sum_{n\le N}T_{1,1}(n).
\]
For even $N$ the sum of the $T_{1,1}(n)$ is $N/8$,
so the last two terms come to $N/48$.

Theorem~\ref{th:between} gives the same exact hits and a chord
term $NG(N/4)$, since $p=1$, $Q=2$. In Figure~\ref{fig:chords}
we have whole arches, with half an arch to spare if $N\equiv2\pmod4$.
Either way the mean height is $1/6$. For \emph{every even} $N$
the remainder in \eqref{eq:between} is exactly
\[
              \frac N{48}-\frac N6=-\frac{7N}{48}.
\]
The fold divides the exact hits equally, even when one lies on
the crease. Counting them where they occur changes nothing.

At $Q=2$, $N=4$ we can check this against Section~\ref{sec:quarter}.
The left side of \eqref{eq:quarter} is $19/12-1/4-2/3-5/4=-7/12$.
Now move the mark to $1/Q$ and carry on to drawing $Q^2$.
By \eqref{eq:quarter} the sign eventually changes.

Even with a last unpaired drawing, \eqref{eq:ksum} bounds the
difference by $O(N\log(2N))$. Both sums have leading term
$KR N^{3/2}$ by the proof of Theorem~\ref{th:global}.

Put a finger on $0$ and follow just the path towards it.
Its leading term is $K N^{3/2}$ by \eqref{eq:channel}. What became
of the factor $R$? The branches we left behind account for the
whole difference,
\begin{equation}\label{eq:half}
 \mathcal B(N):=P^\circ(N,I)-P_{\ge2}(N)
  =K(R-1)N^{3/2}+O(N\log^2(2N)).
\end{equation}
This is positive for large $N$, since $R=\zeta(2)/\zeta(3)>1$.

At $N=4$ the branches were empty and $\mathcal B(4)<0$. Still no
points at $N=5$. The first one comes along in drawing $6$.
It is $(2,1)$, with
\[
 F(t)=1+t-6t(1-t)=(3t-1)(2t-1).
\]
There it sits at the intersection of the tangents at $1/3$
and $1/2$, waiting for the tangent at $2/5$ to cut it off.

Equation~\eqref{eq:coins} gives $10X+15Y+6Z=n$ for these parents.
No other discarded cell contains a point before drawing $10$.
In the \hyperref[eq:costs]{two subtractions} we have
$J=\sum_{q\ge2}[q(q+1)]^{-3}\le1/160$ and
$\sum_{q\ge2}W(q,q+1)=1/12+J/3$.
Putting in our one point gives
\[
 \mathcal B(6)=\frac18-\frac{56}3J>0,\qquad
 \mathcal B(7)=-\frac16-28J<0.
\]
It paid for the lot, with a little to spare. One drawing
later we are in debt again.

All we did was leave the marks alone and go on drawing.
But then $x=\sqrt N/2$ grew without bound.

\subsection{A dissection of Hardy and Ramanujan}

Choose one dissection and use it in all $N$ drawings.
What if we make it finer as $N$ grows? We can add the diagonal
sums. Can we add their limits?

Hardy and Ramanujan divided a circle into arcs about Farey
fractions, placing the divisions at the mediants and taking
the Farey order about the square root of the integer being
partitioned \cite[Lemma~4.22 and (5.13)]{HR}. Where they credit
Hurwitz with the induction behind the neighbor rule they print
the list of order seven. We can use it as it stands.

For $N\ge2$ let $M=\lceil\sqrt N\rceil-1$. Split each Farey gap
of order $M$ at its mediant. Give each piece to the old endpoint
it touches, which we call its \emph{center}. At $N=64$ we have
$M=7$. In their list $3/5$ and $2/3$ are neighbors. The mediant
$5/8$ divides the gap into lengths $1/40$ and $1/24$
(Figure~\ref{fig:farewell}). What happens at $5/8$ itself? In
drawing $8$ the diagonal $k=10$ lands there. The star gives
each piece half of $b(100/32)=3/8$.

With center $a/p$ and old neighbor $b/q$ our piece is
$I_Q$ of Section~\ref{sec:farey}, where $Q=Q(I)=p+q$.
Here $Q=8$ on both sides, with $p=5$ on the left and $p=3$
on the right. Since $q\le M<p+q$, we have
$\sqrt N\le Q<\sqrt N+p$ and $|I|=1/(pQ)$.
Follow one side of one fixed fraction as $N$ grows. Then
$x=\sqrt N/Q$ never exceeds one and tends to one. In units
of $N^{3/2}/p^3$, \eqref{eq:short} and \eqref{eq:firsttail}
give the limits $5/18$ and $7/36$.

\subsection{The diagonals}

There are $2\varphi(p)$ sides for each $p\le M$, one at
each end when $p=1$. The limits in units of $N^{3/2}$ add up
to $(5/18)\cdot2R$ by \eqref{eq:R}. Where did we pick up the excess?

\begin{corollary}\label{cor:escape}
Let $T_{>P}(N)$ be the sum of $A(N,I)$ over the pieces $I$ whose
centers have denominator greater than $P$. Then
\begin{equation}\label{eq:escape}
 \lim_{P\to\infty}\lim_{N\to\infty}\frac{T_{>P}(N)}{N^{3/2}}
   = 2R\left(K-\frac5{18}\right)=-0.00163156\ldots .
\end{equation}
\end{corollary}

\begin{proof}
Take $M\ge P$. By the half weights all the pieces add up to
$A(N,[0,1])$. Subtract the finitely many sides with $p\le P$
and use Proposition~\ref{prop:short} to get
\[
 \lim_{N\to\infty}\frac{T_{>P}(N)}{N^{3/2}}
   =2RK-\frac5{18}\sum_{p\le P}\frac{2\varphi(p)}{p^3}.
\]
Letting $P$ tend to infinity gives \eqref{eq:escape} by
\eqref{eq:R}.

We need no decimals to settle the sign. Recall Ramanujan's
cubes. For $j\ge1$, $\delta_j=\sqrt{j+1}-\sqrt j$ is the mean
of $1/(2\sqrt v)$ on $[j,j+1]$. By strict convexity the cube
of this mean is less than the mean of the cube. Hence
\[
 \sum_{j=1}^\infty\delta_j^3
  <\int_1^\infty\frac{dv}{8v^{3/2}}=\frac14.
\]
Put back $\delta_0^3=1$ and use \eqref{eq:ram} to get
$K<(2/9)(1+1/4)=5/18$.
\end{proof}

Follow any one side. Its limit is positive. Yet for all large
$P$ the sides beyond it have a \emph{negative} limit between them.
Reverse the limits and we get zero. For fixed $N$ the list runs out at $M$.

\subsection{The selected paths}

For the cuts we can afford to add even the errors.

\begin{corollary}\label{cor:paths}
Following the path towards the center of each piece, we have
\[
 \mathcal P(N):=\sum_I P_{\ge Q(I)}(N)=2R\cdot\frac7{36}N^{3/2}+O(N\log(2N)).
\]
\end{corollary}

\begin{proof}
Since $0\le1-x\le p/\sqrt N$ and the cubic in \eqref{eq:firsttail}
has bounded slope on $[0,1]$, we have
$P_{\ge Q}(N)=7N^{3/2}/(36p^3)+O(N/p^2)$
with an absolute constant. Our errors total
$O(N\sum_{p\le M}1/p)$ since $2\varphi(p)\le2p$.
Extending the main sum to infinity costs $O(N^{3/2}/M)=O(N)$
and gives $2R$ by \eqref{eq:R}.
\end{proof}

As $Q\ge\sqrt N$, the abandoned branches are empty and cost
$O(\sqrt N/p)$ per side by Proposition~\ref{prop:branches}, hence $O(N)$ in all.

Which cuts did we make \emph{before} we started down the paths?
One at each interior Farey fraction of order $M$ and one at each
mediant. Subtract the paths and the abandoned branches from the
total in \eqref{eq:reconstruct} and \eqref{eq:EA}. The early cuts alone give
$2R(K-7/36)N^{3/2}+O(N\log^2(2N))$.

For the diagonals we had all the pieces, but their limits
would not add. For the paths the limits add beautifully.
We were missing part of the sum.

\subsection{Where is the center of gravity of the shore?}\label{sec:centroid}

The points that fall exactly on the shore have given us some
trouble. Let us now forget all the others.

Keep a copy of the first drawing on the table. Whenever a lattice
point $(i,j)$ falls on the shore in drawing $n$, put a bead at
$(i/n,j/n)$ on our copy. If there is a bead there already,
leave it alone. Give each end bead half the usual weight.

When do we get $5/8$? Drawing $8$ gave us a diagonal there,
but its height was $100/32$. We must wait until drawing $64$
for the point $(9,25)$.

At a hit, $t=(n+j-i)/(2n)$ is rational. Write $t=a/p$ in
lowest terms. By \eqref{eq:arc} we have a hit just when $p^2\mid n$,
first at $((p-a)^2,a^2)$. We have kept the first point on each
ray of \eqref{eq:ray}. The bead at $2/3$, for instance, comes
from the triple $(9,4,6)$ of Section~\ref{sec:frequency}.

After $N$ drawings we have the Farey fractions of order
$P=\lfloor\sqrt N\rfloor$. At $N=64$ we want order $8$ here.
The dissection used order $7$.

By symmetry the beads balance at a point $(c_N,c_N)$.
We are weighing the beads. A wire of uniform thickness bent
along the shore would pose a different problem.

\begin{figure}[!ht]
\centering
\resizebox{.98\linewidth}{!}{
\begin{tikzpicture}[font=\sffamily\small,>=Stealth,ink,
                    line cap=round,line join=round]
\def\H{3.456}
\coordinate (O) at (0,\H);
\coordinate (A) at (-\H,0);
\coordinate (B) at (\H,0);
\coordinate (C) at (0,1.152);
\coordinate (Gfour) at (0,.864);
\coordinate (Gnine) at (0,1.20);
\def\beadarc{(A) .. controls (-1.152,2.304) and (1.152,2.304) .. (B)}
\fill[lake] \beadarc -- (O) -- cycle;
\draw[slate,line width=.75pt] (A)--(O)--(B)--cycle;
\draw[shore] \beadarc;
\draw[slate,densely dashed,thin] (O)--(0,0);
\node[above,inner sep=2pt] at (O) {$(0,0)$};
\node[below=2pt] at (A) {$(1,0)$};
\node[below=2pt] at (B) {$(0,1)$};
\node[below,slate] at (0,0) {Chord};
\foreach \z in {A,B}{
  \draw[fill=white,draw=sea,line width=.9pt] (\z) circle(3.55pt);
  \fill[sea] (\z) ++(0,3.55pt) arc(90:270:3.55pt)--cycle;
}
\fill[sea] (0,1.728) circle(3.35pt);
\node[above=4pt,fill=lake,inner sep=1.5pt,text=sea] at (0,1.728) {$1/2$};
\foreach \x/\a in {-1/1,1/2}{
 \draw[clay,thin] ({1.152*\x},1.536)--({1.91*\x},2.293);
 \node[above=0pt,clay] at ({1.91*\x},2.293) {$\a/3$};
 \fill[clay] ({1.152*\x},1.536) ++(0,4.2pt)
    -- ++(4.2pt,-4.2pt) -- ++(-4.2pt,-4.2pt) -- ++(-4.2pt,4.2pt) -- cycle;
}
\draw[slate,thin,fill=white] (-.22,.69) rectangle (.22,1.365);
\draw[slate,densely dotted,line width=.62pt,-{Stealth[length=2mm]}]
  (.22,1.03)--(4.52,1.03);
\draw[slate,thin] (0,.69)--(0,1.365);
\draw[sea,fill=white,line width=.85pt] (Gfour) circle(1.7pt);
\draw[ink,line width=.9pt] (C) ++(-2.2pt,0)--++(4.4pt,0)
 (C) ++(0,-2.2pt)--++(0,4.4pt);
\draw[clay,line width=1pt] (Gnine) circle(3.55pt);
\begin{scope}[xshift=5.20cm,yshift=.38cm]
  \draw[slate,line width=.6pt] (0,-.36)--(0,3.72);
  \foreach \k in {0,...,7}{
    \draw[slate,line width=.55pt] (-.10,{.48*\k})--(.10,{.48*\k});
  }
  \draw[->,clay,line width=.88pt] (-.32,0)--(-.32,3.36);
  \draw[sea,line width=1.1pt,fill=white] (0,0) circle(3.5pt);
  \fill[white] (0,2.88) circle(5.3pt);
  \draw[ink,line width=1.45pt] (-.15,2.88)--(.15,2.88)
    (0,2.73)--(0,3.03);
  \draw[clay,line width=1.25pt,fill=white] (0,3.36) circle(3.5pt);
  \node[anchor=west,clay] at (.24,3.36) {Drawing $9$};
  \node[anchor=west,clay] at (2.02,3.36) {$c_9=47/144$};
  \node[anchor=west] at (.24,2.88) {Centroid};
  \node[anchor=west] at (2.02,2.88) {$1/3$};
  \node[anchor=west,sea] at (.24,0) {Drawing $4$};
  \node[anchor=west,sea] at (2.02,0) {$c_4=3/8$};
  \node[anchor=west,align=left,slate] at (.24,1.45)
    {Along the median\\[-1pt]enlarged $10$ times};
\end{scope}
\end{tikzpicture}%
}
\caption[Where do the beads balance?]{\textbf{Where do the beads balance?}
Turn the paper until the chord is horizontal. The two half beads
at the ends weigh one between them. The bead at $1/2$ stays put,
though drawing $9$ misses it. The rings mark the balance before
and after the two diamonds arrive. On the right each step
towards the vertex subtracts $1/144$ from each coordinate.}
\label{fig:beads}
\end{figure}

In drawing $4$ we get $c_4=3/8$. Four drawings go by without
our having to do a thing. Then $1/3$ and $2/3$ arrive together.
Have we passed the centroid $(1/3,1/3)$ of the triangle, the cross
in Figure~\ref{fig:beads}? Just barely.
\[
 c_9=\frac14\left(\frac12+\frac14+\frac19+\frac49\right)
     =\frac{47}{144}=\frac13-\frac1{144}.
\]
What harm would it do to put down a second bead when a point
returns? Quite a lot, as it happens. The balance point would
never cross the centroid.

To see why, take half the height of the chord above the parabola
in Figure~\ref{fig:chords}. We can read it off our lake as well,
\[
 h(t)=\frac{t(1-t)}2=\frac{n-i-j}{4n},\qquad
 \int_0^1 h(t)\,dt=\frac1{12}.
\]
There is our twelfth again. On the grid $0,1/q,\ldots,1$,
of total weight $q$, summing the first powers and squares gives
\[
 \sum_{a=0}^q{}^*\left(h(a/q)-\frac1{12}\right)
   =\frac{q^2-1}{12q}-\frac q{12}=-\frac1{12q}.
\]
For any symmetric collection of beads with center $(c,c)$ the
mean of $h$ is $(1-2c)/4$. Thus $c-1/3$ is minus twice the
mean of $h-1/12$. Drawing $n$ gives exactly the grid with
$q=\kappa(n)$ by \eqref{eq:roots}. Counting every visit therefore gives
\[
 \widetilde c_N-\frac13
   =\frac{\sum_{n\le N}1/\kappa(n)}{6\sum_{n\le N}\kappa(n)}>0 .
\]

Let us go back to one bead at each address. In the limit
the beads balance at the centroid. How fast do they get there?

\begin{proposition}\label{prop:centroid}
The Riemann hypothesis, that every zero of $\zeta(s)$ in
$0<\operatorname{Re}s<1$ has real part $1/2$, is equivalent to the estimate
\begin{equation}\label{eq:centroid}
 c_N=\frac13+O_\varepsilon(N^{-3/4+\varepsilon})
 \qquad\text{for every }\varepsilon>0.
\end{equation}
\end{proposition}

\begin{proof}
Let $e_p$ be the sum of $h(t)-1/12$ over the new beads in
drawing $p^2$, with half weights at $0$ and $1$. Write
$\mathcal E(x)=\sum_{p\le x}e_p$. Our two halves count once
between them, so the mass is $\Phi(P)=\sum_{p\le P}\varphi(p)$ and
\[
                 c_N-\frac13=-\frac{2\mathcal E(P)}{\Phi(P)} .
\]

How big is $\Phi(P)$? Of the $P^2$ pairs $1\le a,b\le P$,
precisely $2\Phi(P)-1$ are relatively prime, by reflection
across the diagonal. The others number at most
$\sum_{d\ge2}\lfloor P/d\rfloor^2\le P^2(\zeta(2)-1)$.
Since $\zeta(2)<2$, $\Phi(P)$ is of order $P^2$.

The grid of order $q$ consists of the beads with reduced
denominator dividing $q$. Our grid calculation says exactly that
$\sum_{p\mid q}e_p=-1/(12q)$, even for $q=1$.

The M\"obius function $\mu(d)$ is zero if a prime square divides
$d$ and $(-1)^r$ for a product of $r$ distinct primes. Thus
$\mu(1)=1$ and $\sum_{d\mid m}\mu(d)=0$ for $m>1$ by expanding
$(1-1)^r$, one factor per distinct prime of $m$.
Multiply the formula for the grid of order $q/d$ by $\mu(d)$
and sum over $d\mid q$. Only $e_q$ survives, so
$-12e_q=\sum_{dm=q}\mu(d)/m$. Put $\mathcal M(x)=\sum_{d\le x}\mu(d)$.
Sum over $q\le x$ for the first identity.
\[
 -12\mathcal E(x)=\sum_{m\le x}\frac{\mathcal M(x/m)}m,
 \qquad
 \mathcal M(x)=-12\sum_{m\le x}\frac{\mu(m)}m\mathcal E(x/m).
\]
Substitute the first identity into the right side of the second.
The coefficient of $\mathcal M(x/r)$ is
$r^{-1}\sum_{d\mid r}\mu(d)$, zero unless $r=1$.

The elementary bound $|\mathcal M(x)|\le x$ gives
$\mathcal E(x)=O(x)$ and proves convergence to the centroid.
By \mbox{Littlewood's} criterion
\cite[p.~93]{Mik} the Riemann hypothesis is equivalent to
$\mathcal M(x)=O_\varepsilon(x^{1/2+\varepsilon})$ for every
$\varepsilon>0$. Either sum carries this bound to the other
function since $\sum m^{-3/2}$ converges. Thus under the
hypothesis $c_N-1/3=O_\varepsilon(P^{-3/2+\varepsilon})$,
giving \eqref{eq:centroid} since $P\sim\sqrt N$. Conversely take
$N=P^2$ in \eqref{eq:centroid} with $\varepsilon/2$ in place of
$\varepsilon$. Multiplication by $\Phi(P)$ gives
$\mathcal E(P)=O_\varepsilon(P^{1/2+\varepsilon})$.
Since $\mathcal E(x)=\mathcal E(\lfloor x\rfloor)$, the second
identity now gives Littlewood's bound for $\mathcal M(x)$ and
hence the Riemann hypothesis.
\end{proof}

On 21 November 1924 Landau presented a paper of J\'er\^ome Franel
\cite{Franel} at G\"ottingen. Franel arranged the Farey fractions
in order and measured how far each lay from the place it would
have occupied had they been equally spaced. He added the squares
of these distances.

We have been squaring the fractions themselves, since the second
coordinate is $t^2$. One might suppose we had gone about the
matter rather differently. Yet among the sums in Franel's proof
is precisely
\[
 C_{\mathrm{Fr}}(P)=\sum_{m\le P}\frac{\mathcal M(P/m)}m
        =-12\mathcal E(P)=6\Phi(P)\left(c_N-\frac13\right).
\]
We have been watching it move up and down the median of our triangle.

The criterion is classical. Mikol\'as \cite[p.~112, Theorem~5(1)]{Mik}
showed that any polynomial of degree two will do, once we subtract
its mean. For the power sums of Kop\v riva, Mikol\'as and Zulauf
see \cite[p.~358, Corollary~2 and (4)]{KY}. Counting $1$ in full
and omitting $0$ adds $1/2$ to our sum of $t^2$, exactly the
extra half in their formula. For $h$ the two conventions agree.

\needspace{25\baselineskip}
\begin{figure}[!ht]
\centering
\resizebox{.98\linewidth}{!}{\begin{tikzpicture}[font=\sffamily\small,>=Stealth,ink,thick,
                    line join=round,line cap=round]
\begin{scope}[x=2.3cm,y=2.3cm,yshift=-3.52cm]
\begin{scope}
\clip (0,0) rectangle (1,2);
\fill[lake] (0,0) --plot[domain=0:1,samples=60,variable=\a] (\a,{(sqrt(15)-sqrt(1.5+\a))^2-5.5})--(1,0)--cycle;
\draw[shore] plot[domain=0:1,samples=60,variable=\a] (\a,{(sqrt(15)-sqrt(1.5+\a))^2-5.5});
\end{scope}
\draw[slate] (0,0) rectangle (1,2) (0,1)--(1,1);
\draw[clay,line width=1.65pt] (.086667,1.126667)--(.246667,1.206667) (.534375,.314375)--(.684375,.404375);
\draw[openpt] (.5,1.5) circle (1.85pt);
\fill[ink] (.5,.5) circle (1.45pt);
\node[left=2pt] at (.5,.5) {$P$};
\draw[thin,clay] (.25,1.21)--(.50,1.22) node[right,inner sep=1.5pt] {$2/3$};
\node[above right=0pt,clay,inner sep=1.5pt] at (.635,.46) {$5/8$};
\end{scope}
\begin{scope}[xshift=3.75cm,x=8.5cm,y=1cm]
\fill[lake] (.375,-.93) rectangle (1,.77);
\draw[slate,thin] (-.036,0)--(1.046,0);
\draw[sea,very thick] (.375,0)--(1,0);
\foreach \x/\tag in {0/{3/5},.375/{5/8},1/{2/3}}{
 \draw[slate,thin] (\x,.18)--(\x,-.18);
 \node[above=3pt] at (\x,.18) {$\tag$};}
\foreach \x in {.375,1}{\draw[clay,line width=1.3pt] (\x-.006,-.19)--(\x+.006,.19);}
\draw[slate,thin,<->] (0,1.05)--(.375,1.05) node[midway,above] {$1/40$};
\draw[sea,thin,<->] (.375,1.05)--(1,1.05) node[midway,above] {$1/24$};
\fill[sea] (.5,0) circle (2.35pt);
\draw[thin,sea] (.5,0)--(.5,-.29) node[below,inner sep=2pt] {$19/30$};
\draw[clay,thin] ({6/11},0)--(.63,-.54) node[right,inner sep=2pt] {$7/11$ \enspace First new cut};
\fill[clay] ({6/11},0) ++(0,3.2pt)--++(3.2pt,-3.2pt)--++(-3.2pt,-3.2pt)--++(-3.2pt,3.2pt)--cycle;
\node[letter] at (.118,-1.42) {Point};
\node[letter,sea] at (.461,-1.42) {Diagonal};
\node[letter,clay] at (.84,-1.42) {First tangent};
\draw[slate,thin] (-.01,-1.74)--(1.01,-1.74);
\foreach \y/\a/\v in {-2.15/{(0,4)}/{1/2},-2.85/{(1,5)}/{1/2},-3.55/{(2,6)}/{5/8}}{
  \node at (.118,\y) {$\a$};
  \node[sea] at (.461,\y) {$19/30$};
  \node[clay] at (.84,\y) {$\v$};
}
\end{scope}
\end{tikzpicture}%
}
\caption[Where have the three points gone?]{\textbf{Where have the three points gone?}
Read across each row. The dot at $19/30$ gives the address
of all three points on the diagonal in drawing $15$. The
diamond at $7/11$ marks the first new tangent between the
pencil marks. By then the tangent at $1/2$ has taken two
points and the one at $5/8$ has taken the third.}
\label{fig:farewell}
\end{figure}

And the bead at $19/30$? We must wait until drawing $30^2=900$,
when $(121,361)$ lands there. Our trouble with that address
began in drawing $15$.

Let us go back to our two pencil marks at $5/8$ and $2/3$
(Figure~\ref{fig:farewell}). How much of the error did we make between them?

Multiply the interval by $30$. We get $[18\frac34,20]$.
Our three points are on diagonal $19$. Have we forgotten anything?
Yes, half of diagonal $20$, right on the second mark. Thus
\[
 A_{15}([5/8,2/3])
  =b(361/60)+\half b(400/60)
  =\frac{29}{60}-\frac1{12}=\frac25.
\]
The first triangle must wait until drawing $3\cdot8=24$.
Even with all the branches we have only the two subtractions
of Proposition~\ref{prop:reconstruction},
\[
       -\frac{15^2}{6\cdot24^3}-\frac{15}2 W(3,8)
       =-\frac{65}{1536}.
\]
Same sheet of graph paper, same two pencil marks. We cannot
even agree on the sign.

We had better say how we counted before we say where we went wrong.

\clearpage
\appendix
\section{Why the convergence is slow}\label{sec:last}

By $N=16384$ we have rounded $134\,209\,536$ numbers in the
column sum and are still five percent short of $C_{\mathrm{par}}$
in \eqref{eq:four-faces}. Try the correction in the last column.
\begin{center}
\begin{tabular}{@{}rrr@{}}
\toprule
$N$&$S(N)/N^{3/2}$&$C_{\mathrm{par}}-3\log N/(\pi^2\sqrt N)$\\
\midrule
64    &0.287440&0.323409\\
256   &0.358094&0.376081\\
1024  &0.406761&0.415586\\
4096  &0.437797&0.441923\\
16384 &0.456206&0.458383\\
\midrule
Limit &0.481427&0.481427\\
\bottomrule
\end{tabular}
\end{center}

Where does the logarithm come from? We can account for half of
it just by marking the places where there was nothing to round.

\begin{proposition}\label{prop:second}
As $N$ tends to infinity,
\begin{equation}\label{eq:second}
 S(N)=K(2R-1)N^{3/2}-\frac3{\pi^2}N\log N+O(N).
\end{equation}
\end{proposition}

\begin{proof}
By \eqref{eq:C} and \eqref{eq:cost}
\[
 S(N)=A(N,[0,1])-\frac12\sum_{n\le N}\kappa(n)-KN^{3/2}+O(N).
\]
There is a logarithm in each of the first two terms.

\medskip
\noindent\textit{Exact hits.}
Write $n=ds^2$ with $d$ squarefree. An interior column $i$
ends at a lattice point just when $ni$ is a square, or $i=dj^2$
with $1\le j<s$. Each of these $\kappa(n)-1$ columns contributes
$-1/2$ in \eqref{eq:S}. This accounts for the second term to
within $N/2$.

The divisors of $\kappa(n)$ are just the $r$ with $r^2\mid n$.
By the divisor identity used in \eqref{eq:R},
$\kappa(n)=\sum_{r^2\mid n}\varphi(r)$, and on summing we get
\[
 \sum_{n\le N}\kappa(n)
  =\sum_{r\le\sqrt N}\varphi(r)\lfloor N/r^2\rfloor
  =N\sum_{r\le\sqrt N}\frac{\varphi(r)}{r^2}+O(N)
\]
since $\varphi(r)\le r$. Now write $1/m=m/m^2$ and use the same
identity in the numerator. For $X\ge1$,
\[
 \sum_{m\le X}\frac1m
  =\sum_{r\le X}\frac{\varphi(r)}{r^2}
                   \sum_{j\le X/r}\frac1{j^2}
  =\zeta(2)\sum_{r\le X}\frac{\varphi(r)}{r^2}+O(1).
\]
The inner tail costs $O(r/X)$. Even $\zeta(2)$ is at hand.
Integrate \eqref{eq:series} on $[0,1/2]$, using the bounds in
Section~\ref{sec:frequency} to pass to the limit,
\[
  \frac18=\frac1{\pi^2}\sum_{h\ \text{odd}}\frac1{h^2}
         =\frac{3\zeta(2)}{4\pi^2}.
\]
Thus $\zeta(2)=\pi^2/6$. At $X=\sqrt N$ the harmonic sum
is $\half\log N+O(1)$, giving our first logarithm,
\[
 -\frac12\sum_{n\le N}\kappa(n)=-\frac{3}{2\pi^2}N\log N+O(N).
\]

\medskip
\noindent\textit{The signed errors.}
Why the same logarithm in $A(N,[0,1])$, where $b$ vanishes
at every hit? We borrow two results on class numbers.
For a related count in $|y|\le1-x^2$ see \cite[\S2]{CP}.

Take the forms $ux^2+vxy+wy^2$ of discriminant
$v^2-4uw=-d<0$, with $u>0$ and $u,v,w$ integers having no
common factor greater than one. Of the forms $x^2+3y^2$ and
$2(x^2+xy+y^2)$, both of discriminant $-12$, only the first
is \emph{primitive} in this sense. Identify forms related by an
integral linear change of variables of determinant one.
Let $h^*(-d)$ count the classes, with weights $h^*(-3)=1/3$
and $h^*(-4)=1/2$ in the two exceptional cases. The count is
zero unless $d$ is $0$ or $3$ modulo~$4$.

The identity of Eichler and Zagier \cite[\S10, p.~124, Lemma, (6)]{EZ}
reads, for every positive integer $M$,
\[
 \sum_{r\bmod M} b(r^2/M)=\sum_{d\mid M} h^*(-d).
\]
Their sawtooth is the negative of ours. To check the sign and
both weights try $M=4$ and $3$, giving respectively $2b(1/4)=1/2$
and $2b(1/3)=1/3$.

At $M=4n$ the left side counts our diagonals twice, since
$(r+2n)^2\equiv r^2\pmod{4n}$ and the end terms vanish. Thus
\begin{equation}\label{eq:h}
 2A_n([0,1])=\sum_{d\mid4n} h^*(-d)=\sum_{m\mid n}c(m),
 \qquad
 c(m)=h^*(-4m)+\mathbf 1_{4\nmid m}h^*(-m).
\end{equation}
Indeed, every contributing divisor of $4n$ is either $4m$ with
$m\mid n$ or an odd divisor of $n$. We can use $4\nmid m$ in
the second term since $h^*(-m)=0$ for $m\equiv2\pmod4$.

\medskip
\noindent\textit{Averaging the class numbers.}
In Article~302 of the \emph{Disquisitiones Arithmeticae},
Gauss studied the mean for discriminants $-4m$ \cite[p.~199]{CI}.
We need the mean over all $-m$ as well.

Watch the \emph{linear} terms in the estimates of Chamizo and
Iwaniec \cite[Theorems~1.1 and~1.2]{CI}, valid for $X\ge1$,
\begin{align*}
 U(X)&:=\sum_{m\le X}h^*(-4m)
 =\frac{4\pi}{21\zeta(3)}X^{3/2}-\frac{2}{\pi^2}X+O(X^{3/4}),\\
 V(X)&:=\sum_{m\le X}h^*(-m)
 =\frac{\pi}{18\zeta(3)}X^{3/2}-\frac{3}{2\pi^2}X+O(X^{3/4}).
\end{align*}
Their $H(-m)$ counts primitive classes of discriminant $-4m$ with unit
weight. Our exceptions cost $O(1)$, and in their error exponent
$29/44+\varepsilon$ we have chosen $\varepsilon=1/11$.

The multiples of four in $V(X)$ contribute $U(X/4)$. Hence
\[
 \sum_{m\le X} c(m)=U(X)+V(X)-U(X/4)
    =\frac{2\pi}{9\zeta(3)}X^{3/2}-\frac3{\pi^2}X+O(X^{3/4}).
\]
On writing $n=km$ in \eqref{eq:h} we must sum $c(m)$ up to
$X=N/k$ for each $k$. The linear term gives a harmonic sum,
\[
 2A(N,[0,1])=
 \frac{2\pi N^{3/2}}{9\zeta(3)}
       \sum_{k\le N}\frac1{k^{3/2}}
 -\frac{3N}{\pi^2}\sum_{k\le N}\frac1k
 +O\bigg(\sum_{k\le N}(N/k)^{3/4}\bigg).
\]
By integral comparison the error is $O(N)$, as is the cost
$O(N^{3/2}N^{-1/2})$ of extending the first sum to infinity. Thus
\[
 A(N,[0,1])=2K R N^{3/2}-\frac{3}{2\pi^2}N\log N+O(N).
\]
The logarithms agree even in sign. Adding the correction for exact
hits and subtracting $KN^{3/2}$ gives \eqref{eq:second}.
\end{proof}

Can we dispense with both logarithms in Theorem~\ref{th:arc}?
On the whole shore the nonzero arguments of $H$ in
\eqref{eq:uniform} have magnitude at least $\sqrt N$.
Replacing $H$ by its limits costs $O(1)$ in all, since
$\sum_{p\ge1}(p+1)/p^3$ converges. Our $2KR N^{3/2}$ misses
$-3N\log N/(2\pi^2)+O(N)$. One logarithm at least must stay.
Can we do with just the one?

At $N=16384$ the logarithm has reduced the discrepancy in the
table from $0.02522$ to $0.00218$. Two of the exact hits that
gave us half the logarithm are ringed in Figure~\ref{fig:corner}.
At $n=9$ the columns $i=1,4$ end at $(1,4)$ and $(4,1)$.
The first is our old friend $t=2/3$.

\medskip
\noindent\emph{One last fold.}
On $I=[0,1/2]$ the exact formula in Section~\ref{sec:half}
gives
\[
 A(N,I)-P^\circ(N,I)
   =\frac14\sum_{n\le N}\kappa(n)+O(N)
   =\frac{3}{4\pi^2}N\log N+O(N).
\]
The difference is positive for \emph{every} $N$.
Already $\kappa(n)/4$ pays for $1/24$ in each drawing,
and the partial sums of $T_{1,1}$ are positive.

By \eqref{eq:cost} the sum of the $D_n$ has the same logarithmic
term as $S(N)$. Half goes to each side. The path has error
$O(N)$ by \eqref{eq:channel}, so
\begin{equation}\label{eq:halfrefined}
 P^\circ(N,I)-P_{\ge2}(N)
 =K(R-1)N^{3/2}-\frac{3}{2\pi^2}N\log N+O(N).
\end{equation}
The branches where we found $(2,1)$ have kept half the logarithm.

\needspace{17\baselineskip}
\section{Coming to the same point from the other side}\label{sec:dedekind}

We came to $2/3$ from the left. Let us try the right.
\[
 \frac35,\ \frac58,\ \frac7{11},\ \ldots
 \quad\longrightarrow\quad\frac23\quad\longleftarrow\quad
 \ldots,\ \frac7{10},\ \frac57,\ \frac34 .
\]
On the left $Q$ is $2$ modulo $3$, on the right it is $1$.
At $N=Q^2$ subtract $Q^3/324$ from the difference of the counts
and divide by $Q^2$. The limits $7/324$ and $11/324$ average to
$1/36$, one ninth of the quarter in Section~\ref{sec:quarter}.

\begin{proposition}\label{prop:dedekind}
Fix a reduced $a/p\in[0,1]$ and an available side,
right \mbox{$(\epsilon=1)$} or left \mbox{$(\epsilon=-1)$}.
Write $D(a,p)=\sum_{r=0}^{p-1}b(2r/p)\,b(ar/p)$.
For every Farey neighbor on that side of denominator $Q>p$
and every integer \mbox{$1\le N\le Q^2$},
\begin{equation}\label{eq:dedekind}
 A(N,I_Q)-P^\circ(N,I_Q)
 =\frac{NQ}{2p^3}G(N/Q^2)
  +\frac{N}{p^2}\left(\frac14+\epsilon D(a,p)\right)+O_p(Q).
\end{equation}
The same holds for $P_{\ge Q}(N)$. Both error constants depend
only on $p$. With $m=p/\gcd(2,p)$ we have
$|1/4+\epsilon D(a,p)|\ge1/(12m)$.
\end{proposition}

Here $p$ is fixed, unlike in Section~\ref{sec:neighbors}. The term
in $N$ stands clear of the error when $Q=o(N)$.

At $2/3$ we find $D(2,3)=2(1/6)^2$. Now try $5/7$.
Since \mbox{$5\equiv-2\pmod7$}, we get
$D(5,7)=-\sum_{r=1}^6 b(r/7)^2=-5/14$.
Coming from the right we have changed the sign of the second term.

\begin{proof}
Reflection in $i=j$ preserves $A$, $P^\circ$ and $P_{\ge Q}$.
It interchanges the sides and replaces $a$ by $p-a$, reversing
the sign of $D$ since $b$ is odd. Take the right neighbor $c/Q$,
so $pc-aQ=1$.

\emph{The cuts.}
Through drawing $Q^2$ the discarded branches contain no points
(Proposition~\ref{prop:branches}). In the triangle \eqref{eq:pathtriangle}
put $\lambda=N/(pQ)$. Row $j$ has length $(Q/p)(\lambda-j)$
for $1\le j\le\lambda$, and counting its points adds at most one.
The sum of the lengths, by \eqref{eq:ramp}, is
\[
 \frac Q{2p}\big(\lambda^2-\lambda+f(\lambda)\big)
 =\frac{N^2}{2p^3Q}-\frac N{2p^2}+O_p(Q).
\]
Even the number of rows is at most $Q/p$. By
Proposition~\ref{prop:reconstruction} the two subtractions total
\[
 \sum_{n\le N}\left(\frac{n^2}{6p^3Q^3}+\frac n2 W(p,Q)\right)
 =\frac{N^3}{18p^3Q^3}+\frac{N^2}{4p^3Q}+O_p(Q).
\]
Here the smaller part of the linear allowance costs $O(N^2/(pQ^3))$.
Subtracting gives
\[
 P^\circ(N,I_Q)=\frac{N^2}{4p^3Q}-\frac{N^3}{18p^3Q^3}
                  -\frac N{2p^2}+O_p(Q).
\]
The cost of restricting ourselves to the path is $O(Q/p)$
by \eqref{eq:branches}.

\emph{The two quarters.}
In drawing $n$ put $u=2na/p$, $v=2nc/Q$. Above the tangent at
$a/p$ the parabola rises by just $g_0(k)$, where
\[
 \frac{k^2}{4n}=
 \underbrace{\frac{ak}p-\frac{na^2}{p^2}}_{Y(k)}
 +\underbrace{\frac{(k-u)^2}{4n}}_{g_0(k)},\qquad u\le k\le v .
\]
At integer $k$ the tangent height is a multiple of $1/p^2$,
and $g_0(k)\le g_0(v)=n/(p^2Q^2)\le1/p^2$. We can start at an
integer or just reach one. We cannot pass one.

Take the value on the right at a jump, $b_+(y)=1/2-\{y\}$.
Then
\[
 A_n(I_Q)=\sum_{u\le k\le v}^{*}\big(b_+(Y(k))-g_0(k)\big)
 -\frac14\mathbf1_{p^2\mid n}+\frac14\mathbf1_{n=Q^2}.
\]
Only at $u$ can $g_0$ vanish. The height there is integral just
when $p^2\mid n$, making $u$ integral too. We get $1/2$.
Only at $v$ in drawing $Q^2$ can we reach the next integer.
We get $-1/2$. We want zero at both ends, each with half weight.

\emph{The smooth part.}
Integration by parts between consecutive integers gives
\[
 \sum_{u\le k\le v}^{*}g_0(k)
 =\int_u^v g_0(y)\,dy+b(v)g_0(v)-b(u)g_0(u)-\int_u^v b(y)g_0'(y)\,dy .
\]
The jumps of $b$ supply the samples and its midpoint values
supply the stars. Since $\int_0^y b(t)\,dt=f(y)/2$ is bounded
and $g_0'$ increases from zero to $1/(pQ)$, a second integration
by parts bounds the last integral by $O(1/(pQ))$. We obtain
\[
 \sum_{u\le k\le v}^{*}g_0(k)
 =\frac{2n^2}{3p^3Q^3}+b(2nc/Q)\frac n{p^2Q^2}+O(1/(pQ)).
\]
In each block of $Q$ drawings the sawtooth sums to zero by
oddness and its multiplier varies by at most $1/(p^2Q)$.
There are at most $Q$ blocks and fewer than $Q$ terms left over,
each bounded by $1/(2p^2)$. The smooth part totals
$2N^3/(9p^3Q^3)+O_p(Q)$.

\emph{The part that remembers the tangent.}
On $k\equiv r\pmod p$ we have $b_+(Y(k))=C_{n,r}$, say, where
$C_{n,r}=b_+(ar/p-na^2/p^2)$. How often do we count it?
Apply the summation formula above to the constant $1$ in the
coordinate $(k-r)/p$. The answer is
\[
 \frac{v-u}{p}+b\left(\frac{v-r}p\right)-b\left(\frac{u-r}p\right).
\]
Multiply by $C_{n,r}$ and sum over $r$ modulo $p$ and $n\le N$.

The length gives
\[
 \sum_{n\le N}\frac{2n}{p^2Q}\,b_+(-na^2/p)
 =\frac{N^2}{2p^3Q}+O_p(Q).
\]
The multiplication formula of Section~\ref{sec:diag} holds for
$b_+$ too. At a jump just one term changes on each side.
Thus $\sum_r C_{n,r}=b_+(-na^2/p)$.
As $-na^2$ runs through the residues modulo $p$, the mean
is $b_+(0)/p=1/(2p)$. Summation by parts \eqref{eq:psum}
costs $O_p(N/Q)=O_p(Q)$.

At the moving end fix $r$ and a residue of $n$ modulo $p^2$.
Then $C_{n,r}$ is constant. Each step adds $2cp/Q\equiv2/Q$
modulo one to the argument of $b$. Over a period of
$Q/\gcd(2,Q)$ equally spaced points the sum has absolute value
at most $1/2$ by the multiplication formula. There are $O(Q)$
complete periods and fewer than $Q$ terms left over, each
bounded by $1/2$. This costs $O(Q)$ for each of the $p^3$ choices.
Here we see why the error constant may depend on $p$.

At the fixed end both factors repeat after $p^2$ drawings.
For each $r$ put $w=na-pr$ modulo $p^2$. In a period $w$ runs
through every residue once, and
\[
 C_{n,r}=b_+(-aw/p^2),\qquad
 \frac{u-r}p\equiv\frac{2w+pr}{p^2}\pmod1 .
\]
The first factor has lost all trace of $r$. Sum the second over
$r$. Write $w=\ell+jp$ and sum over $j$. Since $aj$ runs through
all residues modulo $p$, the multiplication formula gives, with the minus sign,
\[
 -\sum_{w\bmod p^2} b_+(-aw/p^2)\,b(2w/p)
 =-\sum_{\ell\bmod p} b_+(-a\ell/p)\,b(2\ell/p)=D(a,p).
\]
Only at $\ell=0$ does $b_+$ differ from $b$, and there the
other factor vanishes. Thus each block of $p^2$ drawings gives
$D(a,p)$, all $p$ classes included. With the last incomplete
block we get $ND(a,p)/p^2+O_p(1)$.

The two quarters contribute
$(\mathbf1_{N=Q^2}-\lfloor N/p^2\rfloor)/4$. Hence
\[
 A(N,I_Q)=\frac{N^2}{2p^3Q}-\frac{2N^3}{9p^3Q^3}
        +\frac N{p^2}\left(D(a,p)-\frac14\right)+O_p(Q).
\]
Subtract the cuts and use $G(y)=y/2-y^2/3$ for $0<y\le1$.

\emph{Can $1/4+\epsilon D(a,p)$ vanish?}
Put $d=\gcd(2,p)$ and $m=p/d$. Group the residues in $D$ modulo
$m$. The first factor stays put. For odd $p$ each class is a
singleton. For even $p$ it is a pair $r,r+m$ and $a$ is odd.
The second factors are then $b(y)$ and $b(y+1/2)$ with $y=ar/p$.
They add up to $b(2y)$. In either case their sum is $b(ar/m)$.
Both $2/d$ and $a$ are prime to $m$, so relabeling gives the
ordinary Dedekind sum
\[
 D(a,p)=\mathfrak{s}(h,m):=\sum_{r\bmod m} b(r/m)b(hr/m),
 \qquad h(2/d)\equiv a\pmod m ,
\]
with $\gcd(h,m)=1$. We have reversed the signs of both sawteeth.
Notice the modulus. Our mark $5/8$ gives $\mathfrak{s}(5,4)=\mathfrak{s}(1,4)=1/8$.
At $1/2$ we get $\mathfrak{s}(1,1)=0$, as we might expect from the fold.

Rademacher \cite[p.~446, Satz~1]{Rad} proved that the only integral value
of $12\mathfrak{s}(h,m)$ is zero. For background see \cite{RG}. Here is
a short proof. Let $r_i$ be the least nonnegative residue of $hi$
modulo $m$ and put $S=\sum_{i=1}^{m-1}i r_i$. The $r_i$ permute
$1,\ldots,m-1$, so \mbox{$\mathfrak{s}(h,m)=S/m^2-(m-1)/4$}. Now
\[
 6\sum_{i=1}^{m-1}(hi-r_i)^2
 =(h^2+1)m(m-1)(2m-1)-12hS .
\]
The left side is divisible by $m^2$. First reduce modulo $m$.
Since $\gcd(h,m)=1$, we have $m\mid12S$, so $12m\,\mathfrak{s}(h,m)$
is integral. If $12\mathfrak{s}(h,m)$ itself is integral, $m^2\mid12S$.
Divide the identity by $m$ and use $(m-1)(2m-1)\equiv1\pmod m$.
We get $h^2\equiv-1\pmod m$. Replacing $r$ by $hr$ in the
Dedekind sum changes its sign, so it vanishes. This rules out
both $1/4$ and $-1/4$. Thus $12m(1/4+\epsilon D)$ is a nonzero
integer, proving the bound.
\end{proof}

For fixed $p$ and $N=Q^2$, the share by length in
\eqref{eq:between} costs $O_p(Q\log Q)$. Thus on either available
side of every fixed mark the error there has order $N$.

Can we improve the $O_p(Q)$ throughout $1\le N\le Q^2$? Take
$[0,1/Q]$ with $Q=2N+1$. We miss diagonal one by a whisker,
since $2N/Q<1$. Thus $A=0$, and the first cut must wait till
drawing $Q$. We still owe the two allowances,
\[
 -P^\circ(N,I_Q)=\sum_{n\le N}
  \left(\frac{n^2}{6Q^3}+\frac n2 W(1,Q)\right)=\frac{N^2}{4Q}+O(1).
\]
The chord term $N^2/(4Q)-N^3/(6Q^3)$ agrees to within $O(1)$.
But \eqref{eq:dedekind} also allows $N/4$, since $D(0,1)=0$.
Its remainder is $-N/4+O(1)$, or
\begin{equation}\label{eq:sharpB}
 A(N,I_Q)-P^\circ(N,I_Q)-\frac{NQ}2G(N/Q^2)-\frac N4
       =-\frac Q8+O(1).
\end{equation}
The same holds for the path, since \eqref{eq:branches} costs
only $O(N^2/Q^3)=O(1/Q)$ here.

What if we count exact contacts where they occur? None can fall
strictly between the marks, since its denominator would exceed $Q$.
Half their starred count is
$(\lfloor N/p^2\rfloor+\mathbf1_{N=Q^2})/4$. Deduct this instead
and the quarter disappears from the coefficient of $N$.
At $2/3$ and $N=Q^2$, after taking out
the twelfth, the limits in units of $N$ are $-1/162$ on the left
and $1/162$ on the right.

\needspace{6\baselineskip}
\begin{ack}
We thank Nikita Kalinin for the ideas and conversations that shaped
this article, which grew out of our joint work on tropical zeta functions.
E.L.\ acknowledges Cinvestav for sabbatical leave during which most
of this work was performed, and the Institute for the Mathematical
Sciences of the Americas (IMSA) at the University of Miami for
hospitality and support during the preparation of this work.
\end{ack}

\begin{funding}
The work of E.L.\ and M.S.\ was supported by the Simons Foundation
under grant \mbox{SFI-MPS-T-Institutes-00007697} and by the Ministry
of Education and Science of the Republic of Bulgaria under grant
\mbox{DO1-239/10.12.2024}.
\end{funding}

\needspace{6\baselineskip}
\begin{ack}[Use of artificial intelligence]
The authors used OpenAI Codex to revise the text,
locate references, prepare figures, write numerical checks and
check proofs, including  Theorem~\ref{th:between}, and the limits in Section~\ref{sec:transitions} where discussions with Codex were useful.
They also used Anthropic's Claude
for a critical reading of the manuscript and for discussions on
the proof and exposition of Appendix~\ref{sec:dedekind}.
\end{ack}


\begin{thebibliography}{99}

\bibitem{Arch}
\textsc{Archimedes}, Quadrature of the parabola.
In \emph{The works of Archimedes}, ed. T.~L.~Heath, Cambridge University
Press, 1897, \href{https://abel.math.harvard.edu/archive/archimedes09/pdf/Heath_QP.pdf\#page=11}{pp.~251--252}.

\bibitem{AR}
\textsc{V.~Armitage \textup{and} A.~Rogers}, Gauss sums and quantum mechanics.
\emph{J. Phys. A} \textbf{33} (2000), no.~34, 5993--6002. \arxiv{quant-ph/0003107}.

\bibitem{Barany}
\textsc{I.~B\'ar\'any}, The limit shape of convex lattice polygons.
\emph{Discrete Comput. Geom.} \textbf{13} (1995), 279--295.
\href{https://doi.org/10.1007/BF02574045}{doi:10.1007/BF02574045}

\bibitem{Letters}
\textsc{B.~C.~Berndt \textup{and} R.~A.~Rankin},
\emph{Ramanujan. Letters and commentary}. Hist. Math. 9, American
Mathematical Society, Providence, RI, and London Mathematical Society,
London, 1995. \href{https://www.imsc.res.in/~rao/ramanujan/rao/page8.htm}{Letter to Hardy, 27 February 1913}.

\bibitem{Brocot}
\textsc{A.~Brocot}, Calcul des rouages par approximation, nouvelle
m\'ethode. \emph{Revue chro\-no\-m\'e\-trique} \textbf{3} (1861), 186--194.

\bibitem{Kirk}
\textsc{A.~Brocot}, \href{https://www.hsn161.com/HSN/BrocotByKirk.pdf}{Calculation of gear trains by approximation}.
English translation of \cite{Brocot} by J.~G.~Kirk.

\bibitem{BA}
\textsc{M.~Bruckheimer \textup{and} A.~Arcavi}, Farey series and Pick's area
theorem. \emph{Math. Intelligencer} \textbf{17} (1995), no.~4, 64--67.
\href{https://doi.org/10.1007/BF03024792}{doi:10.1007/BF03024792}

\bibitem{Cauchy}
\textsc{A.-L.~Cauchy}, D\'emonstration d'un th\'eor\`eme curieux
sur les nombres. \emph{Bull. Sci. Soc. Philomath. Paris} (1816), 133--135.
Reprinted in \emph{\OE uvres compl\`etes}, 2e s\'erie, t.~VI,
Gauthier-Villars, Paris, 1887, 146--148.

\bibitem{CI}
\textsc{F.~Chamizo \textup{and} H.~Iwaniec}, On the Gauss mean-value formula
for class number. \emph{Nagoya Math. J.} \textbf{151} (1998), 199--208.
\href{https://doi.org/10.1017/S0027763000025241}{doi:10.1017/S0027763000025241}

\bibitem{CP}
\textsc{F.~Chamizo \textup{and} C.~Pastor}, Lattice points in elliptic
paraboloids. \emph{Publ. Mat.} \textbf{63} (2019), 343--360.
\href{https://doi.org/10.5565/PUBLMAT6311912}{doi:10.5565/PUBLMAT6311912}

\bibitem{EZ}
\textsc{M.~Eichler \textup{and} D.~Zagier}, \emph{The theory of Jacobi forms}.
Progr. Math. 55, Birkh\"auser, Boston, 1985.
\href{https://doi.org/10.1007/978-1-4684-9162-3}{doi:10.1007/978-1-4684-9162-3}

\bibitem{Farey}
\textsc{J.~Farey, Sen.}, On a curious property of vulgar fractions.
\emph{Philos. Mag.} (1) \textbf{47} (1816), 385--386.
\href{https://doi.org/10.1080/14786441608628487}{doi:10.1080/14786441608628487}

\bibitem{Franel}
\textsc{J.~Franel}, Les suites de Farey et le probl\`eme des nombres premiers.
\emph{Nachr. Ges. Wiss. G\"ottingen Math.-Phys. Kl.} (1924), 198--201.

\bibitem{HR}
\textsc{G.~H.~Hardy \textup{and} S.~Ramanujan}, Asymptotic formulae in
combinatory analysis. \emph{Proc. London Math. Soc.} (2) \textbf{17}
(1918), 75--115.
\href{https://doi.org/10.1112/plms/s2-17.1.75}{doi:10.1112/plms/s2-17.1.75}

\bibitem{Hatcher}
\textsc{A.~Hatcher}, \emph{Topology of numbers}.
American Mathematical Society, Providence, RI, 2022.

\bibitem{Huang}
\textsc{J.-J.~Huang}, Rational points near planar curves and Diophantine
approximation. \emph{Adv. Math.} \textbf{274} (2015), 490--515.
\arxiv{1403.7388v2}.

\bibitem{HL}
\textsc{J.-J.~Huang \textup{and} H.~Li}, On two lattice points problems
about the parabola. \emph{Int. J. Number Theory} \textbf{16} (2020),
719--729. \arxiv{1902.06047v2}.

\bibitem{KLS}
\textsc{N.~Kalinin, E.~Lupercio \textup{and} M.~Shkolnikov},
Residues of a tropical zeta function for convex domains.
2026, \arxiv{2604.21709v2}.

\bibitem{KY}
\textsc{S.~Kanemitsu \textup{and} M.~Yoshimoto},
Farey series and the Riemann hypothesis. \emph{Acta Arith.}
\textbf{75} (1996), 351--374.
\href{https://doi.org/10.4064/aa-75-4-351-374}{doi:10.4064/aa-75-4-351-374}

\bibitem{Mik}
\textsc{M.~Mikol\'as},
\href{https://acta.bibl.u-szeged.hu/13662/1/math_013_fasc_002_093-117.pdf\#page=20}{Farey series and their connection with the prime number problem. I}.
\emph{Acta Sci. Math. (Szeged)} \textbf{13} (1949), no.~2, 93--117.

\bibitem{Paris}
\textsc{R.~B.~Paris}, An asymptotic expansion for the generalised
quadratic Gauss sum revisited. \emph{J. Class. Anal.} \textbf{5} (2014),
15--24. \href{https://doi.org/10.7153/jca-05-02}{doi:10.7153/jca-05-02}

\bibitem{Rad}
\textsc{H.~Rademacher}, Zur Theorie der Dedekindschen Summen.
\emph{Math. Z.} \textbf{63} (1956), 445--463.
\href{https://doi.org/10.1007/BF01187951}{doi:10.1007/BF01187951}

\bibitem{RG}
\textsc{H.~Rademacher \textup{and} E.~Grosswald},
\emph{\href{https://www.jstor.org/stable/10.4169/j.ctt5hh823}{Dedekind sums}}. Carus Math. Monogr. 16,
Mathematical Association of America, 1972.

\bibitem{RamRoots}
\textsc{S.~Ramanujan}, \href{https://ramanujan.sirinudi.org/Volumes/published/ram09.html}{On the sum of the square roots of the first $n$
natural numbers}. \emph{J. Indian Math. Soc.} \textbf{7} (1915), 173--175.

\bibitem{RamSum}
\textsc{S.~Ramanujan}, \href{https://ramanujan.sirinudi.org/Volumes/published/ram13.html}{Summation of a certain series}.
\emph{Messenger Math.} \textbf{44} (1915), 157--160.

\bibitem{SS}
\textsc{E.~M. Stein \textup{and} R.~Shakarchi},
\emph{Fourier analysis. An introduction}.
Princeton Lectures in Analysis 1, Princeton University Press, Princeton, NJ, 2003.

\bibitem{Vandehey}
\textsc{J.~Vandehey}, Error term improvements for van der Corput transforms.
\emph{Q. J. Math.} \textbf{65} (2014), 1461--1502.
\arxiv{1205.0090}.

\end{thebibliography}
\end{document}